%% file: paper.tex
\documentclass[twoside]{article}

\usepackage[preprint]{aistats2027}
\usepackage[round]{natbib}

\usepackage{stmaryrd}
\usepackage{amsfonts}
\usepackage{amsthm}
\usepackage{amsmath}
\usepackage{mathabx}
\usepackage{algorithm}
\usepackage{algorithmic}
\usepackage{multirow}
\usepackage{graphicx}
\usepackage{hyperref}
\usepackage{dsfont}

\begin{document}

\input{./definitions}

\twocolumn[

\aistatstitle{Federated Kernel-Based Two-Sample Testing under Sparse and Dense Alternatives}

\aistatsauthor{ Alejandro de la Concha}

\aistatsaddress{Department of Mathematics, University of Luxembourg} ]

\begin{abstract}
In this paper, we study a two-sample testing problem in a federated setting,  where each silo $v \in \{1,\dots,\Gdims\}$ has access to observations coming from a pair of probability measures $P_v,Q_v$. The goal is to test the global null hypothesis $P_v=Q_v$ at every silo against the alternative under which they differ at one to $k$ of them. As a first contribution, we formalize this testing problem in terms of kernel mean embeddings and the maximum mean discrepancy (MMD). We then derive nonasymptotic minimax rates of testing that quantify the joint effects of the number of silos $\Gdims$, the sparsity level $k$, and the number of observations per silo. Finally, we propose an adaptive test that avoids raw-data sharing and achieves minimax rates up to logarithmic factors. 
\end{abstract}

\section{INTRODUCTION}

Recent technological advances have enhanced the monitoring of many aspects of daily life or natural phenomena across multiple devices.  Often, signals of interest are too weak to be detected locally and become statistically significant only by combining data from multiple silos. Nevertheless, simple data aggregation faces multiple challenges: data from different sources are likely to be heterogeneous and aggregation may mask phenomena of interest, silos with fewer observations may be underrepresented, and legal, ethical or practical constraints may prevent raw-data sharing. 

An instance of this problem appears when a two-sample test is carried out across different silos to compare two populations. The aim is to determine whether these populations differ in one to $k$ silos. Potential applications include collaborations among hospitals aiming to characterize an emerging disease using only their locally observed patients, or networks of sensors comparing pollution levels at different locations at different time periods to inform public policy. In these contexts, the data at each location may be scarce or too noisy, and individual tests may lack sufficient power to detect a phenomenon affecting multiple silos. The following question arises: how can local test statistics be combined in a federated setting to detect whether the distributions of both populations differ in one to $k$ silos?

\inlinetitle{Contributions}{.} To address this research question, we introduce a kernel two-sample testing framework accounting for heterogeneity in the sample sizes at each silo and different levels of sparsity associated with $k$. Our formulation relates our testing problem to testing in signal detection. In addition, we make the following contributions:  

\begin{itemize}
\item In \Sec{sec:lowerbounds}, we derive lower bounds on the minimax separation radius, quantifying the minimum global signal required to detect an alternative affecting at most $k$ silos for $k \in \{1,\dots,\Gdims\}$ with Type II error at most $\beta$. 

\item In \Sec{sec:statistical_tests}, we propose a level-$\alpha$ test combining statistical evidence across silos, which can be computed and calibrated without sharing raw data.

\item In \Sec{sec:minimum separation radius}, we derive nonasymptotic separation guarantees for the proposed test and identify when it is minimax optimal. 
\end{itemize}

\section{PROBLEM STATEMENT AND BACKGROUND}

In this section, we start by giving general notation and our problem setting. We continue with a brief background on the main tools coming from kernel methods needed to formalize our testing problem. 

\inlinetitle{General notations}{.} The Euclidean norm and inner product appear as $\norm{\cdot}$ and $\dott{\cdot}{\cdot}$, and when referring to a functional space $\Fspace$ they are indexed as $\norm{\cdot}_{\Fspace}$ and $\dott{\cdot}{\cdot}_{\Fspace}$. For $D \in \N^*:=\N \setminus \{0\} $, $\{1,\dots,D\}$ is shortened as $\Set{D}$. Similarly for $l_1,l_2 \in N$, such that $0 \leq l_1 \leq l_2$, $\Set{l_1,l_2}=\{l_1,l_1+1,\dots l_2\}$.

Silos are indexed by  $v \in \Set{\Gdims}$ with $\Gdims$ denoting the total number of silos. The parameters and observations corresponding to the $v$-th silo are indexed by $v$. Symbols with double indices, such as $Z_{v,i}$, denote the $i$-th observation at silo $v$. Composite objects referring to all silos appear in boldface. 

Probability distributions are defined on a common measurable space $(\X,\Xi)$, where $\X \subset \R^d$. We denote by $\Pspace(\X)$ the set of probability measures on $(\X,\Xi)$. Expectations and probabilities are indexed by the random variable whose law is being used.

\subsection{Setting and problem statement}{\label{sec:problem_statement}}

Let us assume that at each silo $v \in \Set{\Gdims}$, we observe mutually independent samples from two probability distributions $P_v, Q_v \in \Pspace(\X)$ : 
\begin{equation}{\label{eq:sample_per_datasource}}
\left\{
\begin{aligned}
\Xref &= \{\Xrefv\}_{v=1}^{\Gdims} = \big\{\{X_{v,i} \,:\, X_{v,i}\,\overset{\text{i.i.d}}{\sim}\, P_v\}_{i=1}^{\Nref_v}\big\}_{v=1}^{\Gdims};			\\
\Xtest &= \{\Xtestv\}_{v=1}^{\Gdims}= \big\{\{X'_{v,i} \,:\, X'_{v,i}\,\overset{\text{i.i.d}}{\sim}\, Q_v\}_{i=1}^{\Ntest_v}\big\}_{v=1}^{\Gdims}.
\end{aligned}
    \right.
\end{equation}
Notice that the probability distributions and the sample sizes may vary among silos. 

Let $k \in \N^*$, with $k \leq \Gdims$. Then, we study the hypothesis testing problem: 
\begin{equation}{\label{eq:sparse_hypothesis_test}}
\begin{aligned}
 \Hnull&: P_v= Q_v \ \ \forall v \in \Set{\Gdims}  \ \ \text{vs} \\
 \Halt&: 1\leq \abs{\{v \in \Set{\Gdims}: P_v \neq Q_v } \leq k. 
\end{aligned}
\end{equation}
In other words, we test the null hypothesis that the two probability measures are identical at each silo against the alternative under which they differ in at most $k$ of the $\Gdims$ silos.

To facilitate the exposition throughout the paper, we 
index the silos in increasing order of the ratio $\eta_v=\frac{\Nref_v+\Ntest_v}{\Nref_v\Ntest_v}$, that is, $\eta_1 \leq \eta_2 \leq \dots \leq \eta_{\Gdims}$. Since $1/\eta_v$ can be interpreted as an effective sample size, this choice orders the silos from the largest to the smallest effective sample size. In particular, when $\Nref_v=\Ntest_v$, $\eta_v=\frac{2}{\Nref_v}$. This ordering is without loss of generality. 

To simplify the notation throughout the text, for each silo $v\in\Set{\Gdims}$, we introduce the pooled sample $
\Zpool_v=(X_{v,1},\dots,X_{v,\Nref_v},X'_{v,1},\dots,X'_{v,\Ntest_v})$. We denote the collection of all available observations by $\Zpool=(\Zpool_v)_{v=1}^{\Gdims}$. We denote by $\expec_{\PG,\QG}[h(\Zpool)]$, the expectation of the measurable function when the samples at silo $v$ are drawn from
$P_v$ and $Q_v$, respectively. Under the independence assumption \ref{ass:independence}, the joint law $\mathbf Z$ is $\bigotimes_{v=1}^{\Gdims}
    \left(P_v^{\otimes \Nref_v}\otimes Q_v^{\otimes \Ntest_v}\right)$. $\expec_{\PG,\PG}[h(\Zpool)]$ denotes the expectation when the data are generated under the null hypothesis.

\subsection{Maximum mean discrepancy and two-sample testing}

Consider a reproducing kernel $\KernelFunc: \X \times \X \rightarrow \R$, and let $\Hilbert$ be a Reproducing Kernel Hilbert Space (RKHS) endowed with kernel $\KernelFunc$ \citep{Paulsen2016}.  Let us make the following assumptions on the kernel function $\KernelFunc(\cdot,\cdot)$. 

\begin{assumption}{\label{ass:k_measurability_boundedness}}\textbf{(Boundedness and measurability of the kernel function).}~$\KernelFunc(\cdot,\cdot)$ is measurable and it is upper-bounded by a constant $\kappa > 0$: $\sup_{x \in \mathcal{X}} \KernelFunc(x,x) \leq \kappa < \infty$.
\end{assumption}
\begin{assumption}{\label{ass:separability}} (\textbf{Separability}) $\Hilbert$ is a separable RKHS associated with $\KernelFunc$ on the set $\X$.   
\end{assumption}
\inlinetitle{Mean embedding}{.} Assumptions \ref{ass:k_measurability_boundedness}  and \ref{ass:separability} guarantee the existence of the mean embedding $\mu_{P}$ for  any probability measure $P \in \mathcal{P}(\mathcal{X})$, defined as an element of $\Hilbert$ such that $\forall f \in \Hilbert$: 
\begin{equation}{\label{eq:mean_embedding}}
\begin{aligned}
\mu_P \in \Hilbert,  \ \ \dotH{f}{\meanP}&=\int f(x) dP(x) =\expec_{X} \left[ f(X) \right].   
\end{aligned}
\end{equation}
\begin{assumption}{\label{ass:characteristic}} 
(\textbf{Characteristic kernel}) The kernel $\KernelFunc(\cdot,\cdot)$ is characteristic. 
That is, the map that sends each probability measure 
$P \in \mathcal{P}(\mathcal{X})$ to its kernel mean embedding is injective.
\end{assumption}
Moreover, Assumptions \ref{ass:k_measurability_boundedness}, \ref{ass:separability} and \ref{ass:characteristic} imply that the maximum mean discrepancy between two measures $P$ and $Q$:
\begin{equation}{\label{eq:maximum_mean_discrepancy}}
\begin{aligned}
  \MMD(\Hilbert,P,Q) &= \sup_{\substack{f \in \Hilbert \\ \normH{f} \leq 1}} (\expec_{X}\left[f(X)\right]- \expec_{X'}[f(X')]) \\
  &=\norm{\meanPu{}-\meanQu{}}_{\Hilbert}. 
\end{aligned}
\end{equation}
is zero if and only if $P=Q$ and strictly bigger than zero if $P \neq Q$. The discriminatory capacity of kernels satisfying Assumptions \ref{ass:k_measurability_boundedness}-\ref{ass:characteristic} together with the rich literature describing their properties \citep{Sriperumbudur2011,Gretton2012,Muandet2017}, has made them the backbone of many nonparametric tests. These developments offer a mature theoretical framework that enables the analysis of the resulting tests \citep{Schrab2025}. 

In the next section, we detail how these properties extend to the federated setting of the hypothesis testing problem \ref{eq:sparse_hypothesis_test}, and provide similar results to those available in the centralized setting.  

\section{FEDERATED KERNEL-BASED TWO-SAMPLE TESTING UNDER SPARSE AND DENSE ALTERNATIVES}{\label{sec:FKBT}}

Let us introduce the $N$-tuples $\PG=(P_v)_{v=1}^{N}$, $\QG=(Q_v)_{v=1}^{N}$, and the product Hilbert space $\Ghilbert = \Hilbert^{\Gdims}$, whose elements are $\Gdims$-tuples of the RKHS $\Hilbert$, that is, any  $\f \in \Ghilbert$ can be written as $\f=(f_1,\dots,f_{\Gdims})$. $\Ghilbert$ is a Hilbert space itself with inner product: 
\begin{equation}{\label{eq:dotproduct_norm}}
 \dotG{\f}{\g}= \sum_{v=1}^{\Gdims} \dotH{f_v}{g_v}, \quad  \f,\g \in \Ghilbert.  
\end{equation}
Using the previous notation, we define the discrepancy measure: 
\begin{equation}{\label{eq:discrepancy_measure_1}}
\begin{aligned}
& \MMD(\Ghilbert,\PG,\QG) \\
&= \hspace{-0.5em}  \sup_{\substack{\f \in \Ghilbert \\ \normG{\f} \leq 1}} \sum_{v=1}^{\Gdims} \left(\expec_{X_v}[f_v(X_v)] - \expec_{X_v'}[f_v(X_v')] \right)
\end{aligned}
\end{equation}
The following lemma states that $\MMD(\Ghilbert,\PG,\QG)$ characterizes the null hypothesis in the hypothesis testing problem  \ref{eq:sparse_hypothesis_test}. The proof is detailed in Appendix \ref{app:mean_discrepancy_G}. 
\begin{lemma}{\label{eq:MMD_G}}
Under Assumptions \ref{ass:k_measurability_boundedness}--\ref{ass:characteristic}, the following identity holds:
\begin{equation}{\label{eq:discrepancy_measure_2}}
\begin{aligned}
 \MMD^2(\Ghilbert,\PG,\QG)
 &= \normG{\meanP-\meanQ}^2 \\
 &=
 \sum_{v=1}^{\Gdims} \MMD^2(\Hilbert,\Pv,\Qv),
\end{aligned}
\end{equation}
where $\meanP=(\meanPu{1},\dots,\meanPu{\Gdims})$, $\meanQ=(\meanQu{1},\dots,\meanQu{\Gdims})$ and $\meanP,\meanQ \in \Ghilbert$. Moreover, $\MMD^2(\Ghilbert,\PG,\QG)=0$ if and only if $P_v=Q_v$ for every $v \in \SetN$. 
\end{lemma}
The same space $\Ghilbert$ and test statistic allow us to formulate the alternative class of hypotheses in terms of the vector-valued mean embeddings $\meanP,\meanQ \in \Ghilbert$. To see this,  let $\Modelkn$ denote the class of all subsets of $\Set{\Gdims}$ with cardinality $k$ and associate each $\m \in \Modelkn$ with a closed linear subspace: 
\begin{equation}{\label{eq:espace_Fm}}
    \Fspace_{\m}=\{\f=(f_1,\dots,f_{\Gdims}) \in \Ghilbert| f_v=0 \ \text{if} \ v \notin \m\}. 
\end{equation}

By Lemma~\ref{eq:MMD_G} and Assumptions \ref{ass:k_measurability_boundedness}--\ref{ass:characteristic}, Problem \ref{eq:sparse_hypothesis_test} can be reformulated as follows: 
\begin{equation}{\label{eq:kernel_sparse_hypothesis_test}}
\begin{aligned}
 \Hnull: \meanP=\meanQ \quad \text{vs} \quad &\Halt: (\meanP-\meanQ) \in \Fspace,  \\
 & \MMD(\Ghilbert,\PG,\QG) \geq \rho>0, 
 \end{aligned}
\end{equation}
with: 
\begin{equation}{\label{eq:fspace_sparcity_k}}
    \Fspace= \bigcup_{\m \in \Modelkn} \Fspace_{\m}.
\end{equation}

In comparison with the initial formulation in \Expr{eq:sparse_hypothesis_test}, the  testing problem in \Expr{eq:kernel_sparse_hypothesis_test} identifies the sparsity of the alternative class with that of the vector valued function $\meanP-\meanQ \in \Ghilbert$, where a zero component indicates that the corresponding pair of probability measures are equal. Moreover, the  signal available for detecting the alternative is quantified by the discrepancy measure $\MMD^2(\Ghilbert,\PG,\QG)$, which decomposes naturally as the sum of the squared local MMD's. 

In addition, our formulation allows us to quantify both the performance of a test and the difficulty of the testing problem in terms of the minimum and minimax separation radii \citep{Baraud2002,Ingster2003}. More concretely, let  $ \phi_{\alpha}$ be a level-$\alpha$ test defined as a function of all the available data, and let $\beta \in (0,1-\alpha)$ be a target upper bound on the Type II error. Then, the performance of $\phi_{\alpha}$ is measured by the minimum separation radius: 
\begin{equation}{\label{eq:minimum_separation_radius}}
\begin{aligned}
&\rho(\phi_{\alpha}, \Fspace,\beta, (\Nref_v)_{v=1}^{\Gdims}, (\Ntest_v)_{v=1}^{\Gdims}) & \\
&= \inf\left\{ \rho>0: \hspace{-1em} \sup_{\substack{(\meanP-\meanQ) \in \Fspace \\ \MMD(\Ghilbert,\PG,\QG) > \rho }} \expec_{\PG,\QG}[1-\phi_{\alpha}(\Zpool)]\leq \beta \right\}  
\end{aligned}
\end{equation}
Intuitively, $\rho(\phi_{\alpha}, \Fspace,\beta, (\Nref_v)_{v=1}^{\Gdims}, (\Ntest_v)_{v=1}^{\Gdims})$ is the smallest value of $\MMD(\Ghilbert,\PG,\QG)$ that enables reliable detection over the alternative class $\Fspace$. Lower values of $\rho(\phi_{\alpha}, \Fspace,\beta, (\Nref_v)_{v=1}^{\Gdims}, (\Ntest_v)_{v=1}^{\Gdims}) $ indicate a better performance of the test $\phi_{\alpha}$. 

In the same vein, the minimax separation radius evaluates the difficulty of the testing problem by simply taking the infimum of the minimum separation radii over all level-$\alpha$ tests: 
\begin{equation}{\label{eq:minimax_separation_radius}}
\begin{aligned}
  &\rho^*(\Fspace,\beta,  (\Nref_v)_{v=1}^{\Gdims}, (\Ntest_v)_{v=1}^{\Gdims}) \\
  &= \inf_{\phi_{\alpha} \in \Phi_{\alpha}} \rho(\phi_{\alpha}, \Fspace,\beta, (\Nref_v)_{v=1}^{\Gdims}, (\Ntest_v)_{v=1}^{\Gdims}).
\end{aligned}
\end{equation}
\inlinetitle{Related work}{:} To the best of our knowledge, we are the first to propose federated kernel-based two-sample testing under sparse alternatives (Problem \ref{eq:kernel_sparse_hypothesis_test}). Nevertheless, previous work has studied extensions of kernel two-sample testing involving comparisons between multiple distributions or data distributed across silos \citep{Kim2021,delaConcha2025,Mun2025}.

\section{MAIN RESULTS}

\subsection{Non asymptotic lower bounds on the minimax separation radius}{\label{sec:lowerbounds}}

As a first result, we derive lower bounds for the 
minimax separation radius for the hypothesis testing problem \ref{eq:kernel_sparse_hypothesis_test}. Our bounds depend on the number of silos, the number of observations in each of them, encoded by $(\eta_v)_{v=1}^{\Gdims}$, and the sparsity pattern of $\meanP-\meanQ$.   Our results rely on the following list of assumptions: 
\begin{assumption}\label{ass:independence}
\textbf{(Independent observations).}~Using the notation of \Expr{eq:sample_per_datasource}, we assume that, at every silo $v\in\Set{\Gdims}$, the observations $(X_{v,i})_{i=1}^{\Nref_v}$ are mutually independent, the observations $(X'_{v,j})_{j=1}^{\Ntest_v}$ are mutually independent, and the two samples are independent of each other. Moreover, we assume that the observations collected at different silos are mutually independent.
\end{assumption}
The independence assumption enhances the derivation of concentration inequalities required to study the performance of our tests proposed in Sec \ref{sec:statistical_tests}. Similar assumptions appear in other works in kernel-based hypothesis testing involving multiple probability measures or multiple silos \citep{Kim2021,delaConcha2025,Mun2025}. 
\begin{assumption}\label{ass:translation_invariance_kernel}{\textbf{(Translation-invariant kernel)}}
The kernel function $\KernelFunc:\R^d \times \R^d \rightarrow \R$ is translation-invariant, that is, there exists a symmetric positive function $h:\R^d \rightarrow \R$ such that $\KernelFunc(x,y)=h(x-y)$ for all $x,y\in\R^d$. Moreover, there exists $z_1,z_2\in \X \subset \R^d$ and $\kappa' > 0$ such that $h(0)-h(z_1-z_2)\geq \kappa'$. 
\end{assumption}
Translation-invariant kernels are particularly relevant for three reasons. First, many well-known kernels used in applications, such as the Gaussian, Laplacian, and Matérn kernels, are of this type. Second, the conditions under which they are characteristic kernels have been well studied \citep{Sriperumbudur2010,Sriperumbudur2011,Modeste2024}. Third, their geometrical properties enhance explicit control of MMD between different families of probability measures \citep{Tolstikhin2017}. For these reasons, translation-invariant kernels often appear in minimax analysis in the kernel methods literature \citep{Tolstikhin2016,Singh2018,Schrab2023,Kalinke2024, Cribeiro-Ramallo2026}. 

\begin{theorem}{\label{theorem_2_lowerbound}}
Consider the hypothesis testing problem \ref{eq:kernel_sparse_hypothesis_test} with $\Fspace$ as in \Eq{eq:fspace_sparcity_k}. Let $\alpha \in (0,1)$, $\beta \in (0,1-\alpha)$ be such that $\alpha+\beta \leq 0.5972$. Then, if Assumptions \ref{ass:k_measurability_boundedness}-\ref{ass:translation_invariance_kernel} hold and $\forall v \in \Set{\Gdims}$: 
\begin{equation}{\label{eq:sample_size}}
    \min\{\Nref_v,\Ntest_v\} \geq \max\left\{\frac{1}{2} \log(1+ (2u' +\sqrt{2u'})),2\right\} 
\end{equation}
with $u'= \frac{C(\alpha,\beta) \Gdims}{k^2}$ and $C(\alpha,\beta)=\ln(1+ 4(1-\alpha-\beta)^2)$, we have: 
\begin{equation}{\label{eq:minimax_radius}}
\begin{aligned}
& \rho^*(\Fspace,\beta,  (\Nref_v)_{v=1}^{\Gdims}, (\Ntest_v)_{v=1}^{\Gdims}) \geq \frac{\sqrt{\kappa'}}{2} \left[  \left(\sum_{v=\Gdims-k+1}^{\Gdims} \eta_v^2 \right)^{\frac{1}{4}}  \vee \right. \\
& \quad \left.  \left( \max_{l 
\in \Set{0,\Gdims-k}} \Sigma_{l,k} \sqrt{\ln\left(1+ \frac{\Gdims-l}{k^2} \vee \sqrt{\frac{\Gdims-l}{k^2}}  \right)} \right)  \right],
\end{aligned}
\end{equation}
where: 
\begin{equation*}
\begin{aligned}
 \Sigma_{l,k}^2 &= \sum_{v=l+1}^{l+k} \eta_v, \ \ l \in \Set{0, N-k}
\end{aligned}
\end{equation*}
\end{theorem}

The lower bound of \Eq{eq:minimax_radius} addresses the question of how large $\rho>0$ should be to make detection possible over all the elements of the class of alternatives such that $\meanP-\meanQ \in \Fspace$ and $\MMD(\Ghilbert,\PG,\QG)\geq \rho>0$. Below this level, there is insufficient signal; no level-$\alpha$ test can achieve power at least $1-\beta$ uniformly over the class of alternatives.

The detailed proof of Theorem \ref{theorem_2_lowerbound} can be found in Appendix \ref{app:lower_bounds}. The main idea consists in designing two subclasses of alternatives characterized by different sparsity patterns: in the first, the signal accumulates in the $k$ silos with the highest values of $\eta_v$, while in the second, it accumulates in $k$ unknown silos that can be in any position regardless of their values of $\eta_v$. For each subclass, we  derive a lower bound for the minimax separation radius by combining techniques 
from hypothesis testing in signal processing \citep{Baraud2002, Laurent2012} and minimax estimation of kernel mean embeddings \citep{Tolstikhin2017}. The final result is the maximum of these two lower bounds. 

To facilitate the interpretation of our results, let us assume that for all $v \in \Set{\Gdims}$, $\Nref_v=\Ntest_v=n$, meaning all the silos have the same number of observations from each distribution. In this setting, the lower bound takes the following form: 
\begin{equation*}
\begin{aligned}
& \rho^*(\Fspace,\beta,  (\Nref_v)_{v=1}^{\Gdims}, (\Ntest_v)_{v=1}^{\Gdims}) \\
& \geq C_1(\alpha,\beta) \left[ \frac{\sqrt{2}k^{\frac{1}{4}}}{\sqrt{\Nref}} \vee  \sqrt{\frac{2k}{\Nref} \ln\left(1+ \frac{\Gdims}{k^2} \vee \sqrt{\frac{\Gdims}{k^2}}  \right)} \right]
\end{aligned}
\end{equation*}
The first thing to observe is that the problem becomes easier as the number of observations at each silo increases. In fact, in the single-silo setting, the rate $\frac{1}{\sqrt{\Nref}}$ coincides with the expected rate for kernel-based two-sample testing  
\citep{Schrab2025}.  On the other hand, the impact of the number of affected silos $k$ and the total number of silos $\Gdims$ in the lower bound depends on the ratio $\frac{\Gdims}{k^2}$, leading to the following regimes:  

\inlinetitle{Sparse regime}{:} $k = \Gdims^{\gamma}$ with $\gamma \in [0,\frac{1}{2})$. In this regime, Assumption \ref{eq:sample_size} implies that the sample rate should satisfy $\Nref = \Omega(\log(N))$, so that the minimax separation radius is lower-bounded at the rate $\Omega\left(\sqrt{\log(\Gdims)}\frac{\Gdims^{\frac{\gamma}{2}}}{\sqrt{\Nref}}\right)$. All the parameters, the sparsity parameter $\gamma$, $\Nref$, and $\Gdims$, play an explicit role in the difficulty of the problem. For fixed $\Nref$ and $\Gdims$, detection becomes easier as $k$ decreases, meaning as $\gamma$ decreases. For fixed $\gamma$, detection becomes harder as the number of silos increases and $\Nref \asymp \log(\Gdims) $, with constants satisfying the sample-size condition.

\inlinetitle{Balanced regime}{:} $k= \frac{\sqrt{\Gdims}}{g(\Gdims)}$ where $g$ is a function such that $g(\Gdims) \rightarrow +\infty$ and $\frac{g(\Gdims)}{\sqrt{\Gdims}} \rightarrow 0$ as $\Gdims \rightarrow \infty$. In this case, for a sample size $\Nref = \Omega(\log(g(N)))$, the minimax separation radius is lower-bounded at rate $\Omega\left(\frac{\Gdims^{\frac{1}{4}}}{\sqrt{\Nref g(\Gdims)}} \sqrt{\log(g(\Gdims))}\right)$. If we fix $g(\Gdims)=\log(\Gdims)$, this scenario describes a transition regime, where $k$ grows faster than $\Gdims^{\gamma}$ for every $\gamma \in [0,\frac{1}{2})$ but slower than $\Gdims^{\gamma}$ for every $\gamma \in [\frac{1}{2},1]$. In this transition regime, signals of order $\sqrt{\frac{k}{\Nref}}$ cannot be reliably detected.
    
\inlinetitle{Dense regime}{:} $k = \Gdims^{\gamma}$ with $\gamma \in [\frac{1}{2},1]$. If $\Nref \geq 2$, the lower bound scales at rate $\Omega(\frac{\Gdims^{\frac{1}{4}}}{\sqrt{\Nref}})$. In other words, when $k$ is above a given threshold, the problem's complexity depends mainly on the number of observations per silo and the number of silos.     

\inlinetitle{Exponentially decreasing sample sizes}{:} If the number of available observations at each silo decreases exponentially fast such that $\Nref_v=\Ntest_v=\Nref \exp(-\delta v)$ and $\Nref_{\min}:=\min_{v \in \Set{\Gdims}} \Nref_{v}= \Nref \exp(-\delta \Gdims)=\Omega(\log(N))$ for a fixed constant $\delta$.  There exists a constant $C(\delta)>0$: 
\begin{equation*}
\begin{aligned}
&\rho^*(\Fspace,\beta,  (\Nref_v)_{v=1}^{\Gdims}, (\Ntest_v)_{v=1}^{\Gdims}) \\ & \geq C_1(\alpha,\beta) C(\delta) \frac{1}{\sqrt{\Nref}} \exp\left( \frac{\delta \Gdims}{2} \right) \\
&= C_1(\alpha,\beta) C(\delta) \frac{1}{\sqrt{\Nref_{\min}}}  .
\end{aligned}
\end{equation*}   
That is to say, in all sparsity regimes, a reliable detection depends mainly on the sample size at the silo with the fewest observations. 

\subsection{The test $\phi^{\operatorname{sparse}}_{\alpha}$}{\label{sec:statistical_tests}}

Once we have identified a lower bound for the minimax separation radius, the natural next question is whether there exists a test whose separation rate achieves this lower bound, in other words, an optimal test in the minimax sense. Moreover, we look for an optimal test that can be deployed in a federated framework, where sharing raw data should be avoided.  

Intuitively, an optimal test should adapt to the sparsity pattern of $\meanP-\meanQ$, account for noise at each silo that obscures the signal $\MMD^2(\Ghilbert,\PG,\QG)$, and be implementable in a federated framework. With this in mind, we propose a test procedure defined in terms of local approximations of the available signal at each silo $\MMD^2(\Hilbert,P_v,Q_v)$ and made of two tests. One rejects the null hypothesis by accumulating weak local signals across all silos, and the other rejects it if a silo has a very large signal.  
To approximate the local signals, we will use the biased estimator of $\MMD^2(\Hilbert,P_v,Q_v)$:
\begin{equation}{\label{eq:variational_formulation_MMD}}
\begin{aligned}
& \MMDemp^2(\Hilbert,\Zpoolv) = \frac{1}{\Nref_v^2} \sum_{i=1}^{\Nref_v} \sum_{j=1 }^{\Nref_v} \KernelFunc(Z_{v,i},Z_{v,j}) \\
& + \frac{1}{\Ntest_v^2} \sum_{i=1}^{\Ntest_v} \sum_{j = 1}^{\Ntest_v} \KernelFunc(Z_{v,\Nref_v+i},Z_{v,\Nref_v+j})  \\
& - \frac{2}{\Nref_v\Ntest_v} \sum_{i=1}^{\Nref_v}\sum_{j=1}^{\Ntest_v} \KernelFunc(Z_{v,i},Z_{v,\Nref_v+j}),
\end{aligned}
\end{equation}
and the unbiased estimator for $\Nref_v,\Ntest_v \geq 2$: 
\begin{equation}{\label{eq:unbiased_MMD}}
\begin{aligned}
& \MMDempun^2(\Hilbert,\Zpool_v) = \frac{1}{\Nref_v(\Nref_v-1)} \sum_{i=1}^{\Nref_v} \sum_{j\neq i }^{\Nref_v} \KernelFunc(Z_{v,i},Z_{v,j}) \\
& + \frac{1}{\Ntest_v (\Ntest_v-1)} \sum_{i=1}^{\Ntest_v} \sum_{j \neq i}^{\Ntest_v} \KernelFunc(Z_{v,\Nref_v+i},Z_{v,\Nref_v+j})\\
&- \frac{2}{\Nref_v\Ntest_v} \sum_{i=1}^{\Nref_v}\sum_{j=1}^{\Ntest_v} \KernelFunc(Z_{v,i},Z_{v,\Nref_v+j}). 
\end{aligned}
\end{equation}
It can be shown that $\MMDemp^2(\Hilbert,\Zpoolv)$ and $\MMDempun^2(\Hilbert,\Zpoolv)$ are $V-$ and $U-$statistics, respectively. The statistical properties of both estimators 
have been extensively studied in the literature \citep{Gretton2012,Kim2022,Schrab2025}. 

With these elements, we define the first test $\phi_{\alpha}^{\operatorname{sum}}(\Zpool)$ as : 
 \begin{equation}{\label{eq:test_dense}}
\phi_{\alpha}^{\operatorname{sum}}(\Zpool) = \Ind{ \MMDempun^2(\Ghilbert,\Zpool) > S_{\alpha}},
\end{equation} 
with: 
\begin{equation}{\label{eq:dense_estimator}}
\MMDempun^2(\Ghilbert,\Zpool)=  \sum_{v=1}^{\Gdims} \MMDempun^2(\Hilbert,\Zpoolv).     
\end{equation}   
The second test is defined as:
\begin{equation}{\label{eq:test_max}}
\phi_{\alpha}^{\max}(\Zpool) = \Ind{\MMDemp_{\max}^2(\Ghilbert,\Zpool)  > t_{\alpha}},  
\end{equation}
with: 
\begin{equation}{\label{eq:sparse_estimator}}
\MMDemp_{\max}^2(\Ghilbert,\Zpool) = \max_{ v \in \Set{\Gdims}}  \frac{\MMDemp^2(\Hilbert,\Zpoolv)}{\eta_v}. 
\end{equation}
Both thresholds $S_{\alpha}$ and $t_{\alpha}$ are chosen such that for all $\alpha \in (0,1)$ and all  set of pair distributions $\{(P_v,Q_v)\}_{v=1}^{\Gdims} \in \left(\Pspace(\X)\times \Pspace(\X)\right)^{\Gdims}$ satisfying the null hypothesis $P_v=Q_v$ $\forall v \in \Set{\Gdims}$, the following holds.  
\begin{equation}{\label{eq:type_I_error_control}}
\begin{aligned}
\prob\left( \MMDempun^2(\Ghilbert,\Zpool) > S_{\alpha} \right) &\leq \alpha. \\
\prob\left( \max_{v \in \Set{\Gdims}}  \frac{\MMDemp^2(\Hilbert,\Zpoolv)}{\eta_v} > t_{ \alpha} \right) &\leq \alpha. 
\end{aligned}
\end{equation}
Then our candidate optimal test procedure is defined by: 
\begin{equation}{\label{eq:test_sparse}}
 \phi^{\operatorname{sparse}}_{\alpha}(\Zpool)=\phi_{\frac{\alpha} {2}}^{\operatorname{sum}}(\Zpool) \vee   \phi_{\frac{\alpha}{2}}^{\max}(\Zpool), \quad \alpha \in (0,1).
\end{equation}
We argue that $ \phi^{\operatorname{sparse}}_{\alpha}$ is a near-minimax optimal test and effectively adapts to the different sparsity patterns described in \Sec{sec:lowerbounds}. To prove this, we first  approximate $t_{\frac{\alpha}{2}}$ and $S_{\frac{\alpha}{2}}$ so that $ \phi^{\operatorname{sparse}}_{\alpha}$ is a level-$\alpha$ test. Then, we study the minimum separation radius of $ \phi^{\operatorname{sparse}}_{\alpha}$, as defined in \Expr{eq:minimum_separation_radius}, and identify the conditions under which it coincides with the lower bound derived in Theorem \ref{theorem_2_lowerbound} up to logarithmic factors.

\subsection{Finite-sample Type I error control}{\label{sec:type_I_error_control}}

$\phi_{\alpha}^{\operatorname{sum}}$ and $\phi^{\max}_{\alpha}$ become implementable level-$\alpha$ tests once we specify how to calibrate the thresholds defining their rejection regions. For kernel-based tests, the literature has mainly explored three strategies: using concentration inequalities to control the test statistic under the null hypothesis, deriving its asymptotic null distribution, and using permutations \citep{Gretton2012,Kim2021,Kim2022,Schrab2023,Kim2026}. The first approach may lead to conservative thresholds if the concentration inequalities are not tight enough or depend on constants that cannot be inferred from the data. The second approach is less suitable for our purpose, as we aim to derive level-$\alpha$ tests and study their optimality in a finite-sample setting. Therefore, we calibrate $\phi_{\frac{\alpha}{2}}^{\operatorname{sum}}$ and $\phi^{\max}_{\frac{\alpha}{2}}$ via permutations. This approach guarantees finite-sample Type I error control without compromising the performance of the resulting test $\phi^{\operatorname{sparse}}_{\alpha}$ when the number of permutations is sufficiently large. 

\inlinetitle{Permutation approach}{.} We use local permutations at each silo to approximate the conditional null distributions of the global test statistics underlying $\phi_{\alpha}^{\operatorname{sum}}$ and $\phi^{\max}_{\alpha}$, and as a byproduct identify values of $S_{\alpha}$ and $t_{\alpha}$ satisfying the \Ineq{eq:type_I_error_control}. Evaluated at level $\frac{\alpha}{2}$, these thresholds calibrate the test $\phi^{\operatorname{sparse}}_{\alpha}$
while avoiding raw-data sharing between silos or with a central server. 

To detail our approach, let us introduce the following notation: for each silo $v \in \Set{\Gdims}$, we denote by $\Permutations_{v}$, the  collection of all possible permutations of $\Set{\Nref_v+\Ntest_v}$, we represent each permutation $\tau_v \in \Permutations_{v}$ by the vector $\tau_v=(\tau_{v,1},\tau_{v,2},\dots,\tau_{v,\Nref_v+\Ntest_v})$, and the corresponding permuted data set by  $\Zpoolv^{\tau_v}=(Z_{v,\tau_{v,1}},\dots,Z_{v,\tau_{v,\Nref_v+\Ntest_v}}  )$. We compute the permuted statistics $\MMDemp^2(\Hilbert,\Zpoolv^{\tau_v})$ and $\MMDempun^2(\Hilbert,\Zpoolv^{\tau_v})$ by evaluating \Eq{eq:variational_formulation_MMD} and \Eq{eq:unbiased_MMD} on $\Zpoolv^{\tau_v}$.

We compute the thresholds $S_{\alpha}$ and $t_{\alpha}$ using $T$ rounds of local permutations. At each round $t \in \Set{T}$, we independently sample $\vtau^t=\{\tau_v^t\}_{v=1}^{\Gdims}$, where each $\tau_v^t$ is drawn uniformly from $\Permutations_{v}$ and independently from the rest of the silos. The permuted samples $\Zpool^{\vtau^t}=\{\Zpoolv^{\tau_v^t}\}_{v \in \Set{\Gdims}}$ are used to compute the local test statistics $\{\MMDemp^2(\Hilbert,\Zpoolv^{\tau_v^{t}})\}_{v=1}^{\Gdims}$, $\{\MMDempun^2(\Hilbert,\Zpoolv^{\tau_v^{t}})\}_{v=1}^{\Gdims}$. These local statistics are then aggregated to generate $U^{(t)}=\MMDempun^2(\Ghilbert,\Zpool^{\vtau^t})$ and $V^{(t)}=\MMDemp_{\max}^2(\Ghilbert,\Zpool^{\vtau^t})$.
\begin{algorithm}[H]
\small
   \caption{\textbf{-- Test $\phi_{\alpha}^{\operatorname{sparse}}$}}\label{alg:test_sparse}
\begin{algorithmic}[1]
   \STATE {\bfseries Input:}
   $\Zpool=\{\Zpoolv=(X_{v},X'_v)\}_{v \in \Set{\Gdims}}$: all datasets; \\
 \STATE  \hspace*{\algorithmicindent}  $T\in \N^*$: number of random permutations ;\\
\STATE \hspace*{\algorithmicindent}  $\alpha \in (0,1)$: level of the test;\\
\STATE \hspace*{\algorithmicindent} $\KernelFunc(\cdot,\cdot)$: reproducing kernel of $\Hilbert$;\\ %
\STATE {\bfseries Output:} test decision in $\{0,1\}$, with $1$ indicating rejection. 
\vspace{1.3mm}
\hrule
\vspace{1.3mm}
\STATE  Compute the global statistic $U^{(0)}=\MMDempun^2(\Ghilbert,\Zpool)$ \\  (\Eq{eq:dense_estimator}). 

\STATE Compute the global statistic $V^{(0)}=\MMDemp_{\max}^2(\Ghilbert,\Zpool)$ \\(\Eq{eq:sparse_estimator}).
\FOR{each $t \in \Set{T}$}
\FOR{each $v\in \Set{\Gdims}$}
\STATE Independently sample the permutation $\tau_v^{t}$ uniformly from $\Permutations_v$.
\STATE Obtain the permuted dataset $\Zpoolv^{\tau_v^{t}}$.
\STATE Compute the local statistic $\MMDempun^2(\Hilbert, \Zpoolv^{\tau_v^{t}})$ \\ (\Eq{eq:unbiased_MMD}).

\STATE Compute the local statistic $\MMDemp^2(\Hilbert, \Zpoolv^{\tau_v^{t}})$ \\(\Eq{eq:variational_formulation_MMD}).

\ENDFOR
\STATE Compute the global test statistics:
\begin{equation*}
\begin{aligned}
\hspace{-2em} U^{(t)}= \sum_{v=1}^{\Gdims} \MMDempun^2(\Hilbert, \Zpoolv^{\tau_v^{t}}), \
V^{(t)}= \max_{v \in \Set{\Gdims}}  \frac{\MMDemp^2(\Hilbert,\Zpoolv^{\tau_v^{t}})}{\eta_v}.  
\end{aligned}
\end{equation*}
\ENDFOR
\STATE Compute the threshold $S_{\frac{\alpha}{2}}$ as follows: 
\begin{equation*}
\begin{aligned}
 \hspace{-1em} S_{\frac{\alpha}{2}} &= \inf\left\{ u \in \R \mid 1-\frac{\alpha}{2} \leq \frac{1}{T+1} \sum_{t=0}^T \Ind{U^{(t)} \leq u} \right\} \\
 &= U_{\left[\ceil{(T+1)(1-\frac{\alpha}{2})}\right]}.
\end{aligned}
\end{equation*}
\STATE Compute the threshold $t_{\frac{\alpha}{2}}$ as follows: 
\begin{equation*}
\begin{aligned}
 \hspace{-1em} t_{\frac{\alpha}{2}} &= \inf\left\{ u \in \R \mid 1-\frac{\alpha}{2} \leq \frac{1}{T+1} \sum_{t=0}^T \Ind{V^{(t)} \leq u} \right\} \\
 &= V_{\left[\ceil{(T+1)(1-\frac{\alpha}{2})}\right]}.
\end{aligned}
\end{equation*}
\STATE Return $\Ind{U^{(0)} > S_{\frac{\alpha}{2}}} \vee \Ind{V^{(0)} > t_{\frac{\alpha}{2}}}$. 
\end{algorithmic}
\end{algorithm}
  
We let $U^{(0)}$ and $V^{(0)}$ denote the global statistics computed on the original dataset. Finally, we set $S_{\alpha}= U_{[\ceil{(T+1)(1-\alpha)}]}$ and $t_{\alpha}=V_{[\ceil{(T+1)(1-\alpha)}]}$, where the subscript $[\ceil{(T+1)(1-\alpha)}]$ denotes the $\ceil{(T+1)(1-\alpha)}$-th order statistic of 
$(U^{(t)})_{t=0}^{T}$ and $(V^{(t)})_{t=0}^{T}$, respectively. A full implementation of the test  $\phi^{\operatorname{sparse}}_{\alpha}(\Zpool)$, including the permutation-based approximation of the thresholds $S_{\frac{\alpha}{2}}$ and $t_{\frac{\alpha}{2}}$, is provided in \Alg{alg:test_sparse}.

The following lemma states that 
\Alg{alg:test_sparse} results in a level-$\alpha$ test for every $T \in \N^*$. The proof is presented in Appendix \ref{sec_type_I_error}. The main step consists of showing that our permutation procedure generates statistics $\{U^{(t)}\}_{t=0}^{T}$ and $\{V^{(t)}\}_{t=0}^{T}$ that are exchangeable under the null hypothesis. 

 \begin{lemma}{\label{lemma:type_I_error_sparse}} 
Let $\alpha \in (0,1)$, $T \in \N^*$. Consider the test $\phi_{\alpha}^{\operatorname{sparse}}$ defined in \Expr{eq:test_sparse}, with thresholds $S_{\frac{\alpha}{2}}$ and $t_{\frac{\alpha}{2}}$ computed as in \Alg{alg:test_sparse}. If Assumption \ref{ass:independence} holds, then, under the global null hypothesis:  
\begin{equation*}
\expec\left[\phi_{\alpha}^{\operatorname{sparse}}(\Zpool)\right]\leq \alpha.
\end{equation*}
\end{lemma}

\inlinetitle{Computational complexity of  \Alg{alg:test_sparse}}{.} The main bottleneck is the computation of the local test statistics, which scales quadratically with the number of observations at each silo. Thus, the total cost is of order $O(T \Gdims n_{\max}^2)$ with $n_{\max}= \max_{v \in \Set{\Gdims}} \max\{\Nref_v,\Ntest_v\}$. For computational reasons, we may be tempted to fix $T$ at a small value. However, too few permutations may reduce the sensitivity of the test. Theorem \ref{thm:minimum_separation_sparse} identifies a sufficient lower bound on $T$ under which permutation calibration does not compromise the minimum separation radius of the test.

\subsection{Minimum separation radius}{\label{sec:minimum separation radius}}

By definition \ref{eq:minimum_separation_radius}, the minimum separation radius of our level-$\alpha$ test $\phi_{\alpha}^{\operatorname{sparse}}$ provides an upper bound on the corresponding minimax separation radius of the statistical testing problem \ref{eq:kernel_sparse_hypothesis_test}. Then $\phi_{\alpha}^{\operatorname{sparse}}$ will be optimal if its minimum separation radius matches the lower bound stated in Theorem \ref{theorem_2_lowerbound}. An upper bound of minimum separation radius of $\phi_{\alpha}^{\operatorname{sparse}}$ is given in Theorem \ref{thm:minimum_separation_sparse}, whose proof is detailed in Appendix \ref{sec:thm_2} and relies on the following additional technical assumption.

\begin{assumption}{\label{ass:sample_size}} Let us assume there exists $\epsilon \geq 1$, such that: 
\begin{equation*}
   \frac{\max\{ \Nref_v,\Ntest_v\}}{\min\{\Nref_v,\Ntest_v\}} \leq \epsilon \quad \forall \  v \in \Set{\Gdims},
\end{equation*}
and that $\Nref_v,\Ntest_v \geq 2$ $\forall v \in \Set{\Gdims}$.
\end{assumption}
\begin{theorem}{\label{thm:minimum_separation_sparse}} 
Let $\alpha \in (0,1)$, $\beta \in (0,1-\alpha)$, $\Gdims \geq 3$. Consider the test $ \phi^{\operatorname{sparse}}_{\alpha}(\Zpool)$ defined in \Expr{eq:test_sparse} for the hypothesis testing problem \ref{eq:kernel_sparse_hypothesis_test}, with alternative class $\Fspace$ as in \Expr{eq:fspace_sparcity_k}. Suppose that the thresholds $S_{\frac{\alpha}{2}}$, $t_{\frac{\alpha}{2}}$ are computed with $T \geq \frac{72}{\alpha^2}\log\left(\frac{4}{\beta} \right)$ permutations and that Assumptions \ref{ass:k_measurability_boundedness}-\ref{ass:independence}, and \ref{ass:sample_size} hold, then there exists $C_3(\alpha,\beta)>0$ such that: 
\begin{equation*}
\begin{aligned}
&\rho\left(\phi^{\operatorname{sparse}}_{\alpha} ,\Fspace, \beta,(\Nref_v)_{v=1}^{\Gdims}, (\Ntest_v)_{v=1}^{\Gdims}\right) \\
& \quad \leq C_3(\alpha,\beta) \left[  \sqrt{\log\left( \Gdims \right)} \Sigma_{\Gdims-k,k} \wedge \norm{(\eta_v)_{v=1}^{\Gdims}}^{\frac{1}{2}} \right].
\end{aligned}
\end{equation*}
\end{theorem}
The proof of Theorem \ref{thm:minimum_separation_sparse} identifies conditions on the global signal $\MMD(\Ghilbert,\PG,\QG)$ under which the 
Type II error of $\phi_{\alpha}^{\operatorname{sparse}}$ is at most $\beta$. As an intermediate step, we control the Type II errors of the tests $\phi_{\alpha}^{\max}$ and $\phi_{\alpha}^{\operatorname{sum}}$. For this purpose, we study how the test statistic $\MMDempun^2(\Ghilbert,\Zpool)$ concentrates around its expected value and the approximation properties of the thresholds $S_{\alpha}$ and $t_{\alpha}$ computed via permutations. 

Theorem \ref{thm:minimum_separation_sparse} upper-bounds the 
minimum separation radius of $\phi^{\operatorname{sparse}}_{\alpha}$ by the minimum of two terms corresponding to upper bounds on the minimum separation radii of the auxiliary tests $\phi_{\frac{\alpha}{2}}^{\max}$ and $\phi_{\frac{\alpha}{2}}^{\operatorname{sum}}$. The theorem shows how 
combining both tests enables $\phi^{\operatorname{sparse}}_{\alpha}$ to adapt to the sparsity regimes described in \Sec{sec:lowerbounds} and to heterogeneous sample sizes. To assess whether the test is minimax optimal,  
we compare this upper bound with the lower bound stated in Theorem \ref{theorem_2_lowerbound} across different sparsity regimes and patterns of sample-size heterogeneity.  \Tab{tab:minimax_rates} and  \Tab{tab:minimax_rates_2} summarize the results. 
\begin{table*}[th]
\caption{\small{Lower (\textbf{LB}) and upper (\textbf{UB}) bounds on the minimax separation radius for different levels of sparsity and equal sample sizes. When both bounds coincide up to multiplicative factors, we report the minimax separation radius. All results are presented up to multiplicative constants depending on $\alpha,\beta$.}}
\label{tab:minimax_rates}
\vspace{3mm}
\footnotesize
\centering%
\begin{tabular}{c | c c c}
\textbf{Sample-size } & \multicolumn{3}{c}{\textbf{Regime}} \\
\hline
\hline
 & \textbf{Sparse} & \textbf{Balanced} & \textbf{Dense}  \\
 & $k=\Gdims^{\gamma}, \gamma \in [0,\frac{1}{2})$ & $k=\frac{\sqrt{\Gdims}}{g(\Gdims)}$ & $k= \Gdims^{\gamma}, \gamma \in [\frac{1}{2},1] $ \\
& $n=\Omega(\log(N))$ & $n=\Omega(\log(g(\Gdims))$ & $\Nref \geq 2$   \\
\hline
\textbf{Equal sample-sizes} & \multirow{2}{*}{%
$\displaystyle \frac{\Gdims^{\frac{\gamma}{2}}}{\sqrt{\Nref}}\sqrt{\log(\Gdims)}$} & \textbf{LB}: $\frac{N^{\frac{1}{4}}}{\sqrt{\Nref g(\Gdims)}} \sqrt{\log(g(\Gdims))}$  &  \multirow{2}{*}{%
$\displaystyle \frac{\Gdims^{\frac{1}{4}}}{\sqrt{\Nref}}$}  \\
$\Nref_v=\Ntest_v=\Nref$ & & & \\
& & \textbf{UB}:  $\frac{N^{\frac{1}{4}}}{\sqrt{\Nref g(\Gdims)}}  
\sqrt{\log(\Gdims)}$ & \ \\
& & & \\
\hline
\end{tabular}%
\end{table*}

\begin{table*}[th]
\caption{\small{Lower (\textbf{LB}) and upper (\textbf{UB}) bounds on the minimax separation radius for different levels of sparsity and polynomially decreasing sample sizes. When both bounds coincide up to multiplicative factors, we report the minimax separation radius. All results are presented up to multiplicative constants depending on $\alpha,\beta$, and $ \delta$.}}
\label{tab:minimax_rates_2}
\vspace{3mm}
\footnotesize
\centering%
\begin{tabular}{c | c c c}
\textbf{Sample-size} & \multicolumn{3}{c}{\textbf{Regime}} \\
\hline
\hline
 & \textbf{Sparse} & \textbf{Balanced} & \textbf{Dense}  \\
 & $k=\Gdims^{\gamma}, \gamma \in [0,\frac{1}{2})$ & $k=\frac{\sqrt{\Gdims}}{g(\Gdims)}$ & $k= \Gdims^{\gamma}, \gamma \in [\frac{1}{2},1] $ \\
& $\Nref_{\min} =\Omega(\log(N))$ & $\Nref_{\min}=\Omega(\log(g(\Gdims)))$ & $\Nref_{\min} \geq 2$   \\
\hline 
Polynomially decreasing & \multirow{2}{*}{%
$\displaystyle \frac{\Gdims^{\frac{\delta+\gamma}{2}}}{\sqrt{\Nref}}\sqrt{\log(\Gdims)}$} & \textbf{LB}: $\frac{N^{\frac{1+2\delta}{4}}}{\sqrt{\Nref g(\Gdims)}} \sqrt{\log(g(\Gdims))}$ & \multirow{2}{*}{%
$\displaystyle \frac{\Gdims^{\frac{1+2 \delta}{4}}}{\sqrt{\Nref}}$}  \\
$\Nref_v=\Ntest_v=\Nref v^{-\delta},\ \delta>0$ &   & &   \\
$\Nref_{\min} = n N^{-\delta}$&  & \textbf{UB}:  $\frac{N^{\frac{1+2 \delta}{4}}}{\sqrt{\Nref g(\Gdims)}}  
\sqrt{\log(\Gdims)} $ & \\
& & & \\
\hline
\end{tabular}%
\end{table*}

\begin{figure*}[th]
\centering
\includegraphics[width=\textwidth]{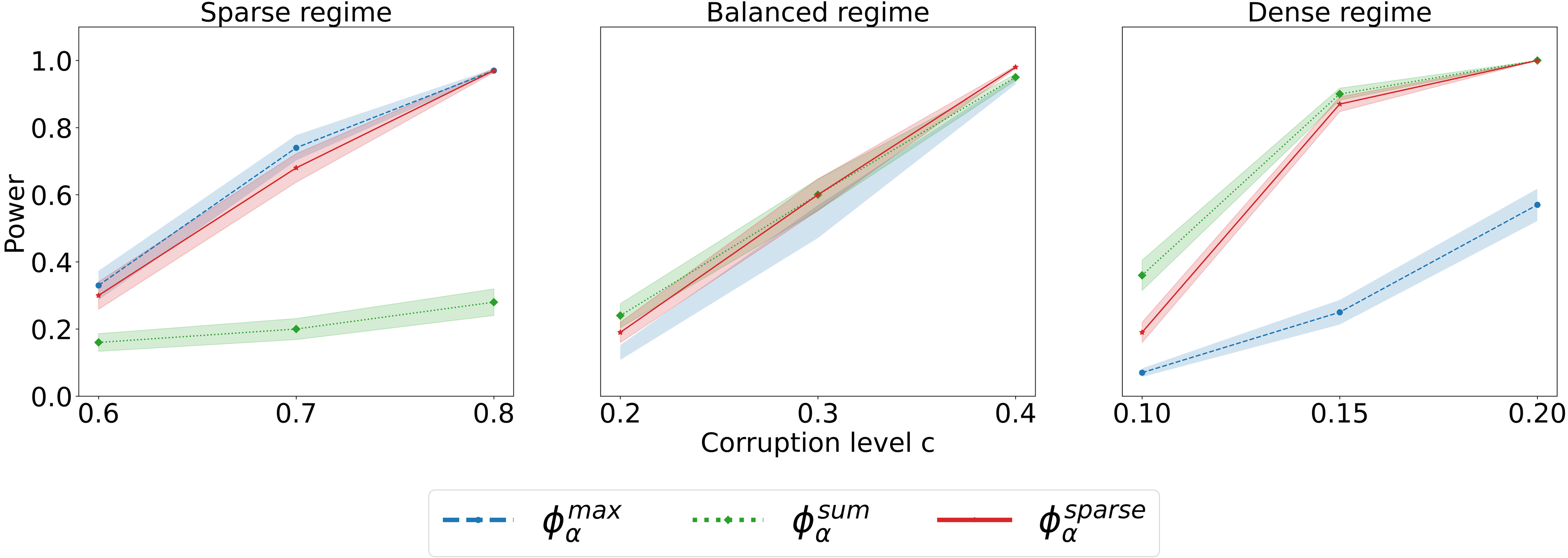}
\caption{\small{Power of the $\alpha=0.05$-level tests $\phi^{\operatorname{sparse}}_{\alpha}(\Zpool)=\phi_{\frac{\alpha} {2}}^{\operatorname{sum}}(\Zpool) \vee   \phi_{\frac{\alpha}{2}}^{\max}(\Zpool)$, $\phi_{\alpha}^{\operatorname{sum}}(\Zpool)$, and $\phi_{\alpha}^{\max}(\Zpool)$ for testing the null hypothesis that none of the $\Gdims=50$ silos is corrupted against alternatives under which exactly $k$ silos are corrupted. We vary the number of corrupted silos $k$ and the corruption level $c$ as follows: (Left) $k=1$ and $c \in \{0.6,0.7,0.8\}$. (Middle) $k=7$ and $c \in \{0.2,0.3,0.4\}$. (Right) $k=50$ and $c \in \{0.10,0.15,0.20\}$. The number of observations available for each distribution at each silo ranges from $44$ to $149$, with a mean of $121.2$ and a standard deviation of $18.34$. Power is estimated using $100$ Monte Carlo simulations, and the shaded regions represent $95\%$ confidence intervals.
}}
\label{fig:power_comparison}
\end{figure*}

According to \Tab{tab:minimax_rates} and \Tab{tab:minimax_rates_2}, $\phi^{\operatorname{sparse}}_{\alpha}$ is minimax optimal in the sparse and dense regimes for both sample-size configurations considered. In the balanced regime, it is near-minimax optimal up to a logarithmic factor, under equal and polynomially decreasing sample sizes.  Overall, greater sample-size heterogeneity, that is, larger values of $\delta>0$, makes the testing problem harder.

When the sample size decreases exponentially fast as described in \Sec{sec:lowerbounds}, $\phi^{\operatorname{sparse}}_{\alpha}$ is minimax optimal, and the minimax separation radius depends mainly on the silo with the fewest observations $\rho^*(\Fspace,\beta,  (\Nref_v)_{v=1}^{\Gdims}, (\Ntest_v)_{v=1}^{\Gdims}) \asymp \frac{1}{\sqrt{\Nref_{\min}}}= \frac{e^{\delta\frac{\Gdims}{2}}}{\sqrt{\Nref}}$ independently of the sparsity pattern.

\section{EXPERIMENTS}

We illustrate the empirical behaviour of $\phi^{\operatorname{sparse}}_{\alpha}$ using the FEMNIST dataset, which is a benchmark for classification in federated learning \citep{Caldas2018}. FEMNIST contains images of handwritten characters drawn by 3550 different subjects; each observation is a $28 \times 28$ grayscale image, equivalently a flattened vector of dimension $d=784$. The dataset presents the heterogeneity expected in a federated setting, as the image-generating distribution and sample size vary from writer to writer. In our experiments, we select $50$ different writers, each representing a different silo. Then, we 
divide the images associated with each writer into two samples $X_v$ and $X'_v$ of approximately equal size. To illustrate our test's behaviour in different sparsity regimes, we set $k \in \{1,7,50\}$. For each $k$, we select $k$
writers and replace a proportion $c \in [0,1]$ of the observations in $X'_v$ with images from a different writer not included among the initial $50$. We then test the null hypothesis of no corrupted silos against the alternative under which $k$ silos are corrupted. Detection becomes easier as $c$ increases for a fixed $k$. 

We compare the power of 
$\phi^{\operatorname{sparse}}_{\alpha}$, $\phi^{\operatorname{sum}}_{\alpha}$ and $\phi^{\max}_{\alpha}$ across sparsity and corruption levels. All tests use a Gaussian kernel with the bandwidth parameter $\sigma^2$ chosen via a variant of the median heuristic adapted to the federated setting and using one third of the data held out from testing.  More precisely, at each silo, we compute the median of the distances between the held-out observations in $\Xref_v$ and $\Xtest_v$, let us call the resulting value $\hat{\sigma}_v$. We then fix $\sigma$ as the median of $(\hat{\sigma}_v)_{v=1}^{\Gdims}$. 
In this way, we avoid raw-data sharing and only need to aggregate local statistics.

We calibrate the test at level $\alpha=0.05$ with 200 rounds of permutations. \Fig{fig:power_comparison} presents the power for each test along with a 95\% confidence interval computed using 100 Monte Carlo simulations. 

\Fig{fig:power_comparison} illustrates phenomena predicted by Theorems \ref{theorem_2_lowerbound} and \ref{thm:minimum_separation_sparse}. When $\Gdims$ and $(\eta_v)_{v=1}^{\Gdims}$ remain fixed, the behaviour of the tests is mostly driven by the global signal $\MMD^2(\Ghilbert,\PG,\QG)$, controlled by $c$, and the sparsity parameter $k$. When $k=1$ and all the signal accumulates in a unique silo, $\phi^{\operatorname{sparse}}_{\alpha}$ and $\phi^{\max}_{\alpha}$ have the best performance. In the balanced regime, $k=7$, the three tests have similar power, with overlapping confidence intervals. In the dense regime, when all the silos are corrupted at a small proportion $c$, $\phi^{\operatorname{sparse}}_{\alpha}$ and $\phi^{\operatorname{sum}}_{\alpha}$ are the most competitive. In all regimes, the test $\phi^{\operatorname{sparse}}_{\alpha}$ 
adapts effectively to the different sparse regimes and benefits from combining two different global test statistics.

\section{CONCLUSION}

In this paper, we formulate a federated extension of the two-sample testing problem (\Sec{sec:problem_statement}) as a problem of sparse signal detection in a product RKHS. This perspective allows us to derive minimax separation rates reflecting the interaction between the number of silos with $P_v\neq Q_v$,  sample-size heterogeneity, and the total number of silos. In addition, we propose a federated test that adapts to unknown sparsity and achieves minimax or near-minimax separation rates. As future work, we would like to extend our framework to provide privacy-preserving guarantees or to address other federated testing problems.

\bibliography{References}


\newpage

\clearpage
\appendix

\onecolumn

\aistatstitle{Supplementary Materials}

\section{MAXIMUM MEAN DISCREPANCY ON $\Ghilbert$}{\label{app:mean_discrepancy_G}}

In this section, we detail some of the properties of the kernel-based discrepancy defined in \Eq{eq:discrepancy_measure_1} that will enhance the analysis of the statistical testing problem \ref{eq:kernel_sparse_hypothesis_test}. We start with the proof of Lemma~\ref{eq:MMD_G}. 

\inlinetitle{Proof of Lemma~\ref{eq:MMD_G}}{.}

\begin{proof}
We rewrite Optimization Problem~\ref{eq:discrepancy_measure_1} in terms of kernel mean embeddings: 
\begin{equation*}
\begin{aligned}
 \MMD(\Ghilbert,\mathbf{P},\mathbf{Q})
 &=
 \sup_{\f \in \Ghilbert, \normG{\f}\leq 1}
 \sum_{v=1}^{\Gdims}
 \left(\dotH{f_v}{\meanPv}
 -\dotH{f_v}{\meanQv}
 \right) =  \sup_{\f \in \Ghilbert, \normG{\f}\leq 1}  \dotG{\f}{\meanP-\meanQ} = \normG{\meanP-\meanQ},
\end{aligned}
\end{equation*}
where the second expression follows from \Expr{eq:dotproduct_norm} and the definition of $\meanP,\meanQ\in \Ghilbert$, and the last one is a consequence of the Cauchy-Schwarz inequality. Equivalently, 
\begin{equation}{\label{eq:discrepancy_measure_1_1}}
 \MMD^2(\Ghilbert,\PG,\QG)
 =
 \sum_{v=1}^{\Gdims} \normH{\meanPv-\meanQv}^2
 =
 \sum_{v=1}^{\Gdims} \MMD^2(\Hilbert,\Pv,\Qv).
\end{equation}

Notice that \Expr{eq:discrepancy_measure_1_1} implies that, if
$\MMD^2(\Ghilbert,\PG,\QG)=0$, then
$\meanPv=\meanQv$ for every $v \in \SetN$. By
Assumption~\ref{ass:characteristic}, $P_v=Q_v$ for every $v \in \SetN$.
Conversely, if $P_v=Q_v$ for every $v \in \SetN$, then
$\meanPv=\meanQv$ for every $v \in \SetN$, and as a consequence
$\MMD^2(\Ghilbert,\PG,\QG)=0$.
\end{proof}

\begin{lemma}{\label{lemma:MMD_F_projection}} Under Assumptions \ref{ass:k_measurability_boundedness}--\ref{ass:characteristic}, let $\Fhilbert \subset \Ghilbert$ be a closed linear subspace and denote by $\Pi_{\Fhilbert}$ the orthogonal projection onto $\Fhilbert$, and let us define the discrepancy measure:
\begin{equation}{\label{eq:discrepancy_measure_2_1}}
 \MMD(\Fhilbert,\mathbf{P},\mathbf{Q})
 =
 \sup_{\substack{\f \in \Fhilbert \\ \normG{\f}\leq 1}}
 \sum_{v=1}^{\Gdims}
 \left(
 \expec_{P_v}[f_v(X_v)]
 -
 \expec_{Q_v}[f_v(X'_v)]
 \right).
\end{equation}
Then the following holds: 
\begin{equation*}
\MMD^2(\Fhilbert,\PG,\QG)=\normG{\Pi_{\Fhilbert}(\meanP-\meanQ)}^2.  
\end{equation*}
\end{lemma}
\begin{proof}
Let $f \in \Fhilbert$. By the properties of the orthogonal projection: 
\begin{equation*}
    \dotG{\f}{\meanP-\meanQ}=  \dotG{\f}{\Pi_{\Fhilbert}(\meanP-\meanQ)}+\dotG{\f}{[\IdG-\Pi_{\Fhilbert}](\meanP-\meanQ)} = \dotG{\f}{\Pi_{\Fhilbert}(\meanP-\meanQ)},
\end{equation*}
which implies that: 
\begin{equation*}
 \MMD(\Fhilbert,\mathbf{P},\mathbf{Q})
 =
 \sup_{\f \in \Fspace, \normG{\f}\leq 1}
 \dotG{\f}{\meanP-\meanQ} =\sup_{\f \in \Fspace, \normG{\f}\leq 1}
 \dotG{\f}{\Pi_{\Fhilbert}(\meanP-\meanQ)}.
\end{equation*}
If $\normG{\Pi_{\Fhilbert}(\meanP-\meanQ)}=0$, then
$\Pi_{\Fhilbert}(\meanP-\meanQ)=0$ and
$\MMD(\Fhilbert,\mathbf{P},\mathbf{Q})=0$. 

Otherwise, we have: 
\begin{equation*}
 \MMD(\Fhilbert,\mathbf{P},\mathbf{Q})
 = \frac{\normG{\Pi_{\Fhilbert}(\meanP-\meanQ)}^2}{\normG{\Pi_{\Fhilbert}(\meanP-\meanQ)}}= \normG{\Pi_{\Fhilbert}(\meanP-\meanQ)}.
\end{equation*}
In any case, the result stated in the lemma follows. 
\end{proof}

As a consequence of the previous lemma, the following Pythagorean identity holds:
\begin{equation}{\label{eq:pythagoras}}
   \MMD^2(\Ghilbert,\PG,\QG)
   =
   \MMD^2(\Fhilbert,\PG,\QG)
   +
   \MMD^2(\Fhilbert^{\perp},\PG,\QG),
\end{equation}
where $\Fhilbert^{\perp}$ denotes the orthogonal complement of $\Fhilbert$ in $\Ghilbert$.

Notice that the space $\Fspace_{\m}$ defined in \Eq{eq:espace_Fm} for $\m \in \Modelkn$ is a closed linear subspace of $\Ghilbert$. Then, by  Lemma~\ref{lemma:MMD_F_projection} and using the notation $\Pi_{\theta}:=\Pi_{\Fspace_{\m}}$, we have: 
\begin{equation*}
   \MMD^2(\Fspace_{\m},\PG,\QG)= \normG{\Pi_{\m}(\meanP-\meanQ)}^2 = \sum_{v \in \m}\normH{\meanPv-\meanQv}^2. 
\end{equation*}
Moreover, if $\meanP-\meanQ \in \Fspace_{\m}$, Identity \ref{eq:pythagoras} implies: 
\begin{equation}{\label{eq:MMD_in_Fm}}
\MMD^2(\Ghilbert,\PG,\QG) = \MMD^2(\Fspace_{\m},\PG,\QG)=\sum_{v \in \m}\normH{\meanPv-\meanQv}^2.  
\end{equation}

\section{LOWER BOUNDS ON THE MINIMAX SEPARATION RADIUS}{\label{app:lower_bounds}}

We start by describing the line of reasoning to derive lower bounds on the minimax separation radius of the testing problem \ref{eq:sparse_hypothesis_test}. Then, we apply this strategy to prove Theorem \ref{theorem_2_lowerbound} and the auxiliary result stated in Theorem \ref{theorem_1_lowerbound}. The proof strategy builds on the technique first introduced by \cite{Baraud2002} for testing in signal processing under Gaussian noise. 

Let us define a space of probability measures: 
\begin{equation*}
    \Pspace(\Fspace,\rho)= \left\{ ((P_v,Q_v))_{v=1}^{\Gdims} \in \left(\Pspace(\X)\times \Pspace(\X)\right)^{\Gdims}  \middle| \meanP-\meanQ \in \Fspace,  \ \ \MMD(\Ghilbert,\PG,\QG) \geq \rho>0 \right\}.
\end{equation*}
Notice that if $\Pspace' \subset \Pspace(\Fspace,\rho)$, we can lower-bound the Type II error of $\alpha$-level tests uniformly over the class $\Pspace(\Fspace,\rho)$ as follows: 
\begin{equation*}
\begin{aligned}
   \inf_{\phi_{\alpha} \in \Phi_{\alpha}} \sup_{((P_v,Q_v))_{v=1}^{\Gdims} \in \Pspace(\Fspace,\rho)} \prob_{\PG,\QG }\left(\phi_{\alpha}=0 \right)  &\geq   \inf_{\phi_{\alpha} \in \Phi_{\alpha}} \sup_{((P_v,Q_v))_{v=1}^{\Gdims} \in \Pspace'  } \prob_{\PG,\QG}\left(\phi_{\alpha}=0 \right). \\
\end{aligned}
\end{equation*}
To further lower-bound this expression, let $\mu_{\rho}$ be some probability measure on $\Pspace'$, and define the mixture measure $\prob_{\mu_{\rho}}= \int \prob_{\PG,\QG} d\mu_{\rho}(((P_v,Q_v))_{v=1}^{\Gdims})$. Notice that $\prob_{\mu_{\rho}}(\cdot)$ defines a probability measure on the sample space.  
Then, choose pairs of probability measures $((P_{v,0},P_{v,0}))_{v=1}^{\Gdims}  \in \left(\Pspace(\X)\times \Pspace(\X)\right)^{\Gdims}$ satisfying the null hypothesis, and denote by 
$\PG_0$ the product measure $\prob_0=\bigotimes_{v=1}^{\Gdims}\left( P_{v,0}^{\otimes \Nref_v } \otimes P_{v,0}^{\otimes \Ntest_v }\right)$. Using these elements, we deduce that:
\begin{equation*}
\begin{aligned}
    \inf_{\phi_{\alpha} \in \Phi_{\alpha}} \sup_{((P_v,Q_v))_{v=1}^{\Gdims} \in \Pspace'  } \prob_{\PG,\QG}\left(\phi_{\alpha}(\Zpool)=0 \right) &\geq \inf_{\phi_{\alpha} \in \Phi_{\alpha}} \prob_{\mu_{\rho}}\left(\phi_{\alpha}(\Zpool)=0 \right)  \\
    & \geq  1- \alpha - \sup_{A|\prob_0(A) \leq \alpha} \left( \prob_{\mu_{\rho}}(A) -   \prob_0(A)   \right) \\
    &  \geq 1- \alpha - \operatorname{TV}(\prob_{\mu_{\rho}},\prob_0),
\end{aligned}
\end{equation*}
where $\operatorname{TV}$ denotes the total variation norm. 

Under the assumption that $\prob_{\mu_{\rho}}$ is absolutely continuous with respect to $\prob_0$, we can define the likelihood-ratio associated with the dataset $\Zpool$ as: 
\begin{equation}{\label{eq:likelihood_ratio}}
    L(\Zpool)= \frac{d \prob_{\mu_{\rho}}}{d\prob_0}( \Zpool). 
\end{equation}
Following the same reasoning as \cite{Baraud2002}, we can prove that the condition:  
\begin{equation}{\label{eq:condition_lratio}}
\ln\left(\expec_{\prob_0}\left[L^2(\Zpool) \right] \right) \leq \ln(1+ 4(1-\alpha-\beta)^2):= C(\alpha,\beta),
\end{equation}
implies that: 
\begin{equation*}
  \inf_{\phi_{\alpha} \in \Phi_{\alpha}} \sup_{((P_v,Q_v))_{v=1}^{\Gdims} \in \Pspace(\Fspace,\rho)} \prob_{\PG,\QG }\left(\phi_{\alpha}=0 \right) \geq 1- \alpha - \operatorname{TV}(\prob_{\mu_{\rho}},\prob_0) \geq \beta.  
\end{equation*}
In other words, given the definition of the minimax separation radius (\Expr{eq:minimax_separation_radius}), \Expr{eq:condition_lratio} implies: 
\begin{equation*}
   \rho^*(\Fspace,\beta,  (\Nref_v)_{v=1}^{\Gdims}, (\Ntest_v)_{v=1}^{\Gdims}) \geq \rho. 
\end{equation*}
In a nutshell, to lower-bound the minimax separation radius, we construct a class $\Pspace' \subset  \Pspace(\Fspace,\rho)$, a probability measure $\mu_{\rho}$ supported on $\Pspace' $ ,   and identify a probability measure $\prob_0$, such that \Ineq{eq:condition_lratio} holds. 

\inlinetitle{Defining an auxiliary testing problem}{.} Let us for the moment focus on the following variant of the testing problem \ref{eq:kernel_sparse_hypothesis_test}:
\begin{equation}{\label{eq:kernel_sparse_hypothesis_test_2}}
\begin{aligned}
 \Hnull: \meanP=\meanQ \quad \text{vs} \quad &\Halt: (\meanP-\meanQ) \in \Fspace_D, \ \ \MMD(\Ghilbert,\PG,\QG) \geq \rho>0, 
 \end{aligned}
\end{equation}
with $D \in \Set{\Gdims}$ and: 
\begin{equation}{\label{eq:functional_espace_D}}
    \Fspace_{D}= \{\f= (f_1,\dots,f_{\Gdims}) \in \Ghilbert \mid f_v=0 \ \text{if} \  v > D\},
\end{equation}
In other words, we test the null hypothesis that all the entries of $\meanP-\meanQ \in \Ghilbert$ are $0$ for all the silo locations, against a class of alternatives where the entries associated with silos having indices strictly bigger than $D$ are $0$. Recall that, by assumption, the silos are indexed such that $\eta_1 \leq \dots \eta_{\Gdims}$, with $\eta_v=\frac{\Nref_v+\Ntest_v}{\Nref_v \Ntest_v}$ for all $v \in \Set{\Gdims}$. 

\begin{theorem}{\label{theorem_1_lowerbound}}
Consider the hypothesis testing problem \ref{eq:kernel_sparse_hypothesis_test_2} with $\Fspace=F_{D}$ for $D \in \SetN$, and $\alpha \in (0,1)$, $\beta \in (0,1-\alpha)$. If Assumptions \ref{ass:k_measurability_boundedness}-\ref{ass:translation_invariance_kernel} hold and $\Nref_v,\Ntest_v \geq 2$ $\forall v \in \Set{D}$, then 
\begin{equation*}
    \rho^{*}(\Fspace_{D},\beta,(\Nref_v)_{v=1}^{\Gdims},(\Ntest_v)_{v=1}^{\Gdims}) \geq  C_1(\alpha,\beta)  \norm{(\eta_v)_{v=1}^{D}}^{\frac{1}{2}}.
\end{equation*}
with:
\begin{equation*}
   C_1(\alpha,\beta)=  \min\left\{ \left(\frac{C(\alpha,\beta)}{2}\right)^{\frac{1}{4}},\frac{1}{\sqrt{2}} \right\} \sqrt{\kappa'}
\end{equation*}
\end{theorem}

\begin{proof}

We define our subclass of alternatives by exploiting ideas developed in \cite{Tolstikhin2017} to derive minimax rates for kernel mean embedding estimation. In particular, the authors showed that, for a kernel satisfying Assumptions \ref{ass:characteristic} and \ref{ass:translation_invariance_kernel} there exist two points $z_1,z_2 \in \R^{d}$ such that $h(0)-h(z_1-z_2) \geq \kappa'$. Let us then define the following discrete distribution: 
\begin{equation}{\label{eq:discrete_disgribution_null}}
   P_0(x)= \frac{1}{2} \Ind{x \in \{z_1,z_2\}} .
\end{equation}
We also define the discrete distribution $ P_{\delta_v,\epsilon}$ indexed by two parameters $\delta_v \in (0,\frac{1}{2}]$ and $\epsilon \in [-1,1]$: 
\begin{equation}{\label{eq:discrete_disgribution_alternative}}
    P_{\delta_v,\epsilon}(x)=P_0(x)+ \delta_v \epsilon \gamma(x), \ \text{with} \ \gamma(x)=\Ind{x=z_1}-\Ind{x=z_2}.
\end{equation}
Consider the set: 
\begin{equation*}
\begin{aligned}
\Pspace(D,\rho)  = \Biggl\{& ((P_v,Q_v))_{v=1}^{\Gdims} \in \left(\Pspace(\X)\times \Pspace(\X)\right)^{\Gdims}  \Bigg| \ \  P_v=P_{\delta_v,\epsilon_v}, \   Q_v=P_{\delta'_v,-\epsilon_v}  \ \text{if }  \ v \leq D \\
& \text{with} \ \ \epsilon_v \in \{1,-1\}, \ \delta_v=\frac{\rho }{\Nref_v \sqrt{ 2\kappa' \sum_{v=1}^{D} \eta_v^2} }, \ \  \delta_v'=\frac{\rho}{\Ntest_v\sqrt{2\kappa' \sum_{v=1}^{D} \eta_v^2} }   \\
&\text{and} \ \ P_v=Q_v=P_0 \ \text{if}  \ \  v > D \Biggl\},
\end{aligned}
\end{equation*}

We argue that if $((P_v,Q_v))_{v=1}^{\Gdims} \in \Pspace(D,\rho)$, then $\meanP-\meanQ \in \Fspace_{D}$ and 
$\MMD^2(\Ghilbert,\PG,\QG) \geq \rho^2$. The first claim is evident from the definition of $\Pspace(D,\rho)$. To verify the second claim, observe that for every $v \in \Set{D}$:
\begin{equation*}
 \meanPv-\meanQv= (\delta_v+\delta_v') \epsilon_v\left( \KernelFunc(z_1,\cdot) - \KernelFunc(z_2,\cdot)\right).
\end{equation*}
Then, as a consequence of Assumption \ref{ass:translation_invariance_kernel}, we obtain: 
\begin{equation}{\label{eq:mmd_distance_discrete_distributions}}
\norm{\meanPv-\meanQv}^2 =  2(\delta_v+\delta'_v)^2(h(0)-h(z_2-z_1)) \geq 2 \kappa'(\delta_v+\delta'_v)^2.   
\end{equation}
As $\meanP-\meanQ \in \Fspace_{D}$,  \Eq{eq:MMD_in_Fm} implies: 
\begin{equation}{\label{eq:gmmd_distance_discrete_distributions}}
\begin{aligned}
\MMD^2(\Ghilbert,\PG,\QG) &=\sum_{v=1}^{D} \norm{\meanPv-\meanQv}^2 \geq  2\kappa'  \sum_{v=1}^{D} (\delta_v+\delta'_v)^2 = \sum_{v=1}^{D} \frac{\rho^2 \left(\frac{1}{\Nref_v} +  \frac{1}{\Ntest_v}\right)^2}{\sum_{v=1}^{D} \eta_v^2} = \rho^2,
\end{aligned}
\end{equation}
that is $\Pspace(D,\rho) \subset  \Pspace(\Fspace_{D},\rho)$. 

To proceed with the proof,
we introduce the pairs of distributions $ ((P_0,P_0))_{v=1}^{\Gdims}$ satisfying the null hypothesis, with $P_0$ as in \Eq{eq:discrete_disgribution_null}. We define the class of alternatives by letting  $\vxi =(\xi_v)_{v=1}^{D}$ be a random vector whose components are independent Rademacher random variables. We then define the pair of distributions: 
\begin{equation*}
P_v^{\vxi}= P_{\delta_v,\xi_v}\Ind{v \in \Set{D}}+ P_0 \Ind{v \notin \Set{D}}, \quad   Q_v^{\vxi}=  P_{\delta_v',-\xi_v}\Ind{v \in \Set{D}}+ P_0 \Ind{v \notin \Set{D}}.
\end{equation*}
Clearly $((P_v^{\vxi},Q_v^{\vxi}))_{v=1}^{\Gdims} \in \Pspace(D,\rho)$. Therefore, the distribution of $((P_v^{\vxi},Q_v^{\vxi}))_{v=1}^{\Gdims}$ defines a probability measure $\mu_{\rho}$ on $\Pspace(D,\rho)$. 

We continue by computing the likelihood-ratio. Under Assumption \ref{ass:independence}, the likelihood of the dataset $\Zpool$ generated under $((P_0,P_0))_{v=1}^{\Gdims}$ takes the form: 
\begin{equation}{\label{eq:joint_distribution_null}}
\mathbf{p}_0(\Zpool)=\prod_{v=1}^{\Gdims} \left( \prod_{i=1}^{\Nref_v} P_{0}(X_{v,i})  \times \prod_{i=1}^{\Ntest_v} P_{0}(X'_{v,i}) \right), 
\end{equation}
while, under $((P_v^{\vxi},Q_v^{\vxi}))_{v=1}^{\Gdims} $, the likelihood of $\Zpool$ becomes: 

\begin{equation*}
\begin{aligned}
&\mathbf{p}_{\vxi}(\Zpool) \\
& = \prod_{v=1}^{\Gdims} \left(\prod_{i=1}^{\Nref_v} \left[P_{\delta_v,\xi_v}(X_{v,i}) \Ind{v \in \Set{D}}+ P_{0}(X_{v,i}) \Ind{v \notin \Set{D}}  \right]\times \prod_{i=1}^{\Ntest_v} \left[P_{\delta_v',-\xi_v}(X'_{v,i}) \Ind{v \in \Set{D}} + P_{0}(X'_{v,i}) \Ind{v \notin \Set{D}} \right] \right).
\end{aligned}
\end{equation*}
For $\vxi \in \{1,-1\}^{D}$, let us define the ratio:
\begin{equation*}
  L_{\xi}(\Zpool) = \frac{\mathbf{p}_{\vxi}(\Zpool)}{\mathbf{p}_0(\Zpool)} = \prod_{v=1}^{D}\left( \prod_{i=1}^{\Nref_v}( 1+ 2 \delta_v \xi_v \gamma(X_{v,i})) \times \prod_{i=1}^{\Ntest_v} (1-2 \delta_v' \xi_v \gamma(X'_{v,i}) ) \right).
\end{equation*}
Then, the likelihood-ratio $L(\Zpool)$ (\Eq{eq:likelihood_ratio}), can be written in terms of $L_{\vxi}(\Zpool)$ as follows: 
\begin{equation*}
L(\Zpool) =\expec_{\vxi}\left[  L_{\vxi}(\Zpool). \right]    
\end{equation*}
Thanks to Tonelli's theorem, we can change the order of integration: 
\begin{equation}{\label{eq:expectation_ratio_dense}}
\expec_{\mathbf{P}_0,\mathbf{P}_0}[L(\Zpool)^2]= \expec_{\mathbf{P}_0}\left[ \expec_{\mathbf{\xi}}\left[  L_{\xi}(\Zpool) \right]  \expec_{\mathbf{\xi'}}\left[  L_{\xi'}(\Zpool) \right]  \right]= \expec_{\xi,\xi'}\left[ \expec_{\mathbf{P}_0,\mathbf{P}_0}[L_{\xi}(\Zpool) L_{\xi'}(\Zpool)] \right].
\end{equation}
Observe that: 
\begin{equation}{\label{eq:factor_x_ratio_dense}}
\begin{aligned}
\expec_{P_0}\left[(1+2\xi_v\delta_v\gamma(X_{v,i}))(1+2 \xi'_v \delta_v\gamma(X_{v,i}))  \right]  &=  1 + 2 \expec_{P_0}\left[(\xi_v+\xi'_v)\delta_v \gamma(X_{v,i})\right] + 4  \expec_{P_0}\left[\xi_v \xi'_v \delta_v^2 \gamma(X_{v,i})^2\right]\\
  & =1 + 4 \delta_v^2 \xi_v \xi'_v.
\end{aligned}
\end{equation}
Similarly, we have: 
\begin{equation}{\label{eq:factor_xprime_ratio_dense}}
\expec_{P_0}\left[(1-2\xi_v\delta_v'\gamma(X'_{v,i}))(1-2 \xi'_v \delta_v'\gamma(X'_{v,i}))  \right] = 1+4 \delta_v'^2\xi_v \xi_v'.
\end{equation}
The independence assumption, together with \Exprs{eq:expectation_ratio_dense}, \ref{eq:factor_x_ratio_dense} and \ref{eq:factor_xprime_ratio_dense} imply:
\begin{equation*}
\begin{aligned}
     \expec_{\mathbf{P}_0,\mathbf{P}_0}[L(\Zpool)^2] &= \prod_{v=1}^{D} \left(\expec_{\xi_v,\xi_v'}\left[\left(1 + 4 \delta_v^2 \xi_v \xi'_v \right)^{\Nref_v} \left(1 + 4 (\delta'_v)^2 \xi_v \xi'_v \right)^{\Ntest_v}  \right] \right)\\
     & =\prod_{v=1}^{D} \frac{1}{2} \left( (1+ 4 \delta_v^2)^{\Nref_v} (1+ 4 (\delta'_v)^2)^{\Ntest_v} + (1- 4 \delta_v^2)^{\Nref_v} (1- 4 (\delta'_v)^2)^{\Ntest_v} \right) \\
     & \leq \prod_{v=1}^{D} \frac{1}{2} \left( \exp\left( 4 \left( \delta_v^2 \Nref_v +(\delta'_v)^2 \Ntest_v  \right) \right) + \exp\left( - 4 \left( \delta_v^2 \Nref_v +(\delta'_v)^2 \Ntest_v  \right) \right)  \right) \\
     & = \prod_{v=1}^{D} \cosh\left( 4(\delta_v^2 \Nref_v + \delta_v'^2 \Ntest_v) \right)  \leq \exp\left( \sum_{v=1}^{D} 8 (\delta_v^2 \Nref_v+(\delta'_v)^2 \Ntest_v)^2 \right),
\end{aligned}
\end{equation*}
where we have used the well-known inequalities  $1+u \leq \exp(u)$  and $\cosh(u) \leq \exp\left(\frac{u^2}{2} \right)$ for $u \in \R$.

As detailed at the beginning of this section, the result would follow as long as:
\begin{equation}{\label{eq:ineq_rho_c_dense}}
\sum_{v=1}^{D} 8 (\delta_v^2 \Nref_v+(\delta'_v)^2 \Ntest_v)^2  \leq C(\alpha,\beta)  \iff  \sum_{v=1}^{D} \frac{ 8  \rho^4 \eta_v^2}{\left(2 \kappa' \sum_{v=1}^{D} \eta_v^2\right)^2} \leq C(\alpha,\beta) \iff  \rho \leq \left(\frac{C(\alpha,\beta)}{2}\right)^{\frac{1}{4}} \sqrt{\kappa'} \rho_{D}, 
\end{equation}
where $\rho_{D}=\norm{(\eta_v)_{v=1}^{D}}^{\frac{1}{2}}$. 

Thus, to complete the proof, we only need to identify $\rho$ such that \Ineq{eq:ineq_rho_c_dense} holds and $\delta_v,\delta_v' \leq \frac{1}{2}$ for all $v \in \Set{D}$.  

Let us fix $\rho'= \min\left\{ \left(\frac{C(\alpha,\beta)}{2}\right)^{\frac{1}{4}},\frac{1}{\sqrt{2}} \right\} \sqrt{\kappa'} \rho_D$. Then, for every $v \in \Set{D}$: 
\begin{equation}{\label{eq:condition_beta_FD}}
\begin{aligned}
    \max\{\delta_v,\delta_v'\}& \leq \frac{  \rho' \eta_v }{\sqrt{ 2\kappa'} \rho_D^2} \leq \frac{  \rho' \sqrt{\eta_v} }{\sqrt{ 2\kappa'} \rho_D^2} \leq \frac{   \max_{v \in \Set{D}} \sqrt{\eta_v}}{2\rho_D}  \leq \frac{1}{2}.
\end{aligned}
\end{equation}
Therefore, for all $0<\rho < \rho'$, inequalities \ref{eq:ineq_rho_c_dense} and \ref{eq:condition_beta_FD} hold. We conclude that: 
\begin{equation*}
    \rho^{*}(\Fspace_{D},\beta,(\Nref_v)_{v=1}^{\Gdims},(\Ntest_v)_{v=1}^{\Gdims}) \geq \rho'= \min\left\{ \left(\frac{C(\alpha,\beta)}{2}\right)^{\frac{1}{4}},\frac{1}{\sqrt{2}} \right\} \sqrt{\kappa'} \rho_D.
\end{equation*}

\end{proof}

\subsection{Proof of Theorem \ref{theorem_2_lowerbound}}
\begin{proof}

We start the proof by fixing $l \in \{0,1,\dots,\Gdims-k\}$ and denoting by $\Modeljkn$ the family of subsets of $\Set{l+1,\dots,\Gdims}$ with cardinality $k$. Notice that $\Modeljkn$ contains $\binom{\Gdims-l}{k}$ elements. 

Let us consider the discrete distributions in \Exprs{eq:discrete_disgribution_null} and \ref{eq:discrete_disgribution_alternative}, which we use to construct the class of alternatives: 
\begin{equation*}
\begin{aligned}
\Pspace(\Modeljkn,\rho)  = \Biggl\{& ((P_v,Q_v))_{v=1}^{\Gdims} \in \left(\Pspace(\X)\times \Pspace(\X)\right)^{\Gdims}  \Bigg| \ \  \exists \ \m \in \Modeljkn \ \ \text{such that} \ \ P_v=P_{\delta_v,\epsilon_v}, \   Q_v=P_{\delta'_v,-\epsilon_v}  \ \text{if }  \ v \in \m \\
& \text{with} \ \ \epsilon_v \in \{1,-1\}, \ \delta_v=\frac{\rho}{\sqrt{2\kappa' \Nref_v} \Sigma_{l,k} }, \ \  \delta_v'=\frac{\rho}{\sqrt{2 \kappa' \Ntest_v} \Sigma_{l,k}};   \\
&\text{and} \ \ P_v=Q_v=P_0 \ \text{if}  \ \  v \notin \m \Biggl\},
\end{aligned}
\end{equation*}
where: 
\begin{equation*}
   \Sigma_{l,k}^2 = \sum_{v=l+1}^{l+k} \eta_v, \ \ l \in \Set{0, \Gdims-k}  
\end{equation*}

We argue that if $((P_v,Q_v))_{v=1}^{\Gdims} \in \Pspace(\Modeljkn,\rho)$, then $\meanP-\meanQ \in \Fspace= \bigcup_{\m \in \Modelkn} \Fspace_{\m}$ and $\MMD^2(\Ghilbert,\PG,\QG) \geq \rho^2$. In fact, if $((P_v,Q_v))_{v=1}^{\Gdims} \in \Pspace(\Modeljkn,\rho)$, then $\meanP-\meanQ \in \Fspace_{\m}$ for some $\m \in \Modeljkn \subset \Modelkn$. Moreover, as a consequence of  \Ineq{eq:mmd_distance_discrete_distributions}, we obtain:
\begin{equation*}
\begin{aligned}
   \MMD^{2}(\Ghilbert,\PG,\QG)&= \sum_{v \in \m} \normH{\meanPv-\meanQv}^2   \geq 2 \kappa' \sum_{v \in \m} (\delta_v+\delta_v')^2 \\
   & = \sum_{v \in \m}\left(\frac{1}{\sqrt{\Nref_v}}+\frac{1}{\sqrt{\Ntest_v}} \right)^2 \frac{ \rho^2}{\Sigma_{l,k}^2 } \geq \rho^2 \frac{\sum_{v\in \m} \eta_v}{\Sigma_{l,k}^2} \geq \rho^2.
 \end{aligned}
\end{equation*}
We define a probability measure $\mu_{\rho}$ on $\Pspace(\Modeljkn,\rho)$ by sampling $\hat{\m}$ uniformly at random from the set $\Modeljkn$, and, for each $\m$, letting $\vxi_{\m} = (\xi_v)_{v\in \m}$ be a sequence of independent Rademacher random variables.  We assume that $\vxi_{\m}$ and $\hat{\m}$ are independent for every $\m \in \Modeljkn$ . For each realization ($\hat{\m}$,$\vxi_{\m}$), we introduce the pair of probability distributions: 
\begin{equation*}
   P_v^{\hat{\m},\vxi_{\hat{\m}} }= P_{\delta_v,\xi_{v}}  \Ind{v \in \hat{\m}} + P_0 \Ind{v \notin \hat{\m}},\quad Q_v^{\hat{\m},\vxi_{\hat{\m}} }= P_{\delta_v',-\xi_{v}}  \Ind{v \in \hat{\m}} + P_0 \Ind{v \notin \hat{\m}}.
\end{equation*}
By construction, $((P_v^{\hat{\m},\vxi_{\hat{\m}} },Q_v^{\hat{\m},\vxi_{\hat{\m}} }))_{v=1}^{\Gdims} \in \Pspace(\Modeljkn,\rho)$. Its distribution therefore defines the probability measure $\mu_{\rho}$.  Now, for each realization $(\hat{\m},\vxi_{\hat{\m}})$, the likelihood of $\Zpool$ under $((P_v^{\hat{\m},\vxi_{\hat{\m}} },Q_v^{\hat{\m},\vxi_{\hat{\m}} }))_{v=1}^{\Gdims}$ takes the form: 
\begin{equation*}
 \mathbf{p}_{\hat{\m},\vxi_{\hat{\m}}}(\Zpool)= \left(\prod_{v \in \hat{\m}} \left( \prod_{i=1}^{\Nref_v}  P_{\delta_v,\xi_v}(X_{v,i}) \prod_{j=1}^{\Ntest_v} P_{\delta'_v,-\xi_v}(X'_{v,j}) \right)\right) \left(\prod_{v \notin \hat{\m}}\left( \prod_{i=1}^{\Nref_v}    P_{0}(X_{v,i}) \prod_{j=1}^{\Ntest_v}P_0(X'_{v,j}) \right) \right).
\end{equation*}
For $\m \in \Modeljkn$, $\vxi_{\m} \in \{-1,1\}^{k}$, and $\mathbf{p}_0(\Zpool)$ (\Eq{eq:joint_distribution_null}), we define the ratio: 
\begin{equation*}
   L_{\m,\vxi_{\m}} = \frac{\mathbf{p}_{\m,\vxi_{\m}}(\Zpool)}{\mathbf{p}_0(\Zpool)} = \prod_{v \in \m} \left( \prod_{i=1}^{\Nref_v} (1+2\delta_v \xi_v \gamma(X_{v,i})) \times \prod_{i=1}^{\Ntest_v}  (1-2 \delta'_v \xi_v \gamma(X'_{v,i}))  \right).
\end{equation*}
By exchanging the order of integration, the second moment of the likelihood-ratio can be factorized as follows: 
\begin{equation*}
\begin{aligned} \expec_{\PG_0,\PG_0}\left[  L^2(\Zpool) \right] &= \expec_{\PG_0,\PG_0}[\expec_{\m,\vxi_{\m}}[L_{\m,\vxi_{\m}}(\Zpool)] \expec_{\m',\vxi'_{\m'}}[L_{\m',\vxi'_{\m'}}]  ] \\
 & = \expec_{\m,\vxi_{\m},\m',\vxi'_{\m'}}\left[ \expec_{\PG_0,\PG_0}\left[L_{\m,\vxi_{\m}}(\Zpool) L_{\m',\vxi'_{\m'}}(\Zpool) \right]\right] \\
 & = \frac{1}{\binom{\Gdims-l}{k}^2} \sum_{\m,\m' \in \Modeljkn} \expec_{\vxi_{\m},\vxi'_{\m'}} \left[\expec_{\PG_0,\PG_0}\left[ L_{\m,\vxi_{\m}}(\Zpool) L_{\m',\vxi'_{\m'}}(\Zpool)  \right] \right] \\ 
 &= \frac{1}{\binom{\Gdims-l}{k}^2} \sum_{\m,\m' \in \Modeljkn} \expec_{\PG_0,\PG_0,\vxi_{\m},\vxi'_{\m'}}\Biggl[ \left(\prod_{ v\in \m \setminus \m'} \prod_{i=1}^{\Nref_v}(1+2 \delta_v \xi_v \gamma(X_{v,i})) \prod_{i=1}^{\Ntest_v}(1-2 \delta'_v \xi_v\gamma(X'_{v,i}))  \right) \\
 & \times \left(\prod_{ v\in \m' \setminus \m} \prod_{i=1}^{\Nref_v}(1+2 \delta_v \xi'_v \gamma(X_{v,i})) \prod_{i=1}^{\Ntest_v}(1-2 \delta'_v \xi'_v\gamma(X'_{v,i}))  \right)\\
 &\times \left( \prod_{v \in \m \cap \m'}  \prod_{i=1}^{\Nref_v}\left[(1+2 \delta_v \xi_v \gamma(X_{v,i}))(1+2 \delta_v \xi'_v \gamma(X_{v,i}))\right] \right) \\
 & \times \left( \prod_{v \in \m \cap \m'} \prod_{i=1}^{\Ntest_v}\left[(1-2 \delta'_v \xi_v \gamma(X'_{v,i}))(1-2 \delta'_v \xi'_v \gamma(X'_{v,i}))\right] \right) \Biggl]. 
\end{aligned}
\end{equation*}
Notice that for all $v \in \m \cup \m'$, $i=1 \dots \Nref_v$, $j=1,\dots,\Ntest_v$:
\begin{equation}{\label{eq:factor_x_ratio_sparse}}
\begin{aligned}
\expec_{\PG_0,\xi_v}\left[1+2\delta_v \xi_v \gamma(X_{v,i})\right]=1, \quad  \expec_{\PG_0,\xi'_v}\left[1-2\delta'_v \xi'_v \gamma(X'_{v,j})\right]=1.
\end{aligned}
\end{equation}
Then by independence,  \Expr{eq:factor_x_ratio_dense}, \ref{eq:factor_xprime_ratio_dense}, and \ref{eq:factor_x_ratio_sparse}, we have: 
\begin{equation}{\label{eq:derivation_ratio_sparsity}}
\begin{aligned}
 \expec_{\PG_0,\PG_0}\left[  L^2(\Zpool) \right]  &= \frac{1}{\binom{\Gdims-l}{k}^2} \sum_{\m, \m' \in \Modeljkn} \prod_{v \in \m \cap \m'} \frac{1}{2} \left( (1+4 \delta_v^2)^{\Nref_v}( 1+ 4 \delta_v'^2)^{\Ntest_v}+ (1 - 4 \delta_v^2)^{\Nref_v} (1-4 (\delta'_v)^2)^{\Ntest_v} \right) \\
& \leq \frac{1}{\binom{\Gdims-l}{k}^2} \sum_{\m, \m' \in \Modeljkn } \prod_{v \in \m \cap \m'} \frac{1}{2} \left[\exp\left( 4 \left(\delta_v^2 \Nref_v + \delta_v'^2 \Ntest_v \right)   \right) + \exp\left( -4 \left(\delta_v^2 \Nref_v + \delta_v'^2 \Ntest_v \right)   \right) \right] \\
& = \frac{1}{\binom{\Gdims-l}{k}^2} \sum_{\m, \m' \in \Modeljkn } \prod_{v \in \m \cap \m'} \frac{1}{2}  \left[ \exp\left( \frac{4 \rho^2 }{ \kappa' \Sigma_{l,k}^2} \right) + \exp\left(- \frac{4 \rho^2 }{ \kappa' \Sigma_{l,k}^2} \right)\right]\\
& = \frac{1}{\binom{\Gdims-l}{k}^2} \sum_{\m,\m' \in \Modeljkn} \cosh\left(\frac{4 \rho^2 }{ \kappa' \Sigma_{l,k}^2}    \right)^{\abs{\m \cap \m'}}. \\
\end{aligned}
\end{equation}
It can be proved that $\abs{\m \cap \m'} \sim Y$, with 
$Y \sim \operatorname{Hypergeometric}(\Gdims-l,k,\frac{k}{\Gdims-l})$. Then, \Ineq{eq:derivation_ratio_sparsity} becomes: 
\begin{equation}
   \expec_{\PG_0,\PG_0}[L^2(\Zpool)] \leq \expec_{Y}\left[ \cosh\left(\frac{4 \rho^2 }{\kappa' \Sigma_{l,k}^2} \right)^{Y}\right]= \expec_{Y}[\exp(Y \ln(r))], \ \ \text{where} \ \ r=\cosh\left(\frac{4 \rho^2}{\kappa'\Sigma_{l,k}^{2}} \right).
\end{equation}
Proposition 20.6 in \cite{Aldous1985} states that there exists a $\sigma$-algebra $\Xi$ such that $Y$ has the same distribution as $\expec[Y'|\Xi]$ with $Y' \sim \operatorname{Binom}\left(k,\frac{k}{\Gdims-l} \right)$. Thus, by Jensen's inequality: 
\begin{equation*}
\begin{aligned}
 \expec_{Y}\left[ \exp\left(Y \ln(r) \right)\right] &\leq \expec_{Y'}\left[ \exp(Y' \ln(r)) \right] &= \left(1+ \frac{k}{\Gdims-l}\left(r -1 \right) \right)^k =\exp\left( k \ln\left(1+\frac{k}{\Gdims-l}(r-1)\right)   \right).
\end{aligned}
\end{equation*}
Then, if we select $\rho>0$ such that: 
\begin{equation}{\label{eq:inequality_u}}
\frac{4 \rho^2 }{\kappa' \Sigma_{l,k}^2}\leq \ln\left( 1+u +\sqrt{2 u+u^2}\right), \quad \text{where} \quad u= \frac{C(\alpha,\beta)(\Gdims-l)}{k^2},
\end{equation}
the following inequality holds: 
\begin{equation}{\label{eq:second_moment_ratio_sparse}}
\begin{aligned}
\expec_{\PG_0,\PG_0}[L^2(\Zpool)] &\leq  \exp\left( k \ln\left(1+\frac{k}{N-l}(r-1)\right)   \right)   \leq \exp\left( k\ln \left(1+ \frac{k}{\Gdims-l}u \right) \right) \\
  & \leq \exp\left( \left(\frac{k^2}{\Gdims-l}\right) u  \right)= \exp(C(\alpha,\beta)) .
\end{aligned}
\end{equation}
We choose $\rho'$ as: 
\begin{equation*}
 \rho'=\frac{1}{2} \sqrt{\ln(1+u +\sqrt{2u+u^2}) \kappa'} \Sigma_{l,k}.
\end{equation*}
Then, by \Ineq{eq:sample_size},  $\forall  \m \in \Modeljkn$, and $\forall  v \in \m$, : 
\begin{equation}
\begin{aligned}
{\label{eq:upperbound_deltav_sparse}}
   \max \{ \delta_v,\delta_v'\} &\leq  \frac{1}{\min\{\sqrt{\Nref_v},\sqrt{\Ntest_v}\}} \frac{\rho'}{\sqrt{2 \kappa'} \Sigma_{l,k}} \\
   & \leq  \frac{1}{2} \left(\frac{\sqrt{2}}{\sqrt{\log(1+(2u'+\sqrt{2u'})}}\right)\left( \frac{\sqrt{\ln(1+u +\sqrt{2u+u^2}) \kappa'} \Sigma_{l,k}}{\sqrt{2 \kappa'} \Sigma_{l,k}} \right) \leq \frac{1}{2}
\end{aligned}
\end{equation}
and:
\begin{equation}{\label{eq:upperbound_rho_sparse}}
  \frac{4\rho'^2 }{\kappa' \Sigma_{l,k}^2} \leq   \ln(1+u +\sqrt{2u+u^2}). 
\end{equation}
Putting together Inequalities \ref{eq:second_moment_ratio_sparse}, \ref{eq:upperbound_deltav_sparse}, and \ref{eq:upperbound_rho_sparse}, we conclude that: 
\begin{equation*}
\begin{aligned}
     \rho^*(\Fspace,\beta,  (\Nref_v)_{v=1}^{\Gdims}, (\Ntest_v)_{v=1}^{\Gdims})^2 &\geq  \rho'^2 \geq  \frac{\kappa'}{4} \Sigma_{l,k}^2 \ln(1+ u + \sqrt{2u+u^2})  \\
 & \geq \frac{\kappa'}{4} \Sigma_{l,k}^2 \ln(1+ 2 u \vee \sqrt{2u})  
\end{aligned}
\end{equation*}
Moreover the assumption $\alpha+\beta \leq 0.5972$ implies that $C(\alpha,\beta) \geq \frac{1}{2}$, which helps us to simplify the lower bound: 
\begin{equation}
   \rho^*(\Fspace,\beta,  (\Nref_v)_{v=1}^{\Gdims}, (\Ntest_v)_{v=1}^{\Gdims})^2   \geq \frac{\kappa'}{4} \Sigma_{l,k}^2 \ln\left( 1+ \frac{\Gdims-l}{k^2} \vee \sqrt{\frac{\Gdims-l}{k^2}} \right),
\end{equation}
As the last inequality holds for any $l \in \Set{0,\Gdims-k}$, we obtain: 
\begin{equation}{\label{eq:minimax_radius_sparse_regime}}
  \rho^*(\Fspace,\beta,  (\Nref_v)_{v=1}^{\Gdims}, (\Ntest_v)_{v=1}^{\Gdims})\geq \max_{l \in \Set{0,\Gdims-k}} \frac{\sqrt{\kappa'}}{2} \Sigma_{l,k} \sqrt{\ln\left( 1+ \frac{(\Gdims-l)}{k^2} \vee \sqrt{\frac{\Gdims-l}{k^2}} \right)}.
\end{equation}
Now, it remains to prove that there exists $C>0$ such that:  
\begin{equation*}
   \rho^*(\Fspace,\beta,(\Nref_v)_{v=1}^{\Gdims},(\Ntest_v)_{v=1}^{\Gdims}) \geq C\left(\sum_{v=\Gdims-k+1}^{\Gdims} \eta_v^2\right)^{\frac{1}{4}}. 
\end{equation*}
To this end, we repeat the same line of reasoning as in the proof of Theorem \ref{theorem_1_lowerbound}. Let $\vxi=(\xi_v)_{v=\Gdims-k+1}^{\Gdims}$ be an i.i.d sample from the Rademacher distribution:
\begin{equation*}
\begin{aligned}
P_v^{\vxi}&=  P_{\delta_v,\xi_v} \Ind{ v \in \Set{\Gdims-k+1,\Gdims}} + P_0 \Ind{v \notin \Set{\Gdims-k+1,\Gdims}},\\
Q_v^{\vxi}&=P_{\delta_v',-\xi_v} \Ind{ v \in \Set{\Gdims-k+1,\Gdims}} + P_0 \Ind{v \notin \Set{\Gdims-k+1,\Gdims}},
\end{aligned}
\end{equation*}
with $\delta_v= \frac{\rho}{\Nref_v \sqrt{2 \kappa' \sum_{v=\Gdims-k+1}^{\Gdims}\eta_v^2 }}$, $\delta'_v=  \frac{\rho}{\Ntest_v \sqrt{2 \kappa' \sum_{v=\Gdims-k+1}^{\Gdims}\eta_v^2 }}$ for $v \in  \Set{\Gdims-k+1,\Gdims}$. Moreover, by an argument similar to that used in \Expr{eq:gmmd_distance_discrete_distributions}, we obtain that $(P_v^{\vxi},Q_v^{\vxi} )_{v=1}^{\Gdims} \in \Pspace(\Fspace,\rho)$.  Consequently,  the proof of Theorem \ref{theorem_1_lowerbound} can be adapted to yield: 
\begin{equation}{\label{eq:minimax_radius_dense}}
    \rho^*(\Fspace,\beta,  (\Nref_v)_{v=1}^{\Gdims}, (\Ntest_v)_{v=1}^{\Gdims})  \geq \min\left\{ \left(\frac{C(\alpha,\beta)}{2}\right)^{\frac{1}{4}},\frac{1}{\sqrt{2}} \right\} \sqrt{\kappa'} 
     \left( \sum_{v=\Gdims-k+1}^{\Gdims} \eta_v^2 \right)^{\frac{1}{4}} = \sqrt{\frac{\kappa'}{2}} \left( \sum_{v=\Gdims-k+1}^{\Gdims} \eta_v^2 \right)^{\frac{1}{4}}
\end{equation}
Finally, both \ref{eq:minimax_radius_sparse_regime} and \ref{eq:minimax_radius_dense} imply that: 

\begin{equation*}
\begin{aligned}
   \rho^*(\Fspace,\beta,  (\Nref_v)_{v=1}^{\Gdims}, (\Ntest_v)_{v=1}^{\Gdims}) &\geq \left[  \sqrt{\frac{\kappa'}{2}} \left( \sum_{v=\Gdims-k+1}^{\Gdims} \eta_v^2 \right)^{\frac{1}{4}}\right]  \vee \left[ \max_{l \in \Set{0,\Gdims-k}} \frac{\sqrt{k'}}{2} \Sigma_{l,k} \sqrt{\ln\left( 1+ \frac{\Gdims-l}{k^2} \vee \sqrt{\frac{\Gdims-l}{k^2}} \right)}  \right] \\
   & \geq \frac{\sqrt{\kappa'}}{2} \left[ \left( \max_{ l \in \Set{0,\Gdims-k}} \Sigma_{l,k} \sqrt{\ln\left(1+ \frac{\Gdims-l}{k^2} \vee \sqrt{\frac{\Gdims-l}{k^2}}  \right)} \right)  \vee \left(\sum_{v=\Gdims-k+1}^{\Gdims} \eta_v^2 \right)^{\frac{1}{4}} \right].
\end{aligned}  
\end{equation*}

\end{proof}
\section{TYPE I ERROR OF THE PROPOSED TEST.}{\label{sec_type_I_error}}

Type I error control for the tests described in \Alg{alg:test_sparse} is a consequence of Lemma~\ref{lemma:lemma_1_Rommano}. In other words, to prove that \Alg{alg:test_sparse} results in a level-$\alpha$ test, we need to show that the permutation scheme on which it relies generates exchangeable random variables under the null hypothesis in \Expr{eq:sparse_hypothesis_test}. 
\begin{lemma}{\label{lemma:lemma_1_Rommano}}(Lemma 1 in \cite{Romano2005}) Let $R_0,\dots R_{T}$ be $(T+1)$ exchangeable random variables. Then, for all $u \in (0,1)$: 
\begin{equation}
    \prob\left(\frac{1}{T+1}\left[1+ \sum_{t=1}^{T} \Ind{R_t \geq R_{0}} \right] \leq u  \right)\leq u. 
\end{equation}
\end{lemma}

\begin{lemma}{\label{lemma:exchangeability_U}} Let $\alpha \in (0,1)$,  and $T \in \N^*$. If Assumption \ref{ass:independence} holds, then the random variables $(U^{(t)})_{t=0}^{T}$ and  $(V^{(t)})_{t=0}^{T}$ generated by \Alg{alg:test_sparse} are exchangeable under the null hypothesis $P_v=Q_v$ for every $v \in \Set{\Gdims}$.
\end{lemma}
\begin{proof}

The argument is based on the proof of Proposition 1 in \cite{Albert2022}. We begin with the random variables $(U^{(t)})_{t=0}^{T}$. 

Let $\pi$ be an arbitrary permutation of  $\Set{0,\dots,T}$. Then, proving exchangeability amounts to showing that the random variables
$(U^{(t)})_{t=0}^{T}$
and $(U^{(\pi_t)})_{t=0}^{T}$
have the same distribution. 

To start, for every $t \in \Set{T}$,
define the random variable $W_t=(\tau_{v}^{t})_{v=1}^{\Gdims}$, that is $W_t$ is an $\Gdims$-tuple of permutations whose $v$-th component satisfies $\tau_{v}^{t} \in \Permutations_v$. By construction, \Alg{alg:test_sparse} generates permutations $\tau_{v}^{t}$ which are mutually independent across $v \in \Set{\Gdims}$ and $t \in \Set{T}$, and independent of $\Zpool$. Moreover, for every $v\in \Set{\Gdims}$, $\{\tau_v^{t}\}_{t=1}^{T}$ defines an i.i.d sample drawn uniformly from $\Permutations_{v}$. Therefore, $(W_t)_{t=1}^{T}$ are i.i.d random variables independent of $\Zpool$.  

For $t=0$, let $(\tau_v^{0})_{v=1}^{\Gdims}$ denote the tuple of identity permutations. That is, for every $v \in \Set{\Gdims}$, $\tau_v^{0}=(1,\dots,\Nref_v+\Ntest_v) \in \Permutations_v$. Unlike the random variables $(W_t)_{t=1}^{T}$ defined above,  $(\tau_v^{0})_{v=1}^{\Gdims}$ is deterministic. 

Notice that by construction, the distribution of the test-statistics $(U^{(t)})_{t=0}^{T}$ is completely determined by the joint distribution of $((\Zpoolv)_{v=1}^{\Gdims},(W_t)_{t=1}^T)$. 

To show exchangeability, we distinguish two cases: when $\pi$ leaves the index $0$ fixed and when it moves to another position.

\begin{itemize}
    \item \textbf{Case $\pi_0=0$:} Since the random variables $(W_t)_{t=1}^{T}$ are i.i.d. and independent of $\Zpool$,  the random variables $(U^{(t)})_{t=1}^{T}$ are i.i.d conditionally on $\Zpool$. This implies that they are conditionally exchangeable. Furthermore, since $\pi_0=0$, $U^{(0)}=U^{(\pi_0)}$, exchangeability implies that $(U^{(t)})_{t=0}^{T}$ and $(U^{(\pi_t)})_{t=0}^{T}$ have the same conditional distribution given $\Zpool$. Integrating over $\Zpool$ shows that $(U^{(t)})_{t=0}^{T}$ and $(U^{(\pi_t)})_{t=0}^{T}$ have the same distribution.

   \item \textbf{Case $\pi_0 \neq 0$:} Let us denote by $\tau_{a} \circ \tau_b$ the composition of two permutations defined on the same set and $\tau_a^{-1}$ the inverse of the permutation $\tau_{a}$. Then by denoting $\dot{\Zpool}_v= \Zpoolv^{\tau_v^{\pi_0}}$, we have:
    \begin{equation}
       U^{(\pi_0)}= \sum_{v=1}^{\Gdims} \MMDempun^2(\Hilbert,\Zpoolv^{\tau_v^{\pi_0}}) = \sum_{v=1}^{\Gdims}\MMDempun^2(\Hilbert,\dot{\Zpool}_v).
    \end{equation}
    And for $t \in \Set{T}$, we get the expressions: 

\begin{equation}
U^{(\pi_t)}= \begin{cases} \sum_{v=1}^{\Gdims}  \MMDempun^2\left(\Hilbert, \dot{\Zpool}_v^{\left(\permutation_v^{\pi_{0}})^{-1} \circ \permutation_v^{\pi_t} \right)}  \right) \quad &\text{if} \quad \pi_t\neq 0 \\
  \sum_{v=1}^{\Gdims}  \MMDempun^2\left(\Hilbert, \dot{\Zpool}_v^{\left(\permutation_v^{\pi_{0}})^{-1} \circ \id_v\right)}  \right) \quad &\text{if} \quad \pi_t=0, 
  \end{cases}  
\end{equation}
where $\id_v \in \Permutations_v$ denotes the identity permutation. 

Observe that for any $v \in \Set{\Gdims}$ $t \in \Set{T}$, the compositions $ (\tau_v^{\pi_0})^{-1} \circ \tau_{v}^t$ when $\pi_t \neq 0$, and $ (\tau_v^{\pi_0})^{-1} \circ \id_v$ when $\pi_t =0$ are random permutations of $\Set{\Nref_v+\Ntest_v}$. Let us introduce 
the random variable $\dot{W}_v=(\dot{W}_{v,t})_{t=1}^{T}$: 
\begin{equation*}
    \dot{W}_{v,t}=\begin{cases} (\tau_v^{\pi_0})^{-1} \circ \tau_{v}^{\pi_t} \quad &\pi_t \neq 0 \\
       (\tau_v^{\pi_0})^{-1} \circ \id_v \quad & \pi_t=0
    \end{cases}
\end{equation*}
Since $\pi$ is a deterministic permutation, the distribution of $(U^{(\pi_t)})_{t=0}^{T}$, is completely determined by the joint distribution of $((\dot{\Zpool}_v)_{v=1}^{\Gdims},(\dot{W}_v)_{v=1}^{\Gdims})$. Then to prove exchangeability it suffices to show that, under the null hypothesis,  $((\dot{\Zpool}_v)_{v=1}^{\Gdims},(\dot{W}_v)_{v=1}^{\Gdims})$ and $((\Zpoolv)_{v=1}^{\Gdims},(W_t)_{t=1}^T)$ have the same distribution . 

For every $v \in \Set{\Gdims}$, let us introduce a $T$-tuple of fixed permutations $\dot{\vtau}_v =(\dot{\tau}_v^{t})_{t=1}^{T} \subset \Permutations_v^{T}$ and define the following events: 
\begin{equation}
\begin{aligned}
    \mathcal{B}_v& =  \{\dot{W}_v= \dot{\vtau}_v\}=
  \left( \bigcap_{t \in \Set{T}: \pi_t \neq 0} \{ (\tau_{v}^{\pi_0})^{-1} \circ \tau_v^{\pi_t}= \dot{\tau}_v^t\} \right) \cap \{  (\tau_{v}^{\pi_0})^{-1} \circ \id_v= \dot{\tau}_{v}^{(\pi^{-1}_0)}\}, \\
    \mathcal{C}_v &=  \left( \bigcap_{t \in \Set{T}: \pi_t \neq 0} \{ \tau_v^{\pi_t} = \tau_{v}^{\pi_0} \circ \dot{\tau}_v^t  \} \right) \cap \{ \id_v = \tau_{v}^{\pi_0} \circ \dot{\tau}_{v}^{(\pi^{-1}_0)}  \}. \\
\end{aligned}
\end{equation}
Then for any measurable set $A$, the following holds under the global null hypothesis and the assumption of independence between the permutation and the dataset $\Zpool$: 
\begin{equation}{\label{eq:joint_distribution}}
\begin{aligned}
 \prob_{\PG,\PG,\vtau}\left(\{(\dot{\Zpool}_{v})_{v=1}^{\Gdims} \in A\} \cap \left\{\bigcap_{v=1}^{\Gdims} \mathcal{B}_v\right\} \right)   &=  \expec_{\vtau} \left[ \prob_{\PG,\PG}\left(\{(\dot{\Zpool}_{v})_{v=1}^{\Gdims} \in A\} \cap \left\{\bigcap_{v=1}^{\Gdims} \mathcal{C}_v\right\}\Bigg|  (\tau_v^{\pi_0})_{v=1}^{\Gdims}\right) \right] \\
 & = \expec_{\vtau} \left[ \prob_{\PG,\PG}\left(\{(\Zpoolv^{\tau_v^{\pi_0}})_{v=1}^{\Gdims} \in A\} \cap \left\{\bigcap_{v=1}^{\Gdims} \mathcal{C}_v\right\}\Bigg| (\tau_v^{\pi_0})_{v=1}^{\Gdims}\right) \right] \\
 &= \expec_{\vtau} \left[ \prob_{\PG,\PG}\left(\{(\Zpoolv^{\tau_v^{\pi_0}})_{v=1}^{\Gdims} \in A\}  \Bigg|  (\tau_v^{\pi_0})_{v=1}^{\Gdims}\right)  \right] \\ & \times \prob_{\vtau}\left(\bigcap_{v=1}^{\Gdims} \mathcal{C}_v \right). 
\end{aligned}
\end{equation}

Observe that under the null hypothesis, when $P_v=Q_v$ for all $v \in \Set{\Gdims}$, Assumption \ref{ass:independence} implies that the first factor of \Eq{eq:joint_distribution} becomes: 
\begin{equation}{\label{eq:joint_permuted_dataset}}
\expec_{\vtau} \left[\prob_{\PG,\PG}\left((\Zpoolv^{\tau_v^{\pi_0}})_{v=1}^{\Gdims} \in A  \Bigg|  (\tau_v^{\pi_0})_{v=1}^{\Gdims}\right)\right] = \expec_{\vtau} \left[ \prob_{\PG,\PG}\left((\Zpoolv)_{v=1}^{\Gdims} \in A \right)  \right] =   \prob_{\PG,\PG}\left((\Zpoolv)_{v=1}^{\Gdims} \in A \right). 
\end{equation}
Now, let us focus on the second factor of \Eq{eq:joint_distribution}. By the independence of the permutation across $v \in \Set{\Gdims}$, we have: 
\begin{equation*}
  \prob_{\vtau}\left(\bigcap_{v=1}^{\Gdims} \mathcal{C}_v \right)= \prod_{v=1}^{\Gdims}
  \prob_{\vtau_v}( \mathcal{C}_v). 
\end{equation*}
Then, for every $v \in \Set{\Gdims}$, the independence of the permutations across $t \in \Set{T}$ implies that:
\begin{equation}{\label{eq:permutations_v_joint_distribution}}
\begin{aligned}
    \prob_{\vtau_v}\left( \mathcal{C}_v \right)&= \expec_{\tau_v^{\pi_0}}\left[\left(\prod_{t \in \Set{T}: \pi_t \neq 0} \prob_{\tau_v^{\pi_t}}\left(  \tau_v^{\pi_t} = \tau_{v}^{\pi_0} \circ \dot{\tau}_v^t  \mid \tau_v^{\pi_0} \right) \right) \right] \times \prob_{\tau_v^{\pi_0}}( \id_v = \tau_{v}^{\pi_0} \circ \dot{\tau}_{v}^{(\pi^{-1}_0)} ) \\
   &= \left(\frac{1}{(\Nref_v+\Ntest_v)!} \right)^{T-1} \prob_{\tau_v^{\pi_0}}( \tau_{v}^{\pi_0} =\left[\dot{\tau}_{v}^{(\pi^{-1}_0)}\right]^{-1} ) = \left(\frac{1}{(\Nref_v+\Ntest_v)!} \right)^{T}.
\end{aligned}
\end{equation}
By plugging Expressions \ref{eq:joint_permuted_dataset} and
\ref{eq:permutations_v_joint_distribution} into \ref{eq:joint_distribution}, we obtain the following factorization: 

\begin{equation}
 \prob_{\PG,\PG,\vtau}\left(\{(\dot{\Zpool}_{v})_{v=1}^{\Gdims} \in A\} \cap \left\{\bigcap_{v=1}^{\Gdims} \mathcal{B}_v\right\} \right) = \prob_{\PG,\PG}\left((\Zpoolv)_{v=1}^{\Gdims} \in A \right)  \prod_{v =1}^{\Gdims} \left(\frac{1}{(\Nref_v+\Ntest_v)!} \right)^{T}.
\end{equation}

That is to say that, under the null hypothesis,  $((\dot{\Zpool}_v)_{v=1}^{\Gdims},(\dot{W}_v)_{v=1}^{\Gdims})$ and $((\Zpoolv)_{v=1}^{\Gdims},(W_t)_{t=1}^T)$ have the same distribution. We conclude that the random variables
$(U^{(t)})_{t=0}^{T}$ are exchangeable under the null hypothesis.

We can adapt the same argument to $(V^{(t)})_{t=0}^{T}$ as its distribution is completely determined by the joint distribution of the dataset $\Zpool$ and the permutations.
    
\end{itemize}
    
\end{proof}

\subsection{Proof of Lemma~\ref{lemma:type_I_error_sparse}}
\begin{proof}

By the union bound we have:
\begin{equation*}
\expec\left[\phi^{\operatorname{sparse}}_{\alpha}(\Zpool) \right] \leq \prob\left( \MMDempun^2(\Ghilbert,\Zpool) > S_{\frac{\alpha}{2}} \right) + \prob \left(\max_{v \in \Set{\Gdims}}  \frac{\MMDemp^2(\Hilbert,\Zpoolv)}{\eta_v} > t_{\frac{\alpha}{2}} \right).
\end{equation*}
By Lemma~\ref{lemma:exchangeability_U}, the random variables $(U^{(t)})_{t=0}^{T}$  generated by \Alg{alg:test_sparse} are exchangeable under the null hypothesis. Then, Lemma~\ref{lemma:lemma_1_Rommano} implies that under the global null hypothesis: 
\begin{equation*}
\begin{aligned}
\prob\left(\MMDempun^2(\Ghilbert,\Zpool) > S_{\frac{\alpha}{2}} \right) &=  \prob\left( U^{(0)}> U_{[\ceil{(T+1)(1-\frac{\alpha}{2})}]} \right)  =\prob\left( \sum_{t=0}^{T} \Ind{U^{(t)} \geq U^{(0)}} \leq \floor{\frac{\alpha}{2}(T+1)} \right) \\
&= \prob\left( \frac{1}{T+1} \sum_{t=0}^{T} \Ind{U^{(t)} \geq U^{(0)}} \leq \frac{\alpha}{2} \right)  \leq \frac{\alpha}{2}.
\end{aligned}
\end{equation*}

Similarly, 
\begin{equation*}
   \prob\left(\max_{v \in \Set{\Gdims}}  \frac{\MMDemp^2(\Hilbert,\Zpoolv)}{\eta_v} > t_{ \frac{\alpha}{2}} \right) \leq \frac{\alpha}{2}. 
\end{equation*}
Summing both inequalities completes the proof. 

\end{proof}

\section{MINIMUM SEPARATION RADIUS OF THE PROPOSED TEST}{\label{sec:radii_tests}}

In this section, we detail how to bound the Type II error of the test procedure $\phi_{\alpha}^{\operatorname{sparse}}$ introduced in \Expr{eq:test_sparse}. This analysis naturally requires studying the minimum separation radii of the auxiliary tests $\phi_{\alpha}^{\operatorname{sum}}$ (\Eq{eq:test_dense})  and $\phi_{\alpha}^{\operatorname{max}}$
(\Eq{eq:test_max}) on the alternative class of hypotheses $\Fspace= \bigcup_{\m \in \Modelkn} \Fspace_{\m}$. To achieve this goal, we derive concentration inequalities for the deviation of the test statistics from their expected values and the quantiles $t_{\alpha}$ and $S_{\alpha}$ computed via permutations. 

\subsection{Concentration bounds for $\abs{ \MMDempun^2(\Ghilbert,\Zpool)- \MMD^2(\Ghilbert,\PG,\QG) }$}

To study how $\MMDempun^2(\Ghilbert,\Zpool)$ deviates from $\MMD^2(\Ghilbert,\PG,\QG)$, we introduce the following definition. 
\begin{definition}
Given a sample $X_1,\dots X_{\Nref} \sim P$, the empirical mean embedding is defined as: 
\begin{equation}{\label{eq:empirical_mean_embedding}}
    \meanempPu{}=\frac{1}{\Nref}\sum_{i=1}^{n} \KernelFunc(X_i,\cdot).
\end{equation}
\end{definition}
The empirical mean embeddings are relevant for our estimator, because the statistic $\MMDemp^2(\Hilbert,\Zpoolv)$ can be written in terms of the empirical embeddings $\meanempPv$ and $\meanempQv$ as follows \citep{Gretton2012}: 
\begin{equation*}
   \MMDemp^2(\Hilbert,\Zpoolv)= \normH{\meanempPv - \meanempQv}^2. 
\end{equation*}
Under Assumption \ref{ass:independence}, the expectation of this estimator is: 
\begin{equation*}
\begin{aligned}
   \expec_{P_v,Q_v}\left[ \normH{\meanempPv - \meanempQv}^2\right] = \MMD^2(\Hilbert,\Pv,\Qv) + \frac{\sigma_v^2}{\Nref_v}+ \frac{(\sigma_v')^2}{\Ntest_v},
\end{aligned}
\end{equation*}
where: 
\begin{equation}
   \sigma_v^2= \expec_{P_v}\left[\normH{\KernelFunc(X_{v,i},\cdot)-\meanPv}^2 \right], \quad   (\sigma_v')^2= \expec_{Q_v}\left[\normH{\KernelFunc(X'_{v,i},\cdot)-\meanQv}^2 \right].
\end{equation}
We can approximate $\sigma_v^2$ with the following unbiased estimator: 
\begin{equation*}
   \hat{\sigma}_v^2= \frac{1}{\Nref_v-1} \sum_{i=1}^{\Nref_v} \normH{\KernelFunc(X_{v,i},\cdot) -\meanempPv}^2 = \frac{1}{2\Nref_v (\Nref_v-1)} \sum_{i=1}^{\Nref_v} \sum_{j \neq i}^{\Nref_v} \normH{\KernelFunc(X_{v,i},\cdot) -\KernelFunc(X_{v,j},\cdot)  }^2. 
\end{equation*}
Similarly, we define $(\hat{\sigma}'_v)^2$ as an unbiased estimator of $(\sigma_v')^2$. 

Using this notation, we can easily prove that $\MMDempun^2(\Hilbert,\Zpoolv)$ is in fact the bias-corrected version of $\MMDemp^2(\Hilbert,\Zpoolv)$: 
\begin{equation*}
  \MMDempun^2(\Hilbert,\Zpoolv)=  \MMDemp^2(\Hilbert,\Zpoolv) - \left( \frac{\hat{\sigma}_v^2}{\Nref_v}+ \frac{\hat{\sigma}_v'^2}{\Ntest_v} \right).
\end{equation*}
Then, the test statistic $\MMDempun^2(\Ghilbert,\Zpool)$ is an unbiased estimator of $\MMD^2(\Ghilbert,\PG,\QG)$ which can be rewritten as follows: 
\begin{equation}
  \MMDempun^2(\Ghilbert,\Zpool)= \sum_{v=1}^{\Gdims} \normH{\meanempPv-\meanempQv}^2 - \hat{\Sigma}^2(\Zpool), \quad \text{with} \quad \hat{\Sigma}^2 (\Zpool)= \sum_{v=1}^{\Gdims} \left( \frac{\hat{\sigma}_v^2}{\Nref_v}+ \frac{\hat{\sigma}_v'^2}{\Ntest_v} \right).
\end{equation}
Let $\meanempP=(\meanempPu{1},\dots,\meanempPu{\Gdims}) \in \Ghilbert$ and  $\meanempQ=(\meanempQu{1},\dots,\meanempQu{\Gdims}) \in \Ghilbert$. Then, the deviation of $\MMDempun^2(\Ghilbert,\Zpool)$ from the target statistic $\MMD^2(\Ghilbert,\PG,\QG)$ (Eq \ref{eq:discrepancy_measure_2}) can be decomposed as follows: 
\begin{equation}{\label{eq:deviation_decomposition}}
\begin{aligned}
  \MMDempun^2(\Ghilbert,\Zpool)- \MMD^2(\Ghilbert,\PG,\QG) &= \normG{\meanempP -\meanempQ}^2 - \hat{\Sigma}^2(\Zpool) - \MMD^2(\Ghilbert,\PG,\QG) \\ 
  & = \normG{\mathbf{e}}^2- \Sigma^2 - 2 \dotG{\mathbf{e}}{\meanP-\meanQ}+ \Sigma^2 -\hat{\Sigma}^2(\Zpool),
\end{aligned}
\end{equation}
where: 
\begin{equation}{\label{eq:variance_and_residuals}}
\begin{aligned}
    \Sigma^2 &= \sum_{v=1}^{\Gdims} \frac{\sigma_v^2}{\Nref_v}+  \sum_{v=1}^{\Gdims} \frac{(\sigma_v')^2}{\Ntest_v} \\
    \mathbf{e}&=(e_1-e'_1,\dots,e_{\Gdims}-e'_{\Gdims}), \ \ \text{where} \ \ e_{v}= \meanPv-\meanempPv, \ \  e'_v=\meanQv-\meanempQv \text{for} \ \ v \in \Set{\Gdims} \\
    \norm{\mathbf{e}}^2&= \sum_{v=1}^{\Gdims} \normH{e_v-e_v'}^2.
\end{aligned}
\end{equation}
The next subsections aim to upper-bound each term appearing in \Expr{eq:deviation_decomposition}. 

\inlinetitle{Bounding the quadratic term $\abs{\normG{\mathbf{e}}^2- \Sigma^2 }$}{.}

\begin{lemma}{\label{lemma:deviation_error_meanembedding}} Let $P,Q \in \mathcal{P}(\mathcal{X})$ and let $\meanPu{},\meanQu{}$ and $\meanempPu{}, \meanempQu{}$ be defined as in \Expr{eq:mean_embedding} and \Expr{eq:empirical_mean_embedding}, respectively. If Assumptions \ref{ass:k_measurability_boundedness},  \ref{ass:separability} and \ref{ass:independence} hold, then for any $\delta >0$: 
\begin{equation*}
    \prob_{P,Q}(\normH{(\meanempPu{}-\meanPu{})-(\meanempQu{}-\meanQu{})} > \delta) \leq 2\exp\left( -\frac{\delta^2}{2(\frac{\sigma^2}{\Nref}  + \frac{\sigma'^2}{\Ntest} + 4 \kappa \eta) } \right) \leq 2\exp\left( -\frac{\delta^2}{12 \kappa \eta } \right),
\end{equation*}
\end{lemma}
where $\sigma^2=\expec_{P(X)}\left[\normH{\KernelFunc(X,\cdot) -\meanP}^2 \right]$, $(\sigma')^2=\expec_{Q(X')}\left[\normH{\KernelFunc(X',\cdot) -\meanQ}^2 \right]$, and $\eta=\frac{1}{\Nref}+\frac{1}{\Ntest}$ .
\begin{proof}
Let $\Xref=(X_i)_{i=1}^{\Nref}$ be an independent sample drawn from $P$, and $\Xtest=(X'_i)_{i=1}^{\Ntest}$ be an independent sample drawn from $Q$. Then, we introduce the random variables:
\begin{equation*}
    \zeta_i= \begin{cases} \frac{1}{\Nref}\left(\KernelFunc(X_i,\cdot)-\meanPu{}\right),
    \quad &i\in \Set{\Nref}; \\ 
-\frac{1}{\Ntest}\left(\KernelFunc(X'_{i-n},\cdot)-\meanQu{}\right),
    \quad &i\in  \Set{\Nref+1,\Nref+\Ntest}.
    \end{cases}
\end{equation*}
We can easily verify that:
\begin{equation*}
    \normH{\meanempPu{}-\meanPu{}-(\meanempQu{}-\meanQu{})} =\normH{\sum_{i=1}^{\Nref+\Ntest} \zeta_i}.
\end{equation*}
Notice that, as a consequence of Assumption \ref{ass:k_measurability_boundedness}, the following holds: 
\begin{equation}
\begin{aligned}
{\label{eq:upperbound_norm_errors}}
\normH{\zeta_i}  & \leq 2 \sqrt{\kappa} \frac{1}{\Nref}  \leq 2\sqrt{\kappa} \eta \quad \forall i \in \Set{\Nref} \\
\normH{\zeta_i}  & \leq 2 \sqrt{\kappa} \frac{1}{\Ntest} \leq 2\sqrt{\kappa} \eta  \quad \forall i \in \Set{\Nref+1,\Nref+\Ntest}
\end{aligned}
\end{equation}
which implies: 
\begin{equation}{\label{eq:upperbound_norm_all_errors}}
 \normH{\sum_{i=1}^{\Nref+\Ntest} \zeta_i} \leq 2 \sqrt{\kappa} \left( \sum_{i=1}^{\Nref} \frac{1}{\Nref} +  \sum_{i=1}^{\Ntest} \frac{1}{\Ntest}\right)= 4 \sqrt{\kappa}  
\end{equation}

Assumptions  \ref{ass:k_measurability_boundedness} and \ref{ass:independence} yield: 
\begin{equation}\label{ineq:sum_variance_mean_embedding}
\sum_{i=1}^{\Nref+ \Ntest}  \expec\left[ \normH{\zeta_i}^2 \right] = \sum_{i=1}^{\Nref} \frac{1}{\Nref^2} \sigma^2 + \sum_{i=1}^{\Ntest} \frac{1}{\Ntest^2} \sigma'^2 =  \frac{1}{\Nref} \sigma^2 + \frac{1}{\Ntest} \sigma'^2 \leq  \kappa \eta 
\end{equation}
Furthermore, for every $q\geq 2$:
\begin{equation*}
   \sum_{i=1}^{\Nref+\Ntest} \expec_{P,Q}\left[\normH{\zeta_i}^{q} \right] \leq (2\sqrt{\kappa} \eta)^{q-2}\sum_{i=1}^{\Nref+\Ntest} \expec_{P,Q}[\normH{\zeta_i}^2]\leq (\frac{1}{\Nref} \sigma^2 + \frac{1}{\Ntest} \sigma'^2)(2\sqrt{\kappa} \eta )^{q-2} \leq \frac{q!}{2} (\sqrt{\kappa} \eta)^{q-2}\left(\frac{1}{\Nref} \sigma^2 + \frac{1}{\Ntest} \sigma'^2\right).  
\end{equation*}
Then, the conditions of Pinelis-Sakhanenko's Inequality hold (Lemma \ref{lemma:lemma_Pinellis}) with $\nu= \frac{1}{\Nref} \sigma^2 + \frac{1}{\Ntest} \sigma'^2$ and $c=\sqrt{\kappa} \eta$, and for all $\delta \in (0,4\sqrt{\kappa})$ we have: 
\begin{equation}{\label{ineq:pinelis_centered_mean_embeddings}}
    \prob_{P,Q}\left( \normH{\sum_{i=1}^{\Nref+\Ntest} \zeta_i} > \delta \right)\leq2 \exp\left(-\frac{\delta^2 }{2( \frac{\sigma^2}{\Nref}  + \frac{\sigma'^2}{\Ntest}+ \sqrt{\kappa} \eta \delta) }\right) \leq 2 \exp\left(- \frac{\delta^2}{2 (\frac{\sigma^2}{\Nref}  + \frac{\sigma'^2}{\Ntest} + 4 \kappa \eta) } \right).
\end{equation}
If $\delta \geq 4\sqrt{\kappa}$, then \Ineq{eq:upperbound_norm_all_errors} implies: 
\begin{equation}{\label{eq:upperbound_probability}}
    \prob_{P,Q}\left( \normH{\sum_{i=1}^{\Nref+\Ntest} \zeta_i} > \delta \right)=0.
\end{equation}
Hence, the result of the Lemma follows. 
\end{proof}

\begin{lemma}
{{\label{lemma:quadratic_term}}}  If Assumptions \ref{ass:k_measurability_boundedness}--\ref{ass:independence} hold, then, for every $\gamma \in (0,1)$, the following holds with probability at least $1-\gamma$: 
\begin{equation*}
  \abs{\normG{\mathbf{e}}^2 - \Sigma^2 }  \leq 12 \kappa \left(2 \sqrt{2\log\left(\frac{2}{\gamma}\right)} \norm{(\eta_v)_{v=1}^{\Gdims}}    + \log\left(\frac{2}{\gamma} \right) \norm{(\eta_v)_{v=1}^{\Gdims}}_{\infty} \right) .
\end{equation*}
\end{lemma}

\begin{proof}
We start by rewriting the quadratic form $\normG{\mathbf{e}}^2$ in terms of the residuals $(e_v)_{v=1}^{\Gdims},(e'_v)_{v=1}^{\Gdims}$ \Expr{eq:variance_and_residuals}, and by computing its expectation under Assumption \ref{ass:independence}: 
\begin{equation*}
\begin{aligned}
\normG{\mathbf{e}}^2 = \sum_{v=1}^{\Gdims} \normH{e_v- e_v'}^2, \ \  \text{and} \ \  \expec_{\PG,\QG}[\normG{\mathbf{e}}^2]=  \Sigma^2. 
\end{aligned}
\end{equation*}
Let us define:
\begin{equation*}
  \Delta_v=   \normH{e_v-e'_v}^2,  \ \ \text{so that} \ \ \normG{\mathbf{e}}^2= \sum_{v=1}^{\Gdims} \Delta_{v}.
\end{equation*}
With a view to applying Bernstein's inequality, we use Lemma~\ref{lemma:deviation_error_meanembedding} to verify that, for every $q\geq 2$ and $v \in \Set{\Gdims}$:
\begin{equation}{\label{eq:power_TV}}
\begin{aligned}
   \expec_{\Pv,\Qv}[\Delta_v^q]&=  \int_{0}^{\infty} 2q z^{2q-1} \prob\left( \norm{e_v- e'_v} > z \right) dz   \leq 2 \int_{0}^{\infty} 2q z^{2q-1} \exp\left(- \frac{z^2}{12 \kappa \eta_v} \right) dz  \\
   & =2 (6 \kappa \eta_v)^{q} \int_0^{\infty} 2q z^{2q-1} \exp\left(- \frac{z^2}{2} \right) dz = 2 (12 \kappa \eta_v)^q q! .
\end{aligned}
\end{equation}
By summing over $v \in \Set{\Gdims}$, we obtain:
\begin{equation*}
\begin{aligned}
    \sum_{v=1}^{\Gdims}\expec_{\Pv,\Qv}[\Delta_v^q] &\leq 2 q!  \sum_{v=1}^{\Gdims} (12\kappa \eta_v)^q  \leq \frac{q!}{2} \norm{12 \kappa (\eta_v)_{v=1}^{\Gdims}}_{\infty}^{q-2 } \norm{24 \kappa (\eta_v)_{v=1}^{\Gdims}}^2.
\end{aligned}
\end{equation*}
Thus, the assumptions of Bernstein's inequality are satisfied  with $ \nu=\norm{24 \kappa (\eta_v)_{v=1}^{\Gdims}}^2$ and $c=\norm{12 \kappa (\eta_v)_{v=1}^{\Gdims} }_{\infty} $. We can conclude that, with probability at least $1-\gamma$, the following inequality holds:
\begin{equation*}
  \normG{\mathbf{e}}^2 - \Sigma^2  \leq 12 \kappa \left(2 \sqrt{2\log\left(\frac{1}{\gamma}\right)} \norm{(\eta_v)_{v=1}^{\Gdims}}    + \log\left(\frac{1}{\gamma} \right) \norm{(\eta_v)_{v=1}^{\Gdims}}_{\infty} \right) .
\end{equation*}
Observe that the proof also shows that with probability at least $1-\gamma$: 
\begin{equation*}
  \normG{\mathbf{e}}^2 - \Sigma^2  \geq -12\kappa \left(2 \sqrt{2\log\left(\frac{1}{\gamma}\right)} \norm{(\eta_v)_{v=1}^{\Gdims}}    + \log\left(\frac{1}{\gamma} \right) \norm{(\eta_v)_{v=1}^{\Gdims}}_{\infty} \right). 
\end{equation*}
Both inequalities and the union bound imply the result stated in the Lemma. 
\end{proof}

\inlinetitle{Bounding the linear term $\abs{\dotG{\mathbf{e}}{\meanP-\meanQ}}$}{.}

\begin{lemma}{\label{lemma:linear_term}} If  Assumptions \ref{ass:k_measurability_boundedness}--\ref{ass:independence} hold, then, for every $\gamma \in (0,1)$, the following holds with probability at least $1-\gamma$:  
\begin{equation*}
\begin{aligned}
 \abs{\dotG{\mathbf{e}}{\meanP-\meanQ}} & \leq 2\sqrt{\kappa}\left(\sqrt{2 \log\left(\frac{2}{\gamma} \right)}+ \log\left( \frac{2}{\gamma} \right) \right) \norm{(\sqrt{ \eta_v } \norm{\meanPv-\meanQv})_{v=1}^{\Gdims}}. 
\end{aligned}
\end{equation*}
\end{lemma}
\begin{proof}

Let us start by writing the linear term as a sum of 
independent random variables:
\begin{equation*}
\begin{aligned}
\dotG{\mathbf{e}}{\meanP-\meanQ}&=\sum_{v=1}^{\Gdims} \dotH{e_v-e_v'}{\meanPv-\meanQv} = \sum_{v=1}^{\Gdims} L_v,
\end{aligned}
\end{equation*}
where $L_{v}=\dotH{e_v-e_v'}{\meanPv-\meanQv}$. We therefore exploit this fact to obtain an upper bound via Bernstein's inequality. 

Notice that if $\meanP=\meanQ$, the result is immediate. Otherwise, for each $v \in \Set{N}$ such that $\meanPv \neq \meanQv$, we introduce the term
\begin{equation*}
\Delta\left(\Xrefv,\Xtestv\right)= \dotH{e_v-e_v'}{\meanPv-\meanQv}  =  \frac{1}{\Ntest_v} \sum_{i=1}^{\Ntest_v}  \dotH{\KernelFunc(X'_{v,i},\cdot)-\meanQv   }{\meanPv-\meanQv}-\frac{1}{\Nref_v} \sum_{i=1}^{\Nref_v}  \dotH{\KernelFunc(X_{v,i},\cdot)-\meanPv   }{\meanPv-\meanQv},
\end{equation*}
and $\Delta\left((\Xrefv \setminus X_{v,i} \cup Y_{v,i}), \Xtestv \right)$,   $\left(\Delta\left(\Xrefv, (\Xtestv \setminus X'_{v,i} \cup Y'_{v,i} \right)\right)$), the value of $\Delta\left(\Xrefv,\Xtestv\right)$ when the observation $X_{v,i}$ ($X'_{v,i}$) is replaced by an independent copy $Y_{v,i} \sim P_v$ ($Y_{v,i}' \sim Q_v$). By the Cauchy-Schwarz inequality and Assumption \ref{ass:k_measurability_boundedness}, we obtain the following inequality : 
\begin{equation*}
\begin{aligned}
   \abs{\Delta\left(\Xrefv,\Xtestv \right)-\Delta\left((\Xrefv \setminus X_{v,i} \cup Y_{v,i}), \Xtestv \right)} &= \frac{1}{\Nref_v}\abs{\dotH{\KernelFunc(X_{v,i},\cdot) - \KernelFunc(Y_{v,i},\cdot) }{\meanPv-\meanQv}} \\
   & \leq \frac{1}{\Nref_v}\normH{\KernelFunc(X_{v,i},\cdot) - \KernelFunc(Y_{v,i},\cdot) }\normH{\meanPv-\meanQv} \leq \frac{2 \sqrt{\kappa}}{\Nref_v} \normH{\meanPv-\meanQv}.
\end{aligned}
\end{equation*}
Similarly: 
\begin{equation*}
\begin{aligned}
\abs{\Delta\left(\Xrefv,\Xtestv \right)-\Delta\left(\Xrefv, (\Xtestv \setminus X'_{v,i} \cup Y'_{v,i} \right)} \leq \frac{2 \sqrt{\kappa}}{\Ntest_v} \normH{\meanPv-\meanQv}.
\end{aligned}
\end{equation*}

Hence, the function $\Delta\left(\Xrefv,\Xtestv\right)$ satisfies the assumptions of McDiarmid's inequality and the following holds for any $z>0$: 
\begin{equation*}
\begin{aligned}
    \prob_{P_v,Q_v}\left(\Delta\left(\Xrefv,\Xtestv\right)\geq \expec_{P_v,Q_v}[\Delta\left(\Xrefv,\Xtestv\right)] +z  \right)&\leq \exp\left(-\frac{2 z^2}{\left(\sum_{i=1}^{\Nref_v} \frac{4\kappa}{\Nref_v^2} + \sum_{i=1}^{\Ntest_v}  \frac{4\kappa}{\Ntest_v^2}\right) \normH{\meanPv-\meanQv}^2} \right) \\
    & = \exp\left(-\frac{z^2}{ 2\eta_v \kappa \normH{\meanPv-\meanQv}^2 } \right).
\end{aligned}
\end{equation*}
Observe that $ \expec_{P_v,Q_v}[\Delta\left(\Xrefv,\Xtestv\right)]=0$, and that the same argument applies to $-\Delta\left(\Xrefv,\Xtestv\right)$. Therefore, by the union bound: 
\begin{equation}{\label{eq:abs_dot_berntein_linear_term_1}}
    \prob_{P_v,Q_v}\left(\abs{\dotH{e_v-e_v'}{\meanPv-\meanQv}}\geq z  \right)\leq 2 \exp\left(-\frac{z^2}{ 2\eta_v \kappa \normH{\meanPv-\meanQv}^2 } \right).
\end{equation}
We use \Ineq{eq:abs_dot_berntein_linear_term_1} to upper-bound the moments of $L_v$ for $v \in \Set{\Gdims}$. In fact, for every $q\geq 2$ the following holds:
\begin{equation}{\label{eq:power_TV_linear_term}}
\begin{aligned}
   \expec_{P_v,Q_v}[\abs{L_v}^q]&=  \int_{0}^{\infty} q z^{q-1} \prob\left( \abs{\dotH{e_v-e'_v}{\meanPv-\meanQv}} \geq z \right) dz  \leq 2  \int_{0}^{\infty}  q z^{q-1} \exp\left(-\frac{z^2}{ 2\eta_v \kappa \normH{\meanPv-\meanQv}^2 } \right) dz \\
   & \leq  2 (\eta_v^{\frac{1}{2}} \sqrt{\kappa})^q \normH{\meanPv-\meanQv}^q \int_{0}^{\infty} q z^{q-1} \exp\left(-\frac{z^2}{2} \right) dz  = 2 (\eta_v^{\frac{1}{2}} \sqrt{\kappa})^q \normH{\meanPv-\meanQv}^q 2^{\frac{q}{2}} \Gamma\left( \frac{q}{2}+1 \right) \\
   & \leq 2^{\frac{q}{2}} q!  (\eta_v^{\frac{1}{2}} \sqrt{\kappa})^q\normH{\meanPv-\meanQv}^q. 
\end{aligned}
\end{equation}
The last inequality holds even when $\meanPv=\meanQv$, since in this case $L_v=0$ and $\normH{\meanPv-\meanQv}=0$.

By summing over $\Set{\Gdims}$, we obtain:
\begin{equation*}
\begin{aligned}
   \sum_{v=1}^{\Gdims} \expec_{\Pv,\Qv}[\abs{L_v}^q] & \leq  q!\sum_{v=1}^{\Gdims} \left( \sqrt{2\eta_v \kappa} \normH{\meanPv-\meanQv}\right)^q \\
   & = \frac{q!}{2 } \norm{2 (\sqrt{ \eta_v \kappa } \normH{\meanPv-\meanQv})_{v=1}^{\Gdims}}_{q}^2\norm{(\sqrt{2 \eta_v \kappa }  \normH{\meanPv-\meanQv})_{v=1}^{\Gdims}}_{q}^{q-2} \\
   & \leq \frac{q!}{2 } \norm{2 (\sqrt{ \eta_v \kappa} \normH{\meanPv-\meanQv})_{v=1}^{\Gdims}}^2\norm{(\sqrt{2 \eta_v \kappa}  \normH{\meanPv-\meanQv})_{v=1}^{\Gdims}}^{q-2}  \ \ \text{\scriptsize{As $\norm{a}_{q} \leq \norm{a}, \forall a \in \R^{\Gdims}, q\geq 2$}.} 
\end{aligned}
\end{equation*}
Hence, the assumptions of Bernstein’s inequality are satisfied with the following constants:
\begin{equation*}
    \nu=\norm{2(\sqrt{ \eta_v \kappa} \norm{\meanPv-\meanQv})_{v=1}^{\Gdims}}^2, \quad c= \norm{2(\sqrt{ \eta_v \kappa} \norm{\meanPv-\meanQv})_{v=1}^{\Gdims}}.
\end{equation*}
Thus, with probability at least $1-\gamma$, the following inequality holds: 
\begin{equation*}
\begin{aligned}
\dotG{\mathbf{e}}{\meanP-\meanQ} \leq 2\sqrt{\kappa}\left(\sqrt{2 \log\left(\frac{1}{\gamma} \right)}+ \log\left( \frac{1}{\gamma} \right) \right) \norm{(\sqrt{ \eta_v } \norm{\meanPv-\meanQv})_{v=1}^{\Gdims}}.
\end{aligned}
\end{equation*}
The same proof also shows that with probability at least $1-\gamma$: 
\begin{equation*}
\begin{aligned}
\dotG{\mathbf{e}}{\meanP-\meanQ} \geq -2 \sqrt{\kappa}\left(\sqrt{2 \log\left(\frac{1}{\gamma} \right)}+ \log\left( \frac{1}{\gamma} \right) \right) \norm{(\sqrt{ \eta_v } \norm{\meanPv-\meanQv})_{v=1}^{\Gdims}}.
\end{aligned}
\end{equation*}
Then, both inequalities and the union bound imply the result stated in the Lemma. 
\end{proof}

\inlinetitle{Bounding the variance term $\abs{\hat{\Sigma}^2(\Zpool)-\Sigma^2}$}{.}

\begin{lemma}{\label{lemma:variance_term}} If Assumptions \ref{ass:k_measurability_boundedness}--\ref{ass:independence}, and \ref{ass:sample_size} hold, then, for every $\gamma \in (0,1)$, the following inequality holds with probability at least $1-\gamma$:  
\begin{equation*}
\begin{aligned}
\abs{\hat{\Sigma}^2(\Zpool)-\Sigma^2}\leq \sqrt{3} \kappa \left(2 \sqrt{2 \log\left(\frac{2}{\gamma}\right)}  \norm{(\eta_v^{\frac{3}{2}})_{v=1}^{\Gdims}}+ \norm{(\eta_v^{\frac{3}{2}})_{v=1}^{\Gdims}}_{\infty} \log\left(\frac{2}{\gamma} \right) \right).
\end{aligned}
\end{equation*}
\end{lemma}
\begin{proof}

Let us recall that the estimator $\hat{\sigma}_v^2$: 
\begin{equation*}
\hat{\sigma}_v^2=\frac{1}{2 \Nref_v( \Nref_v-1)} \sum_{i=1}^{\Nref_v}\sum_{j \neq i}^{\Nref_v} \normH{\KernelFunc(X_i,\cdot) - \KernelFunc(X_j,\cdot)}^2.   
\end{equation*}
In other words, $\hat{\sigma}_v^2$ is a U-statistic of order $2$ with kernel $g(x,y)=\frac{1}{2}\normH{\KernelFunc(x,\cdot) - \KernelFunc(y,\cdot)}^2$. By Assumption \ref{ass:k_measurability_boundedness}: 
\begin{equation*}
      0 \leq  \frac{1}{2} \normH{\KernelFunc(x,\cdot) - \KernelFunc(y,\cdot)}^2 \leq 2 \kappa, \quad \forall x,y \in \X. 
\end{equation*}
Thus, $\hat{\sigma}_v^2$ satisfies the hypothesis of Hoeffding inequality for U-statistics (Theorem \ref{eq:Hoeffding_Ustatistic}), and the following concentration inequality holds:  
\begin{equation}{\label{eq:concentration_inequality_variance}}
  \prob\left( \abs{\sigma_v^2 -\hat{\sigma}_v^2} \geq \delta \right)\leq 2 \exp \left( -\frac{ \floor{\frac{\Nref_v}{2}} \delta^2}{2 \kappa^2} \right) \leq 2 \exp \left(- \frac{ \Nref_v \delta^2}{6 \kappa^2} \right), 
\end{equation}
where the last inequality holds as $\Nref_v \geq 2$ by assumption \ref{ass:sample_size}. 

Observe that $\hat{\Sigma}^2(\Zpool)-\Sigma^2$ is the sum of $2 \Gdims$ independent random variables: 
\begin{equation*}
\hat{\Sigma}^2(\Zpool)-\Sigma^2=  \sum_{v=1}^{\Gdims} \zeta_v+\sum_{v=1}^{\Gdims} \zeta'_v, \ \text{where} \ \zeta_v=\frac{1}{\Nref_v}\left(\hat{\sigma}_v^2-\sigma_v^2\right) \ \text{and} \ \zeta'_v=\frac{1}{\Ntest_v}\left(\hat{\sigma'}_v^2-(\sigma'_v)^2\right).
\end{equation*}
As before, we will apply Bernstein inequality to derive the result of the Lemma. Thanks to the concentration inequality \ref{eq:concentration_inequality_variance}, we have that for all $q \geq 2$ and $v \in \Set{\Gdims}$: 
\begin{equation*}
\begin{aligned}
\expec_{P_v}[\abs{\zeta_v}^q] &= \int_{0}^{\infty} q z^{q-1} \prob\left(\abs{\hat{\sigma}_v^2-\sigma_v^2} \geq z \Nref_v \right) dz  \leq 2 \int_{0}^{\infty} q z^{q-1} \exp\left( - \frac{z^2 \Nref_v^3}{ 6\kappa^2} \right)dz \\
& \leq 2 \left( \frac{3 \kappa^2}{\Nref_v^3 }  \right)^{\frac{q}{2}} \int_{0}^\infty q z^{q-1} \exp\left(-\frac{z^2}{2} \right) dz =  2 \left(\frac{\sqrt{3} \kappa}{\Nref^{\frac{3}{2}}_v}\right)^q 2^{\frac{q}{2}} \Gamma\left(\frac{q}{2} +1\right) \leq 2 q! \left(\frac{\sqrt{3} \kappa}{\Nref^{\frac{3}{2}}_v}\right)^q.
\end{aligned}
\end{equation*}
By applying the same argument to $\zeta'_v$, we get for all $q\geq 2$, $v \in \Set{\Gdims}$: 
\begin{equation*}
\begin{aligned}
\expec_{Q_v}\left[\abs{\zeta'_v}^q\right] \leq 2 q! \left(\frac{\sqrt{3} \kappa}{\Ntest^{\frac{3}{2}}_v}\right)^q.
\end{aligned}
\end{equation*}
Then, these inequalities imply that: 
\begin{equation*}
\begin{aligned}
\sum_{v=1}^{\Gdims} \expec_{P_v}[\abs{\zeta_v}^q]+ \sum_{v=1}^{\Gdims} \expec_{Q_v}[\abs{\zeta'_v}^q]& \leq 2q! \sum_{v=1}^{\Gdims} \left[ \left(\frac{\sqrt{3}\kappa}{\Nref_v^{\frac{3}{2}}} \right)^{q} + \left(\frac{\sqrt{3}\kappa}{\Ntest_v^\frac{3}{2}} \right)^{q}  \right] \leq 2 q! \sum_{v=1}^{\Gdims} \left( \frac{\sqrt{3} \kappa}{\Nref_v^{\frac{3}{2}}}+ \frac{\sqrt{3} \kappa}{\Ntest_v^{\frac{3}{2}}} \right)^q \\
 &\leq2 q ! \sum_{v=1}^{\Gdims} \left( \sqrt{3} \kappa \eta_v^{\frac{3}{2}}\right)^q \leq \frac{q!}{2} \norm{2 \sqrt{3}\kappa(\eta_v^{\frac{3}{2}})_{v=1}^{\Gdims}}^2 \norm{\sqrt{3}\kappa(\eta_v^\frac{3}{2})_{v=1}^{\Gdims}}_{\infty}^{q-2}.
\end{aligned}
\end{equation*}
Then, the assumptions of Bernstein's inequality are satisfied with the constants: 
\begin{equation*}
 \nu=    \norm{2 \sqrt{3}\kappa(\eta_v^\frac{3}{2})_{v=1}^{\Gdims}}^2, \quad c=\norm{\sqrt{3}\kappa(\eta_v^{\frac{3}{2}})_{v=1}^{\Gdims}}_{\infty}.
\end{equation*}
Thus, with probability at least $1-\gamma$, we obtain: 
\begin{equation*}
\hat{\Sigma}^2(\Zpool)-\Sigma^2\leq \sqrt{3} \kappa \left(2 \sqrt{2 \log\left(\frac{1}{\gamma}\right)}  \norm{(\eta_v^{\frac{3}{2}})_{v=1}^{\Gdims}}+ \norm{(\eta_v^{\frac{3}{2}})_{v=1}^{\Gdims}}_{\infty} \log\left(\frac{1}{\gamma} \right) \right).
\end{equation*}
Similarly, we can show that with probability at least $1-\gamma$: 
\begin{equation*}
\hat{\Sigma}^2(\Zpool)-\Sigma^2 \geq - \sqrt{3} \kappa \left(2 \sqrt{2 \log\left(\frac{1}{\gamma}\right)}  \norm{(\eta_v^{\frac{3}{2}})_{v=1}^{\Gdims}}+ \norm{(\eta_v^{\frac{3}{2}})_{v=1}^{\Gdims}}_{\infty} \log\left(\frac{1}{\gamma} \right) \right).
\end{equation*}
Both inequalities and the union bound imply the result stated in the Lemma. 
\end{proof}

\inlinetitle{Bounding the error $\abs{ \MMDempun^2(\Ghilbert,\Zpool)- \MMD^2(\Ghilbert,\PG,\QG) }$}{.}

\begin{lemma}{\label{lemma:concentration_inequality_centered_MMD}}
If Assumptions \ref{ass:k_measurability_boundedness}-\ref{ass:independence}, and \ref{ass:sample_size} hold, then, for every $\gamma \in (0,1)$, the following holds with probability at least $1-\gamma$:
\begin{equation*}
\begin{aligned}
 \abs{ \MMDempun^2(\Ghilbert,\Zpool)- \MMD^2(\Ghilbert,\PG,\QG) }  &\leq  14 \kappa \left(2 \sqrt{2 \log\left(\frac{6}{\gamma}\right)}  \norm{(\eta_v)_{v=1}^{\Gdims}}+ \norm{(\eta_v)_{v=1}^{\Gdims}}_{\infty} \log\left(\frac{6}{\gamma} \right) \right) \\
& \quad + 4\sqrt{\kappa}\left(\sqrt{2 \log\left(\frac{6}{\gamma} \right)}+ \log\left( \frac{6}{\gamma} \right) \right) \norm{(\sqrt{ \eta_v } \norm{\meanPv-\meanQv})_{v=1}^{\Gdims}}. 
\end{aligned}
\end{equation*}
\end{lemma}
\begin{proof}

Decomposition \ref{eq:deviation_decomposition} and the triangle inequality yield: 
\begin{equation*}
\begin{aligned}
\abs{\MMDempun^2(\Ghilbert,\Zpool)  -   \MMD^2(\Ghilbert,\PG,\QG)}  
& \leq \abs{\norm{\mathbf{e}}_{\Ghilbert}^2 -\Sigma^2} +2 \abs{\dotG{\mathbf{e}}{\meanP-\meanQ}}+ \abs{\Sigma^2-\hat{\Sigma}^2(\Zpool)}. 
\end{aligned}
\end{equation*}
As a consequence of Lemmas \ref{lemma:quadratic_term}, \ref{lemma:linear_term} and \ref{lemma:variance_term}, we obtain with probability at least $1-\gamma$: 
\begin{equation*}
\begin{aligned}
  \abs{ \MMDempun^2(\Ghilbert,\Zpool)-  \MMD^2(\Ghilbert,\PG,\QG)}  & \quad \leq 12 \kappa \left(2 \sqrt{2\log\left(\frac{6}{\gamma}\right)} \norm{(\eta_v)_{v=1}^{\Gdims}}    + \log\left(\frac{6}{\gamma} \right) \norm{(\eta_v)_{v=1}^{\Gdims}}_{\infty} \right) \\
 & \quad + 4\sqrt{\kappa}\left(\sqrt{2 \log\left(\frac{6}{\gamma} \right)}+ \log\left( \frac{6}{\gamma} \right) \right) \norm{(\sqrt{ \eta_v } \norm{\meanPv-\meanQv})_{v=1}^{\Gdims}}  \\
 & \quad + \sqrt{3} \kappa \left(2 \sqrt{2 \log\left(\frac{6}{\gamma}\right)}  \norm{(\eta_v^{\frac{3}{2}})_{v=1}^{\Gdims}}+ \log\left(\frac{6}{\gamma} \right)\norm{(\eta_v^{\frac{3}{2}})_{v=1}^{\Gdims}}_{\infty}  \right) \\
& \quad \leq 14 \kappa \left(2 \sqrt{2 \log\left(\frac{6}{\gamma}\right)}  \norm{(\eta_v)_{v=1}^{\Gdims}}+  \log\left(\frac{6}{\gamma} \right) \norm{(\eta_v)_{v=1}^{\Gdims}}_{\infty} \right) \\
& \quad + 4\sqrt{\kappa}\left(\sqrt{2 \log\left(\frac{6}{\gamma} \right)}+ \log\left( \frac{6}{\gamma} \right) \right) \norm{(\sqrt{ \eta_v } \norm{\meanPv-\meanQv})_{v=1}^{\Gdims}}. 
\end{aligned}
\end{equation*}
   
\end{proof}

\subsection{Concentration bounds for $S_{\alpha}$ and $t_{\alpha}$}

\inlinetitle{Bounding $S_{\alpha}$}{.} To upper-bound $S_{\alpha}$, we study the behaviour of  $\MMDempun^2(\Ghilbert,\Zpool)$ when evaluated on the permuted datasets described in \Sec{sec:type_I_error_control}. We rely on Theorem 6.1 in \cite{Kim2022}, which provides an exponential concentration inequality for the test statistic $\MMDempun^2(\Hilbert,Z^{\tau})$. The theorem can be adapted easily to upper-bound $\abs{\MMDempun^2(\Hilbert,Z^{\tau})}$. We state this variant for completeness.
\begin{theorem}{\label{thm:theorem_51_kim}}(Theorem 6.1 in \cite{Kim2022}) Consider the test statistic $\MMDempun^2(\Hilbert,\Zpool^{\tau})$ computed on the permuted dataset $\Zpool^{\tau}$, where
$\Zpool=(X_1,\dots,X_{\Nref},X'_1,\dots,X'_{\Ntest})$, 
$X_1,\dots,X_{\Nref}$ are i.i.d observations from $P$, $X'_1,\dots,X'_{\Ntest}$ are i.i.d observations from $Q$, and $\tau \in \Permutations_{\Nref+\Ntest}$. Define $\Nref_{\min}=\min \{ \Nref,\Ntest\} \geq 2$, and: 
\begin{equation*}
  S_{\Nref,\Ntest}^2 =\frac{1}{\Nref_{\min}^2 (\Nref_{\min}-1)^2}\sup_{\tau \in \Permutations_{\Nref+\Ntest}}\sum_{i=1}^{\Nref_{\min}}  \sum_{j \neq i}^{\Nref_{\min}}   K(Z_{\tau_{i}},Z_{\tau_{j}})^2  \leq \frac{1}{\Nref_{\min}^2 (\Nref_{\min}-1)^2}
  \sum_{i=1}^{\Nref+\Ntest}  \sum_{j \neq i}^{\Nref+\Ntest}   \KernelFunc(Z_{i},Z_{j})^2.
\end{equation*}
Then, for $t>0$ and some constant $C>0$, we have:
\begin{equation*}
   \prob_{\tau}\left(\abs{\MMDempun^2(\Hilbert,\Zpool^{\tau})} \geq t|\Zpool\right) \leq 2 \exp \left(-C \min\left(\frac{t^2}{S_{\Nref,\Ntest}^2},\frac{t}{S_{\Nref,\Ntest}} \right) \right). 
\end{equation*}
\end{theorem}

\begin{lemma}{\label{lemma:quantile_sum_upperbound}} Under Assumptions \ref{ass:k_measurability_boundedness}--\ref{ass:independence}, and \ref{ass:sample_size}, the following inequality holds with probability $1-\gamma$ for every $\gamma \in (0,1)$:
\begin{equation*}
\MMDempun^2(\Ghilbert,\Zpool^{\vtau}) \leq \frac{2\epsilon \kappa}{C'}\left( 4\sqrt{ \log\left(\frac{1}{\gamma} \right)} \norm{(\eta_v)_{v=1}^{\Gdims}}  + \log\left(\frac{1}{\gamma} \right)\norm{(\eta_v)_{v=1}^{\Gdims}}_{\infty} \right).
\end{equation*}
\end{lemma}
\begin{proof}
By Assumption \ref{ass:independence}, $ \MMDempun^2(\Ghilbert,\Zpool^{\vtau})$ can be written as a sum of independent random variables: 
\begin{equation*}
  \MMDempun^2(\Ghilbert,\Zpool^{\vtau})  = \sum_{v=1}^{\Gdims} \MMDempun^2( \Hilbert,\Zpoolv^{\tau_v}).  
\end{equation*}
Without loss of generality,  assume that $\Nref_v= \min\{\Nref_v,\Ntest_v\}$. Then, we use Theorem \ref{thm:theorem_51_kim} to verify that the assumptions of Bernstein's inequality hold. For every $v \in \Set{\Gdims}$ and $q \geq 2$: 
\begin{equation*}
\begin{aligned}
    \expec_{\tau_v}\left[\left( \abs{\MMDempun^2( \Hilbert,\Zpoolv^{\tau_v})} \right)^{q} \cond \Zpool_v \right] &= \int_{0}^{\infty} q z^{q-1} \prob_{\tau_v}\left(\abs{\MMDempun^2(\Hilbert,\Zpool_v^{\tau_v})} \geq z|\Zpoolv\right)  dz \\
    & \leq 2\int_{0}^{S_{\Nref_v,\Ntest_v}}q z^{q-1} \exp\left(-  \frac{ C_{v} z^2}{S_{\Nref_v, \Ntest_v}^2} \right)dz  + 2\int_{S_{\Nref_v,\Ntest_v}}^{\infty} q z^{q-1}\exp\left(- \frac{ Cz}{S_{\Nref_v, \Ntest_v}} \right)dz \\
    & \leq 2\left(\frac{S_{\Nref_v,\Ntest_v}^2}{2C_v} \right)^{\frac{q}{2}} \int_{0}^{\infty} qz^{q-1} \exp\left(-\frac{z^2}{2} \right)d z +  2\left(\frac{S_{\Nref_v,\Ntest_v}}{C_v} \right)^{q} \int_{0}^{\infty} qz^{q-1} \exp(-z) dz  \\
    & \leq  2\left(\frac{S_{\Nref_v,\Ntest_v}^2}{2C_v} \right)^{\frac{q}{2}} 2^{\frac{q}{2}} \Gamma(\frac{q}{2}+1)  + 2\left(\frac{S_{\Nref_v,\Ntest_v}}{C_v} \right)^{q} \Gamma(q+1) \leq  \frac{ 4S_{\Nref_v \Ntest_v}^q q!}{C'^q_v}.
    \end{aligned}
    \end{equation*}
where $C_v'= C_v \wedge \sqrt{C_v}$.

Assumption \ref{ass:sample_size} implies that: 
\begin{equation*}
   \frac{\Nref_v+\Ntest_v}{\Nref_v(\Nref_v-1)} \leq 2 \epsilon \eta_v. 
\end{equation*}
Then, by Assumption \ref{ass:k_measurability_boundedness}, we obtain: 
\begin{equation*}
    S^2_{\Nref_v,\Ntest_v} \leq \frac{(\Nref_v+\Ntest_v)(\Nref_v+\Ntest_v-1)}{\Nref_v^2(\Nref_v-1)^2} \kappa^2 \leq \frac{(\Nref_v +\Ntest_v)^2}{(\Nref_v)^2 (\Nref_v-1)^2} \kappa^2 \leq 4 \epsilon^2 \eta_v^2 \kappa^2.
\end{equation*}

By fixing $C'=\min_{v=\{1,\dots,\Gdims\}} C'_v$ and summing over $\Set{\Gdims}$:
\begin{equation*}
\begin{aligned}
\sum_{v=1}^{\Gdims}  \expec_{\tau_v}\left[\abs{ \MMDempun^2( \Hilbert,\Zpoolv^{\tau_v})}^{q}  \cond \Zpool_v \right] & \leq 4 q! \sum_{v=1}^{\Gdims} \left( \frac{2 \epsilon  \eta_v \kappa}{C'}  \right)^{q }  \leq \frac{q!}{2} \norm{ \frac{2 \epsilon\kappa}{C'} (\eta_v)_{v=1}^{\Gdims}}_{\infty}^{q-2} \norm{ \frac{4 \sqrt{2} \epsilon \kappa}{C'} (\eta_v)_{v=1}^{\Gdims}}^2.
\end{aligned}
\end{equation*}
Observe that for all $v \in \Set{\Gdims}$, \Expr{eq:unbiased_MMD} implies: 
\begin{equation}
\begin{aligned}
& \expec_{\tau_v}\left[\MMDempun^2( \Hilbert,\Zpoolv^{\tau_v})  \cond \Zpool_v \right] =   \frac{1}{\Nref_v(\Nref_v-1)} \sum_{i=1}^{\Nref_v} \sum_{j\neq i }^{\Nref_v} \expec_{\tau_v} \left[\KernelFunc(Z_{v,\tau_{v,i}},Z_{v,\tau_{v,j}}) \cond\Zpoolv \right] \\
& + \frac{1}{\Ntest_v (\Ntest_v-1)} \sum_{i=1}^{\Ntest_v} \sum_{j \neq i}^{\Ntest_v}  \expec_{\tau_v}\left[\KernelFunc(Z_{v,\tau_{v,\Nref_v+i}},Z_{v,\tau_{v,\Nref_v+j}})\cond\Zpoolv\right]   - \frac{2}{\Nref_v\Ntest_v} \sum_{i=1}^{\Nref_v}\sum_{j=1}^{\Ntest_v} \expec_{\tau_v}\left[\KernelFunc(Z_{v,\tau_{v,i}},Z_{v,\tau_{v,\Nref_v+j}})\cond\Zpoolv\right], \\
&= \expec_{\tau_v}\left[\KernelFunc(Z_{v,\tau_{v,1}},Z_{v,\tau_{v,2}}) \cond\Zpoolv \right]+\expec_{\tau_v}\left[\KernelFunc(Z_{v,\tau_{v,1}},Z_{v,\tau_{v,2}}) \cond\Zpoolv \right]- 2 \expec_{\tau_v}\left[\KernelFunc(Z_{v,\tau_{v,1}},Z_{v,\tau_{v,2}}) \cond\Zpoolv \right]\\
&=0,
\end{aligned}
\end{equation}
where the second follows from the fact that $\tau_v$ is sampled uniformly from $\Permutations_{\Nref_v+\Ntest_v}$. 
As a consequence: 
\begin{equation}
\expec_{\vtau}\left[\MMDempun^2(\Ghilbert,\Zpool^{\vtau}) \cond \Zpool \right] =\sum_{v=1}^{\Gdims} \expec_{\tau_v}\left[\MMDempun^2( \Hilbert,\Zpoolv^{\tau_v})  \cond \Zpool_v \right] =0 
\end{equation}

Then, after applying Bernstein's inequality, we obtain,  with probability at least $1-\gamma$:
\begin{equation*}
 \MMDempun^2(\Ghilbert,\Zpool^{\vtau}) \leq \frac{2\epsilon \kappa}{C'}\left(4 \sqrt{ \log\left(\frac{1}{\gamma} \right)} \norm{(\eta_v)_{v=1}^{\Gdims}}  + \log\left(\frac{1}{\gamma} \right)\norm{(\eta_v)_{v=1}^{\Gdims}}_{\infty} \right).
\end{equation*}
\end{proof}

In this section, we denote by $S_{\alpha}^{\infty}$ the threshold computed using all $T^{\infty}$ possible permutations, and by $S_{\alpha}$ the threshold computed using $T$ sampled permutations.

\begin{lemma}{\label{lemma:concentration_permutation_sum}} Under Assumptions \ref{ass:k_measurability_boundedness}-\ref{ass:independence}, and \ref{ass:sample_size} let   
$\alpha \in (0,1)$ and $T \geq \frac{18}{\alpha^2}  \log\left(\frac{2}{\gamma}\right) $. Then for $\gamma \in (0,1)$,  it holds with probability $1-\gamma$: 
\begin{equation*}
\begin{aligned}
  S_{\alpha}  &\leq  S_{\frac{\alpha}{2}}^{\infty}  \leq \frac{2\epsilon \kappa}{C'}\left(4 \sqrt{\log\left(\frac{2}{\alpha} \right)} \norm{(\eta_v)_{v=1}^{\Gdims}}  + \log\left(\frac{2}{\alpha} \right)\norm{(\eta_v)_{v=1}^{\Gdims}}_{\infty} \right)
\end{aligned}
\end{equation*}
\end{lemma}
\begin{proof}

Let us define the event:
\begin{equation*}
\begin{aligned}
A= \left\{\sup_{u \in \R} \abs{\frac{1}{T} \sum_{t=1}^{T} \Ind{\MMDempun^2 (\Ghilbert,\Zpool^{\vtau^t})\leq u } - \frac{1}{T^{\infty}} \sum_{t=1}^{T^{\infty}}  \Ind{ \MMDempun^2 (\Ghilbert,\Zpool^{\vtau^t})  \leq u }}\leq \sqrt{\frac{\log\left(\frac{2}{\gamma} \right)}{2T}} \right\}
\end{aligned}
\end{equation*}
By the DKW inequality (Theorem~\ref{thm:DKW_inequality}), $\prob_{\permutation}(A|\Zpool) \geq 1- \gamma$. Moreover, under $A$: 
\begin{equation}{\label{eq:t_ma_t_ma_inf}}
\begin{aligned}
  S_{\alpha}&= \inf \left\{u\in\R\Bigg| 1-\alpha \leq \frac{1}{T+1} \sum_{t=0}^{T} \Ind{ \MMDempun^2 (\Ghilbert,\Zpool^{\vtau^t}) \leq u }  \right\} 
  \\
  & \leq \inf \left\{u\in\R\Bigg| (1-\alpha)\left(\frac{T+1}{T} \right) \leq \frac{1}{T} \sum_{t=1}^{T} \Ind{ \MMDempun^2 (\Ghilbert,\Zpool^{\vtau^t}) \leq u}   \right\}  \\
& \leq \inf \left\{ u \in \R| (1-\alpha)\left(\frac{T+1}{T} \right) +  \sqrt{\frac{1}{2 T}\log\left( \frac{2}{\gamma}\right) }\leq  \frac{1}{T^{\infty}} \sum_{t=1}^{T^{\infty}} \Ind{ \MMDempun^2 (\Ghilbert,\Zpool^{\vtau^t})  \leq u}  \right\} \\
& \leq \inf \left\{ u \in \R| (1-\frac{\alpha}{2})\leq  \frac{1}{T^{\infty}} \sum_{t=1}^{T^{\infty}} \Ind{\MMDempun^2 (\Ghilbert,\Zpool^{\vtau^t}) \leq u}  \right\}  =  S_{\frac{\alpha}{2}}^{\infty}.
\end{aligned}
\end{equation}
The last inequality holds if: 
\begin{equation*}
    (1-\alpha)\left(\frac{T+1}{T} \right) +  \sqrt{\frac{1}{2 T}\log\left( \frac{2}{\gamma} \right)} \leq 1-\frac{\alpha}{2},
\end{equation*}
which is implied by the inequality: 
\begin{equation*}
     T \geq \frac{4}{\alpha^2}\left(\frac{1}{2}\log\left(\frac{2}{\gamma}\right)+ 2(1-\alpha)\alpha \right).
\end{equation*}
To verify that $T$ satisfies this inequality, notice that for $\alpha \in (0,1)$, $(1-\alpha)\alpha \leq \frac{1}{2} \leq 2\log(2) \leq 2\log(\frac{2}{\gamma})$, and as a consequence: 
\begin{equation*}
    \frac{4}{\alpha^2}\left(\frac{1}{2}\log(\frac{2}{\gamma})+ 2(1-\alpha)\alpha \right)\leq \frac{18}{\alpha^2}  \log\left(\frac{2}{\gamma}\right) \leq T,  
\end{equation*}
Therefore, by \Ineq{eq:t_ma_t_ma_inf}  and Lemma~\ref{lemma:quantile_sum_upperbound}, the following inequality holds with probability $1-\gamma$
\begin{equation*}
\begin{aligned}
  S_{\alpha}  &\leq  S_{\frac{\alpha}{2}}^{\infty}  \leq \frac{2\epsilon \kappa}{C'}\left(4 \sqrt{ \log\left(\frac{2}{\alpha} \right)} \norm{(\eta_v)_{v=1}^{\Gdims}}  + \log\left(\frac{2}{\alpha} \right)\norm{(\eta_v)_{v=1}^{\Gdims}}_{\infty} \right).
\end{aligned}
\end{equation*}
\end{proof}

\inlinetitle{Bounding $t_{ \alpha}$}{.} In this section, we denote by $t_{\alpha}^{\infty}$ the threshold computed using all $T^{\infty}$ possible permutations, and by $t_{\alpha}$ the threshold computed using $T$ sampled permutations.

To study the quantile $t_{\alpha}$ defined in \Eq{eq:type_I_error_control}, for $v \in \Set{\Gdims}$, let $\prob_{\tau}(\cdot|\Zpoolv)$ denote the uniform probability measure on $\Permutations_{v}$, conditional on the pooled sample $\Zpoolv$. 
More explicitly, for every $\tau' \in \Permutations_{v}$, we have: 
\begin{equation*}
\prob_{\tau}(\tau=\tau' \mid\Zpoolv) 
=
\frac{1}{(\Nref_v+\Ntest_v)!}.
\end{equation*}

Let $\omega=(\omega_1,\dots,\omega_{\Nref_v})$ be an ordered sample drawn without replacement from the $\{1,\dots,\Nref_v+\Ntest_v\}$. We denote by $\subsampleset_{\Nref_v,\Nref_v+\Ntest_v}$ the set of all such ordered subsamples, and  by $\prob_{\omega}(\cdot|\Zpoolv)$  the uniform probability measure on $\subsampleset_{\Nref_v,\Nref_v+\Ntest_v}$, conditional on $\Zpoolv$. That is, for every  $\omega' \in \subsampleset_{\Nref_v,\Nref_v+\Ntest_v}$, we have:
\begin{equation*}
\prob_{\omega}(\omega=\omega'|\Zpoolv)
=
\frac{\Ntest_v!}{(\Nref_v+\Ntest_v)!}.
\end{equation*}
Observe that the test statistic $\MMDemp^2(\Hilbert,\Zpoolv)$ can be rewritten as: 
\begin{equation*}
\begin{aligned}
   \MMDemp^2(\Hilbert,\Zpoolv) &=  \normH{\frac{1}{\Nref_v} \sum_{i=1}^{\Nref_v} \KernelFunc(X_{v,i},\cdot) -  \frac{1}{\Ntest_v}\sum_{i=1}^{\Ntest_v} \KernelFunc(X'_{v,i},\cdot)}^2  = \eta_v^2 \normH{\sum_{i=1}^{\Nref_v}\left( \KernelFunc(Z_{v,i},\cdot) -  \frac{1}{\Nref_v+\Ntest_v}\sum_{j=1}^{\Nref_v+\Ntest_v} \KernelFunc(Z_{v,j},\cdot)\right)}^2 \\
   & = \eta_{v}^2 \normH{\sum_{i=1}^{\Nref_v}\overline{\KernelFunc}(Z_{v,i},\cdot)}^2,
\end{aligned}
\end{equation*}
where: 
\begin{equation}{\label{eq:centralized_kernel}}
\overline{\KernelFunc}(Z_{v,i},\cdot)=\KernelFunc(Z_{v,i},\cdot) - \frac{1}{\Nref_v+\Ntest_v} \sum_{l=1}^{\Nref_v+\Ntest_v}  \KernelFunc(Z_{v,l},\cdot) \ \ \text{for} \ \ i \in \{1,\dots,\Nref_v+\Ntest_v\}.  
\end{equation}
Hence, the test statistic computed on the permuted dataset $\Zpoolv^{\tau}$ with 
$\tau=(\tau_1,\dots,\tau_{\Nref_v+\Ntest_v}) \in \Permutations_{v}$ reads: 
\begin{equation}{\label{eq:mmd_permuted_dataset}}
\begin{aligned}
   \MMDemp^2(\Hilbert,\Zpoolv^{\tau}) 
   & = \eta_v^2 \normH{ \sum_{i=1}^{\Nref_v} \left(\KernelFunc(Z_{v,\tau_i},\cdot) -  \frac{1}{\Nref_v+\Ntest_v}\sum_{j=1}^{\Nref_v+\Ntest_v} \KernelFunc(Z_{v,\tau_j},\cdot)\right)}^2   = \eta_{v}^2 \normH{\sum_{i=1}^{\Nref_v}\overline{\KernelFunc}(Z_{v,\tau_{i}},\cdot)}^2.
\end{aligned}
\end{equation}
Now, consider the test statistic defined in terms of ordered samples drawn without replacement: 
\begin{equation}{\label{eq:mmd_subsample_dataset}}
\begin{aligned}
   \MMDemp^2(\Hilbert,\Zpoolv^{\omega}) 
   & = \eta_v^2 \normH{\sum_{i=1}^{\Nref_v}\overline{\KernelFunc}(Z_{v,\omega_i},\cdot)}^2.  \\
\end{aligned}
\end{equation}
And consider the map:
\begin{equation}
\Psi: \Permutations_{v} \rightarrow \subsampleset_{\Nref_v,\Nref_v+\Ntest_v}, \quad \Psi(\tau)=(\tau_{1},\dots,\tau_{\Nref_v}).    
\end{equation}
Once the sample $\Zpoolv$ is fixed, the value of the test statistic
$\MMDemp^2(\Hilbert,\Zpoolv^{\tau})$ depends on $\tau$
only through its first $\Nref_v$ entries.
Hence, by \Eq{eq:mmd_permuted_dataset}, we have:
\begin{equation*}
  \MMDemp^2(\Hilbert,\Zpoolv^{\tau}) =     \MMDemp^2(\Hilbert,\Zpoolv^{\Psi(\tau)}). 
\end{equation*}
Moreover, if $\tau$ is uniformly distributed over $\Permutations_v$, then the random variable $\Psi(\tau)$ is uniformly distributed over $\subsampleset_{\Nref_v,\Nref_v+\Ntest_v}$. Therefore, for every $\delta>0$: 
\begin{equation}{\label{eq:equivalence_MMD_estimators}}
\begin{aligned}
\prob_{\tau}\left(\MMDemp^2(\Hilbert,\Zpoolv^{\tau}) \geq \delta | \Zpoolv\right)&= \prob_{\tau}\left(\MMDemp^2(\Hilbert,\Zpoolv^{\Psi(\tau)}) \geq \delta | \Zpoolv\right)\\
& =\prob_{\omega}\left(\MMDemp^2(\Hilbert,\Zpoolv^{\omega}) \geq \delta | \Zpoolv\right).
\end{aligned}
\end{equation}

The following lemma is a consequence of \Expr{eq:equivalence_MMD_estimators} and Theorem 1 of \cite{Schneider2016} restated in Theorem \ref{thm:theorem_1_schneider} for completeness. 

\begin{lemma}{\label{lemma:mmd_permutation_bound}} Under Assumptions \ref{ass:k_measurability_boundedness} and \ref{ass:separability}, and $\Nref_v,\Ntest_v\geq 2$ we have that for all $\delta>0$ the following holds: 
\begin{equation*}
\prob_{\tau}\left(\MMDemp(\Hilbert,\Zpoolv^{\tau}) \geq \delta \cond \Zpoolv\right) \leq 2 \exp\left(-\frac{\delta^2}{12\kappa\eta_v}\right). 
\end{equation*}
\end{lemma}
\begin{proof}
We begin by verifying the assumptions of Theorem \ref{thm:theorem_1_schneider}. It is straightforward to verify that $\Hilbert$ is a $(2,1)$-smooth Banach space. Hence, by Assumption \ref{ass:separability},  $(\Hilbert,\normH{\cdot})$ is a $(2,1)$-separable Banach space. Moreover, Assumption \ref{ass:k_measurability_boundedness} implies that: 
\begin{equation*}
    \normH{\KernelFunc(Z_{v,i},\cdot)}\leq \sqrt{\kappa},\quad \forall i \in \Set{\Nref_v+\Ntest_v}.
\end{equation*}
Therefore, the assumptions of Theorem \ref{thm:theorem_1_schneider} hold and for all $\delta >0$,  $\omega=(\omega_{1},\dots,\omega_{\Nref_v})$ we obtain for every $\delta'>0$: 
\begin{equation}{\label{eq:scheider_consequence}}
\begin{aligned}
\prob_{\subsample}\left(\normH{\sum_{i=1}^{\Nref_v}\overline{\KernelFunc}(Z_{v,\omega_{i}},\cdot)} \geq \Nref_v \delta' \cond \Zpoolv\right)   & \leq 2 \exp\left(-\frac{\Nref_v (\delta')^2}{ 8\kappa\left(1-\frac{\Nref_v-1}{\Nref_v+\Ntest_v} \right) }\right)  \leq 2 \exp\left(-\frac{\Nref_v(\Nref_v+\Ntest_v) (\delta')^2}{ 8\kappa (\Ntest_v+1) }\right).
\end{aligned}
\end{equation}
\Expr{eq:mmd_subsample_dataset} and \Ineq{eq:scheider_consequence} imply for $\delta'=\frac{\delta \Ntest_v}{(\Nref_v+\Ntest_v)}  $: 
\begin{equation*}
\begin{aligned}
  \prob_{\subsample}\left(    \MMDemp(\Hilbert,\Zpoolv^{\subsample}) \geq \delta   \cond \Zpoolv\right) &=   \prob_{\subsample}\left(  \normH{\sum_{i=1}^{\Nref_v}\overline{\KernelFunc}(Z_{v,\omega_{i}},\cdot)}  \geq \frac{ \Nref_v \Ntest_v \delta }{(\Nref_v+\Ntest_v)}  \cond \Zpoolv\right) \\
  & \leq 2 \exp\left(-\frac{\Nref_v\Ntest_v \delta^2 }{ 8\kappa(\Ntest_v+\Nref_v)  }\left(\frac{\Ntest_v}{\Ntest_v+1}\right)\right) \leq 2 \exp\left(-\frac{\delta^2}{12\kappa\eta_v}\right).
\end{aligned}
\end{equation*}
In the last inequality, we applied the assumption that $\Ntest_v \geq 2$.

Hence, the inequality of the lemma follows from \Expr{eq:equivalence_MMD_estimators}.  
\end{proof}

\begin{lemma}{\label{lemma:concentration_permutation_max}} Under Assumptions \ref{ass:k_measurability_boundedness}-- \ref{ass:independence} and  $\Nref_v,\Ntest_v \geq 2$ $\forall v \in \Set{\Gdims}$,  let   
$\alpha \in (0,1)$, $\gamma \in (0,1)$, and $T \geq \frac{18}{\alpha^2}  \log\left(\frac{2}{\gamma}\right) $. Then it holds with probability at least $1-\gamma$ 
\begin{equation*}
\begin{aligned}
  t_{\alpha}  &\leq  12 \kappa \log\left(\frac{4\Gdims}{\alpha} \right).
\end{aligned}
\end{equation*}
\end{lemma}

\begin{proof}

Using the same argument as in the proof of Lemma~\ref{lemma:concentration_permutation_sum}, we can show that our assumption on the number of permutations implies with probability $1-\gamma$, that $t_{\alpha}\leq t_{\frac{\alpha}{2}}^{\infty}$. 

Now, as a consequence of the union bound and Lemma~\ref{lemma:mmd_permutation_bound}, we obtain:
\begin{equation*}
\begin{aligned}
 \prob_{\vtau}\left(\max_{v \in \Set{\Gdims} } \frac{\MMDemp^2(\Hilbert,\Zpoolv^{\tau_v})}{\eta_v} \geq  12 \kappa \log\left(\frac{4\Gdims}{\alpha} \right) \cond \Zpool\right)  & \leq \sum_{v=1}^{\Gdims} \prob_{\tau_v}\left(\MMDemp(\Hilbert,\Zpoolv^{\tau_v})\geq \sqrt{12 \kappa \eta_v \log\left(\frac{4\Gdims}{\alpha} \right)}  \cond \Zpoolv\right) \\
 & \leq \sum_{v=1}^{\Gdims} \frac{\alpha}{2\Gdims}= \frac{\alpha}{2},
 \end{aligned}
\end{equation*}
which implies: 
\begin{equation*}
    t_{\frac{\alpha}{2}}^{\infty} \leq 12 \kappa \log\left(\frac{4 \Gdims}{\alpha} \right). 
\end{equation*}
\end{proof}

\subsection{Proof of Theorem \ref{thm:minimum_separation_sparse}}{\label{sec:thm_2}}

We have that for any $((P_v,Q_v))_{v=1}^{\Gdims}  \in (\Pspace(\X) \times \Pspace(\X))^{\Gdims}$ such that $\meanP-\meanQ \in \Fspace$, and $\MMD(\Ghilbert,\PG,\QG)\geq \rho$ with $\rho >0$, the associated type II error of the test $\phi^{\operatorname{sparse}}_{\alpha}$ can be upper-bounded as follows: 
\begin{equation}
{\label{eq:sum_power_test_dense_sparse}}
\begin{aligned}
  \prob( \phi^{\operatorname{sparse}}_{\alpha}(\Zpool)=0) &= \prob\left( \{\phi^{\operatorname{sum}}_{\frac{\alpha}{2}}(\Zpool)=0\}\cap \{\phi^{\max}_{\frac{\alpha}{2}}(\Zpool)=0\}\right) \\ &\leq \prob\left( \phi^{\operatorname{sum}}_{\frac{\alpha}{2}}(\Zpool)=0\right) \wedge \prob\left( \phi^{\max}_{\frac{\alpha}{2}}(\Zpool)=0\right),
\end{aligned}
\end{equation}
meaning the Type II error of $\phi^{\operatorname{sparse}}_{\alpha}$ is upper-bounded by $\beta$ if  the Type II error of either $\phi^{\operatorname{sum}}_{\frac{\alpha}{2}}(\Zpool)$ or $\phi^{\max}_{\frac{\alpha}{2}}(\Zpool)$ is upper-bounded by $\beta$.  

\inlinetitle{Bounding the type II error of the test $\phi^{\operatorname{sum}}_{\frac{\alpha}{2}}$}{:} Let us start by introducing the following events: 
\begin{equation}
\begin{aligned}
\mathcal{A}& =\Bigg\{\MMDempun^2(\Ghilbert,\Zpool)-\MMD^2(\Ghilbert,\PG,\QG)  < - 14 \kappa \left(2 \sqrt{2 \log\left(\frac{12}{\beta}\right)}  \norm{(\eta_v)_{v=1}^{\Gdims}}+ \log\left(\frac{12}{\beta} \right) \norm{(\eta_v)_{v=1}^{\Gdims}}_{\infty}  \right) \\
&\quad  \quad - 4\sqrt{\kappa}\left(\sqrt{2 \log\left(\frac{12}{\beta} \right)}+ \log\left( \frac{12}{\beta} \right) \right) \norm{(\sqrt{ \eta_v } \norm{\meanPv-\meanQv})_{v=1}^{\Gdims}} \Bigg\}, \\
\mathcal{B}&= \left\{S_{\frac{\alpha}{2}} > \frac{2\epsilon \kappa}{C'}\left(4 \sqrt{ \log\left(\frac{4}{\alpha} \right)} \norm{(\eta_v)_{v=1}^{\Gdims}}  + \log\left(\frac{4}{\alpha} \right)\norm{(\eta_v)_{v=1}^{\Gdims}}_{\infty} \right)  \right\}. \\
\end{aligned}
\end{equation}
Notice that as a consequence of Lemmas \ref{lemma:concentration_inequality_centered_MMD} and \ref{lemma:concentration_permutation_sum}, we have that $\prob(\mathcal{A})\leq \frac{\beta}{2}$, $\prob(\mathcal{B})\leq \frac{\beta}{2}$. 

Then we can upper bound the Type II error of $\phi^{\operatorname{sum}}_{\frac{\alpha}{2}}$ as follows: 
\begin{equation}{\label{eq:power_test_dense}}
\begin{aligned}
 \prob\left( \phi^{\operatorname{sum}}_{\frac{\alpha}{2}}(\Zpool)=0\right) &= \prob\left(  \MMDempun^2(\Ghilbert,\Zpool) \leq S_{\frac{\alpha}{2}}  \right) \\
&  \leq  \prob\left( \{\MMDempun^2(\Ghilbert,\Zpool) \leq S_{\frac{\alpha}{2}} \} \cap \mathcal{A}^{\complement}  \right) + \prob(\mathcal{A}) \\
 & \leq \prob\left( \MMD^2( \Ghilbert,\PG,\QG) \leq S_{\frac{\alpha}{2}} +  14 \kappa \left(2 \sqrt{2 \log\left(\frac{12}{\beta}\right)}  \norm{(\eta_v)_{v=1}^{\Gdims}}+  \log\left(\frac{12}{\beta} \right) \norm{(\eta_v)_{v=1}^{\Gdims}}_{\infty} \right) \right. \\
 &  \left. +  4\sqrt{\kappa}\left(\sqrt{2 \log\left(\frac{12}{\beta} \right)}+ \log\left( \frac{12}{\beta} \right) \right) \norm{(\sqrt{ \eta_v } \norm{\meanPv-\meanQv})_{v=1}^{\Gdims}} \right)+ \frac{\beta}{2} \\
 & \leq \prob\left( \Bigg\{ \MMD^2( \Ghilbert,\PG,\QG)  \leq S_{\frac{\alpha}{2}} +  14 \kappa \left(2 \sqrt{2 \log\left(\frac{12}{\beta}\right)}  \norm{(\eta_v)_{v=1}^{\Gdims}}+ \log\left(\frac{12}{\beta} \right) \norm{(\eta_v)_{v=1}^{\Gdims}}_{\infty}   \right) \right. \\
 &  \left. +  4\sqrt{\kappa}\left(\sqrt{2 \log\left(\frac{12}{\beta} \right)}+ \log\left( \frac{12}{\beta} \right) \right) \norm{(\sqrt{ \eta_v } \norm{\meanPv-\meanQv})_{v=1}^{\Gdims}} \Bigg\} \cap \mathcal{B}^{\complement} \right)+ \prob(\mathcal{B})+ \frac{\beta}{2} \\
 & \leq \prob\left(\MMD^2( \Ghilbert,\PG,\QG)  \leq  14 \kappa \left(2 \sqrt{2 \log\left(\frac{12}{\beta}\right)}  \norm{(\eta_v)_{v=1}^{\Gdims}}+  \log\left(\frac{12}{\beta} \right) \norm{(\eta_v)_{v=1}^{\Gdims}}_{\infty} \right) \right. \\
 &   +  4\sqrt{\kappa} \left(\sqrt{2 \log\left(\frac{12}{\beta} \right)}+ \log\left( \frac{12}{\beta} \right) \right) \norm{(\sqrt{ \eta_v } \norm{\meanPv-\meanQv})_{v=1}^{\Gdims}} + \\
 & \left. \frac{2\epsilon \kappa}{C'}\left( 4\sqrt{\log\left(\frac{4}{\alpha} \right)} \norm{(\eta_v)}  + \log\left(\frac{4}{\alpha} \right)\norm{(\eta_v)_{v=1}^{\Gdims}}_{\infty} \right)   \right)+ \beta.
 \end{aligned}
\end{equation}

Let us introduce the variables: 
\begin{equation*}
\begin{aligned}
    b&=  2\sqrt{\kappa}\left(\sqrt{2 \log\left(\frac{12}{\beta} \right)}+ \log\left( \frac{12}{\beta} \right) \right)  \norm{(\sqrt{\eta_v})_{v=1}^{\Gdims}}_{\infty}, \\
    c& = 7 \kappa \left(2 \sqrt{2 \log\left(\frac{12}{\beta}\right)}  \norm{(\eta_v)_{v=1}^{\Gdims}}+ \norm{(\eta_v)_{v=1}^{\Gdims}}_{\infty} \log\left(\frac{12}{\beta} \right) \right) \\
    &+ \frac{\epsilon \kappa}{ C'}\left( 4\sqrt{\log\left(\frac{4}{\alpha} \right)} \norm{(\eta_v)_{v=1}^{\Gdims}}  + \log\left(\frac{4}{\alpha} \right)\norm{(\eta_v)_{v=1}^{\Gdims}}_{\infty} \right) \\
    & \leq 4\left( 7 \kappa \vee \frac{2\epsilon \kappa}{C'} \right)\sqrt{2\log\left( \frac{48}{\alpha \beta} \right)} \norm{(\eta_v)_{v=1}^{\Gdims}} + 2 \left( 7 \kappa \vee \frac{\epsilon \kappa}{ C'} \right) \log\left( \frac{48}{\alpha \beta}\right)\norm{(\eta_v)_{v=1}^{\Gdims}}_{\infty}.
\end{aligned}
\end{equation*}
Thanks to Ineq \ref{eq:power_test_dense}, the following holds: 
\begin{equation}{\label{eq:type_II_error_test_sum}}
    \prob\left( \phi^{\operatorname{sum}}_{\frac{\alpha}{2}}(\Zpool)=0\right)   \leq \beta,
\end{equation}
under the condition that: 
\begin{equation*}
    \MMD^2(\Ghilbert,\PG,\QG) - 2b \MMD(\Ghilbert,\PG,\QG) -2 c > 0.
\end{equation*}
Solving this quadratic inequality, we obtain that the inequality holds whenever: 
\begin{equation}
    \MMD(\Ghilbert,\PG,\QG) > b + \sqrt{b^2+2c}.
\end{equation}
Furthermore, notice: 
\begin{equation}{\label{eq:quadratic_term_sum}}
\begin{aligned}
  b + \sqrt{b^2+2c} &< 2 b+ \sqrt{2c}   \\
 &  \leq    4\sqrt{\kappa}\left(\sqrt{2 \log\left(\frac{12}{\beta} \right)}+ \log\left( \frac{12}{\beta} \right) \right)  \norm{(\sqrt{\eta_v})_{v=1}^{\Gdims}}_{\infty}  +2 \sqrt{2\left( 7 \kappa \vee \frac{2\epsilon \kappa}{C'} \right)} \left(2 \log\left(\frac{48}{\alpha \beta} \right) \right)^{\frac{1}{4}} \norm{(\eta_v)_{v=1}^{\Gdims}}^{\frac{1}{2}} \\
 &+ 2\sqrt{ \left( 7 \kappa \vee \frac{\epsilon \kappa}{ C'} \right) \log\left( \frac{48}{\alpha \beta}\right) } \norm{(\sqrt{\eta_v})_{v=1}^{\Gdims}}_{\infty} \\
& \leq C_2(\alpha,\beta) \norm{(\eta_v)_{v=1}^{\Gdims}}^{\frac{1}{2}}.
\end{aligned}
\end{equation}
where the last inequality holds since $\norm{(\sqrt{\eta_v})_{v=1}^{\Gdims}}_{\infty} \leq \left(\sum_{v=1}^{\Gdims}\eta_v^2 \right)^{\frac{1}{4}}=\norm{(\eta_v)_{v=1}^{\Gdims}}^{\frac{1}{2}}$, and: 
\begin{equation*}
\begin{aligned}
    C_2(\alpha,\beta)& =   4\sqrt{\kappa}\left(\sqrt{2 \log\left(\frac{12}{\beta} \right)}+ \log\left( \frac{12}{\beta} \right) \right)+2 \sqrt{2\left( 7 \kappa \vee \frac{2\epsilon \kappa}{C'} \right)} \left(2 \log\left(\frac{48}{\alpha \beta} \right) \right)^{\frac{1}{4}} + 2\sqrt{ \left( 7 \kappa \vee \frac{\epsilon \kappa}{ C'} \right) \log\left( \frac{48}{\alpha \beta}\right) }
\end{aligned}
\end{equation*}

Inequality \ref{eq:quadratic_term_sum} implies that if the following inequality holds: 
\begin{equation}{\label{eq:minimim_separation_radius_sum}}
    \MMD(\Ghilbert,\PG,\QG) \geq C_2(\alpha,\beta) \norm{(\eta_v)_{v=1}^{\Gdims}}^{\frac{1}{2}},
\end{equation}
then the Type II error of $\phi^{\operatorname{sum}}_{\frac{\alpha}{2}}(\Zpool)$ would be upper-bounded by $\beta$ (\Eq{eq:type_II_error_test_sum}). 

\inlinetitle{Bounding the type II error of the test $\phi^{\operatorname{\max}}_{\frac{\alpha}{2}}$}{:} 

To upper-bound the Type II error of the test $\phi^{\max}_{\frac{\alpha}{2}}$, we start with the following inequality: 
\begin{equation}{\label{eq:power_test_max}}
\begin{aligned}
\prob(\phi^{\max}_{\frac{\alpha}{2}}(\Zpool)=0)  &\leq  \prob\left( \forall v \in \Set{\Gdims} :  \frac{\MMDemp^2(\Hilbert,\Zpoolv)}{\eta_v}  \leq t_{\frac{\alpha}{2}} \right)  \leq  \inf_{v \in \Set{\Gdims}} \prob\left(  \MMDemp^2(\Hilbert,\Zpoolv)\leq \eta_v t_{\frac{\alpha}{2}} \right).  \\
\end{aligned}
\end{equation}
Then, we observe that: 
\begin{equation*}
\begin{aligned}
    \MMDemp^2(\Hilbert,\Zpool_v)&= \MMD^2(\Hilbert,P_v,Q_v)  +\normH{(\meanempPv-\meanPv)-(\meanempQv-\meanQv)}^2  - 2 \dotH{e_v-e_v'}{\meanPv-\meanQv}  \\ 
    & \geq \MMD^2(\Hilbert,P_v,Q_v) - 2 \abs{\dotH{e_v-e_v'}{\meanPv-\meanQv} }. 
\end{aligned}
\end{equation*}
Now let us consider the events:  
\begin{equation*}
\begin{aligned}
  \mathcal{C}&= \left\{\abs{\dotH{e_v-e_v'}{\meanPv-\meanQv}} > \sqrt{2 \eta_v \kappa \log\left(\frac{4}{\beta} \right) } \MMD(\Hilbert,P_v,Q_v) \right\},  \\
 \mathcal{D}& = \left\{ t_{\frac{\alpha}{2}} > 12 \kappa \log\left(\frac{8\Gdims}{\alpha} \right)  \right\}.
\end{aligned}
\end{equation*}
As a consequence of Inequality \ref{eq:abs_dot_berntein_linear_term_1} and Lemma~\ref{lemma:concentration_permutation_max}, we have that $P(\mathcal{C})\leq \frac{\beta}{2}$ and $P(\mathcal{D}) \leq \frac{\beta}{2}$. 

With these elements, we can further analyze \Ineq{eq:power_test_max} as follows: 
\begin{equation}{\label{eq:power_one_test_max}}
\begin{aligned}
& \prob\left(  \MMDemp^2(\Hilbert,\Zpoolv) \leq \eta_v t_{\frac{\alpha}{2}} \right) \\
& \quad \leq  \prob\left(\MMD^2(\Hilbert,\Pv,\Qv) \leq \eta_v t_{\frac{\alpha}{2}}+ 2 \abs{\dotH{e_v-e_v'}{\meanPv-\meanQv}} \right) \\
 & \quad \leq  \prob\left(\{\MMD^2(\Hilbert,\Pv,\Qv) \leq \eta_v t_{\frac{\alpha}{2}}+ 2 \abs{\dotH{e_v-e_v'}{\meanPv-\meanQv}}\} \cap \mathcal{C}^{\complement} \right) + \prob(\mathcal{C}) \\
 & \quad \leq  \prob\left(\{\MMD^2(\Hilbert,\Pv,\Qv) \leq \eta_v t_{\frac{\alpha}{2}}+ 2 \sqrt{2 \eta_v \kappa \log\left(\frac{4}{\beta} \right) } \MMD(\Hilbert,P_v,Q_v)\} \cap \mathcal{D}^{\complement} \right)  + \frac{\beta}{2}+ \prob(\mathcal{D}) \\
 & \quad \leq \prob\left(\MMD^2(\Hilbert,\Pv,\Qv) \leq 12 \eta_v\kappa \log\left(\frac{8\Gdims}{\alpha} \right) + 2 \sqrt{2 \eta_v \kappa \log\left(\frac{4}{\beta} \right) } \MMD(\Hilbert,P_v,Q_v)\right) \\
& \quad + \beta.
\end{aligned}
\end{equation}
As a consequence,   $\prob\left(\phi^{\max}_{\frac{\alpha}{2}}(\Zpool)=0 \right)\leq \beta$ as soon as there exists $v$ such that the following inequality holds: 
\begin{equation*}
    \MMD^2(\Hilbert,\Pv,\Qv)-2b \MMD(\Hilbert,\Pv,\Qv)-2c > 0,
\end{equation*}
where: 
\begin{equation*}
   b=  \sqrt{2 \eta_v \kappa \log\left(\frac{4}{\beta} \right) }, \quad c= 6 \eta_v\kappa \log\left(\frac{8 \Gdims}{\alpha} \right).
\end{equation*}
Which is implied if: 
\begin{equation}{\label{eq:lowerbound_dense_mmd}}
    \MMD(\Hilbert,\Pv,\Qv) > b +\sqrt{b^2 +2 c}.
\end{equation}
Notice that: 
\begin{equation*}
\begin{aligned}
  b +\sqrt{b^2 +2 c} & < 2 \sqrt{b^2 + 2c} \leq 2  \sqrt{ 2\kappa \left( \log\left(\frac{4}{\beta} \right) + 6  \log\left(\frac{8 \Gdims}{\alpha} \right) \right) } \sqrt{\eta_v} \\
  & \leq 4 \sqrt{3 \kappa \log\left(\frac{32 \Gdims}{\alpha \beta} \right)  } \sqrt{\eta_v}.
\end{aligned}  
\end{equation*}
As a consequence, \Ineq{eq:lowerbound_dense_mmd} holds as soon as there exists $v \in \Set{\Gdims}$ such that: 
\begin{equation*}
    \MMD^2(\Hilbert,\Pv,\Qv) \geq 48 \kappa \log\left(\frac{32 \Gdims}{\alpha \beta} \right)  \eta_v.
\end{equation*}
In fact, it is enough that there exists $\theta \in \Modelkn $ such that $\meanP-\meanQ \in \Fspace_{\theta}$ and:
\begin{equation*}
   \MMD^2(\Ghilbert,\PG,\QG) =  \sum_{v \in \m} \MMD^2(\Hilbert,\Pv,\Qv) \geq  48 \kappa \log\left(\frac{32 \Gdims}{\alpha \beta} \right) \sum_{v \in \theta} \eta_v.
\end{equation*}
Furthermore our assumption of $\Gdims \geq 3$ implies that $\log(\Gdims) > 1$ and: 
\begin{equation}
    48 \kappa \log\left(\frac{32 \Gdims}{\alpha \beta} \right) < C_2'(\alpha,\beta) \log(\Gdims) \quad \text{where} \quad C_2'(\alpha,\beta)=48 \kappa\left(\log\left(\frac{32}{\alpha \beta} \right)+1 \right).
\end{equation}
This implies that if the following stronger condition is satisfied: 
\begin{equation}{\label{eq:minimim_separation_radius_max}}
   \MMD^2(\Ghilbert,\PG,\QG) \geq \sup_{\theta \in \Modelkn} C_{2}'(\alpha,\beta) \log(\Gdims) \left(\sum_{v \in \theta} \eta_v \right) = C'_2(\alpha,\beta) \log(\Gdims) \Sigma_{\Gdims-k,k}^2, 
\end{equation}
then the Type II error of $\phi^{\max}_{\frac{\alpha}{2}}$ would be upper-bounded by $\beta$ (\Eq{eq:power_one_test_max}). 

\inlinetitle{Bounding the type II error of the test $\phi^{\operatorname{sparse}}_{\alpha}$}{.} 
Inequality \ref{eq:sum_power_test_dense_sparse} implies that Type-II error of the test $\phi^{\operatorname{sparse}}_{\alpha}$ is upper-bounded by $\beta$ for any $((P_v,Q_v))_{v=1}^{\Gdims}\in \left(\Pspace(\X)\times \Pspace(\X)\right)^{\Gdims}$ such that $\meanP-\meanQ \in \Fspace$ and satisfies at least one of the conditions \ref{eq:minimim_separation_radius_sum} or \ref{eq:minimim_separation_radius_max}. In other words, if: 

\begin{equation*}
    \MMD(\Ghilbert,\PG,\QG) \geq C_3(\alpha,\beta) \left[ \sqrt{ \log\left(\Gdims \right)} \Sigma_{\Gdims-k,k} \wedge \norm{(\eta_v)_{v=1}^{\Gdims}}^{\frac{1}{2}} \right], \quad \text{with} \quad C_3(\alpha,\beta)= C_2(\alpha,\beta) \vee \sqrt{C_2'(\alpha,\beta)} .
\end{equation*}
By the definition of the separation radius \Eq{eq:minimum_separation_radius}, we conclude the result stated in the theorem. 

\section{AUXILIARY RESULTS}

\begin{lemma}{\label{lemma:lemma_bernstein}}(\textbf{Bernstein's inequality})(A consequence of proposition 9 in \cite{Massart2007})  Let $Z_1,\dots,Z_{\Nref}$ be independent real-valued random variables. Assume that some positive constants $\nu$ and $c$ exist such that, for every $q\geq 2$: 
\begin{equation}{\label{eq:bernsteins_assumption}}
  \sum_{i=1}^{\Nref} \expec_{Z_i}\left[\abs{Z_i}^q \right] \leq \frac{q!}{2} \nu c^{q-2}.
\end{equation}
Then, for every $\delta>0$,
\begin{equation*}
    \prob_{\mathbf{Z}}\left(\sum_{i=1}^{\Nref} \left(Z_i-\expec_{Z_i}[Z_i]\right)> \sqrt{2 \nu \delta}+ c\delta  \right) \leq \exp(-\delta).
\end{equation*}
In particular, if for every $i \in \{1,\dotsm,n\}$, $\abs{Z_i}\leq 3c$ almost surely, \Eq{eq:bernsteins_assumption} holds true with $\nu=\sum_{i=1}^{n} \expec_{Z_i}[Z_i^2]$.
\end{lemma}

\begin{theorem}{\label{thm:theorem_1_schneider}}(Theorem 1 in \cite{Schneider2016})
Let $(\mathcal{B},\norm{\cdot})$ be a $(2,D)$-smooth separable Banach space, and let $(z_1,\dots,z_N)$ be fixed elements of $\mathcal{B}$. Denote by $(Z_1,\dots,Z_n)$ the random sample associated with an ordered sample without replacement of size $n<N$ from $(z_1,\dots,z_N)$, and by $\prob_{\subsample}(\cdot \mid (z_1,\dots,z_N))$ its conditional probability distribution. Assume that there exists a constant $d>0$ such that
\begin{equation*}
    \norm{z_i} \leq d, \qquad i=1,\dots,N.
\end{equation*}
Then, for every $\delta>0$,
\begin{equation*}
    \Lambda_n
    \leq
    2 \exp\left(
    -\frac{n \delta^2}
    {8D^2d^2\left(1-\frac{n-1}{N}\right)}
    \right),
\end{equation*}
where
\begin{equation*}
    \Lambda_n
    =
    \prob_{\subsample}\left(
    \max_{1 \leq k \leq n}
    \norm{
    \frac{N-n}{N-k}
    \sum_{i=1}^{k}(Z_i-\overline{\mu})
    }
    \geq n\delta
    \cond 
    (z_1,\dots,z_N)
    \right),
\end{equation*}
and
\begin{equation*}
    \overline{\mu}
    =
    \frac{1}{N}\sum_{i=1}^{N} z_i.
\end{equation*}
\end{theorem}

\begin{theorem}{\label{thm:DKW_inequality}}(\textbf{Dvoretzky-Kiefer-Wolfowitz inequality})( Theorem 11.6 in \cite{Kosorok2008}) For any i.i.d sample $X_1,\dots,X_n$ with distribution $F$, and all $\delta>0$:
\begin{equation*}
    \prob\left( \sup_{t \in \R} \sqrt{n}\abs{F_{n}(t)-F(t)}>\delta \right)\leq 2 \exp(-2 \delta^2),
\end{equation*}
where $F_n$ is the empirical distribution function. 
\end{theorem}

\begin{lemma}{\label{lemma:lemma_Pinellis}}(\textbf{Pinelis-Sakhanenko's Inequality}) Let $\zeta_1,\dots,\zeta_n$ be independent random variables with values in some Hilbert space $\Hilbert$. Assume the $\zeta_i$ are centered and that constants $\nu$, $c>0$ exist and that for every $q \geq 2$: 
\begin{equation*}
    \sum_{i=1}^{n} \expec\left[\normH{\zeta_i}^q \right]\leq \frac{q!}{2}\nu c^{q-2}.
\end{equation*}
Then, for every $\delta>0$: 
\begin{equation*}
 \prob\left(\normH{\sum_{i=1}^{n} \zeta_i} \geq\delta\right)\leq2 \exp\left[-\frac{\delta^2}{2(\nu+c\delta)} \right].   
\end{equation*}
\end{lemma}

\begin{theorem}{\label{eq:Hoeffding_Ustatistic}}(\textbf{Hoeffding's Inequality for U-Statistics})(Section 5.A in \cite{Hoeffding1963}) Let $X_1,\dots,X_{n}$ be independent random variables. For $m \in \N^*$, $m \leq n$, consider the U-statistic of order $m$: 
\begin{equation*}
    U(g)= \frac{(n-m)!}{n!} \sum_{(i_1,...,i_m)\in I_{n}^{m}} g(X_{i_1},\dots,X_{i_m}),
\end{equation*}
where: 
\begin{equation*}
I_{n}^{m}=\{(i_1,\dots,i_m): 1 \leq i_j \leq n, i_j \neq i_k \ \ \text{if} \ \ j \neq k\}, 
\end{equation*}
is the set of all $m$-tuples of different integers between $1$ and $n$. 

If the function $g$ is bounded: 
\begin{equation*}
    a \leq g(x_1,\dots,x_m) \leq b, \text{with} \quad a<b,
\end{equation*}
for every $(x_1,\dots,x_m)$, then for all $\delta>0$:
\begin{equation*}
 \prob\left( U(g)-\expec[U(g)] \geq \delta \right) \leq \exp\left(-\frac{2 \floor{\frac{n}{m}} \delta^2}{(b-a)^2} \right). 
\end{equation*}
\end{theorem}

\end{document}

%% file: definitions.tex

\newtheorem{lemma}{Lemma}
\newtheorem{theorem}{Theorem}
\newtheorem{definition}{Definition}

\newcommand{\Nref}{n}
\newcommand{\Ntest}{m}
\newcommand{\Gdims}{N}
\newcommand{\setpre}{X_t^{\prechange}}
\newcommand{\setpost}{X_t^{\postchange}}
\newcommand{\X}{{\mathcal{X}}}
\newcommand{\Y}{{\mathcal{Y}}}
\newcommand{\Z}{{\mathcal{Z}}}
\newcommand{\rad}{{\mathcal{R}}}
\newcommand{\Fspace}{{\mathcal{F}}}
\newcommand{\Xrefnodes}{\{\mathbf{X}_v\}_{v\in V}}
\newcommand{\Xtestnodes}{\{\mathbf{X}'_v\}_{v\in V}}
\newcommand{\Xref}{\mathbf{X}}
\newcommand{\Xtest}{\mathbf{X}'}


\newcommand{\expec}{\mathbb{E}}
\newcommand{\prob}{\mathbb{P}}
\newcommand{\cond}{\middle|}

\newcommand{\probalt}{\mathbb{P}_{\PG,\QG}}
\newcommand{\probnull}{\mathbb{P}_{\PG,\PG}}

\newcommand{\expecalt}{\mathbb{E}_{\PG,\QG}}
\newcommand{\expecnull}{\mathbb{E}_{\PG,\PG}}
\newcommand{\normal}{\mathcal{N}}


\newcommand{\one}       {\mathbf{1}}     
\newcommand{\ones}[1]   {\one_{[#1]}}
\newcommand{\zero}      {\mathbf{0}}
\newcommand{\zeros}[1]  {\zero_{#1}}
\newcommand{\idN}{I_{\Gdims}}
\newcommand{\Id}[1] {I_{#1}}


\newcommand{\quot}[1]{\abs{#1}_{\sim}}
\newcommand{\KernelFunc} {\textup{K}} 
\newcommand{\abs}[1]{\left|#1\right|}
\newcommand{\ran}{\operatorname{Ran}}
\newcommand{\ind}       {\mathds{1}}
\newcommand{\Ind}[1]    { \mathds{1}\left\{#1\right\}}
\newcommand{\permutation}    {\boldsymbol{\tau}}
\newcommand{\vomega}    {\boldsymbol{\omega}}
\newcommand{\vtau}    {\boldsymbol{\tau}}
\newcommand{\vepsilon}    {\boldsymbol{\varepsilon}}
\newcommand{\subsample}    {\boldsymbol{\omega}}
\newcommand{\vxi}    {\boldsymbol{\xi}}

\newcommand{\R}{\mathbb{R}}
\newcommand{\N}{\mathbb{N}}
\newcommand{\m}{\theta}
\newcommand{\powerspace}{\quot{\Hilbert}^{s}}
\newcommand{\powerspaces}[1]{\quot{\Hilbert}^{#1}}
\newcommand{\elltwo}{\ell_2(\N)}
\newcommand{\ltwo}{L_2(p)}
\newcommand{\Ltwo}{\mathcal{L}_2(p)}
\newcommand{\ltwopbar}{L_2(\Pbar)}
\newcommand{\Ltwopbar}{\mathcal{L}_2(\Pbar)}
\newcommand{\IdG}{I_{\Ghilbert}}
\newcommand{\id}{\operatorname{id}}

\newcommand{\Hilbert}{\mathbb{H}}
\newcommand{\Ghilbert}{\mathbb{G}}
\newcommand{\Fhilbert}{\mathbb{F}}
\newcommand{\Ftests}{\mathcal{F}_{\Lambda}}
\newcommand{\Pspace}{\mathcal{P}}
\newcommand{\Dual}{\mathbb{B}}
\newcommand{\Pbar}{\overline{P}}
\newcommand{\Permutations}{\mathcal{T}}
\newcommand{\subsampleset}{\mathcal{B}}

\newcommand{\CovP}{\Sigma_{P}}
\newcommand{\CovQ}{\Sigma_{Q}}
\newcommand{\CovPbar}{\Sigma_{\bar{P}}}
\newcommand{\CovlamPbar}{\Sigma_{\bar{P},\lambda}}

\newcommand{\CovempP}{\hat{\Sigma}_{\X}}
\newcommand{\CovempQ}{\hat{\Sigma}_{\X'}}
\newcommand{\CovempPbar}{\hat{\Sigma}_{D}}
\newcommand{\CovemplamPbar}{\Sigma_{D,\lambda}}

\newcommand{\IPbar}{I_{\Pbar}}
\newcommand{\SPbar}{S_{\Pbar}}
\newcommand{\SPbarcon}{S^{*}_{\Pbar}}

\newcommand{\Cov}{\Sigma}
\newcommand{\Covemp}{\hat{\Sigma}_{D}}
\newcommand{\Covlam}{\Sigma_{\lambda}}
\newcommand{\Covemplam}{\hat{\Sigma}_{D,\lambda}}
\newcommand{\Covx}{\Sigma_{x}}
\newcommand{\Intop}{\matchal{T}}
\newcommand{\Sp}{S_{P}}
\newcommand{\Sq}{S_{Q}}
\newcommand{\Sconp}{S_{P}^{*}}
\newcommand{\Sconq}{S_{Q}^{*}}
\newcommand{\Snp}{S_{\Nref}}
\newcommand{\Snq}{S_{\Ntest}}
\newcommand{\Snconp}{S^{*}_{\Nref}}
\newcommand{\Snconq}{S^{*}_{\Ntest}}
\newcommand{\Sx}{S_{x}}
\newcommand{\Sxcon}{S_{x}^{*}}
\newcommand{\meanP} {\mu_{\PG}}
\newcommand{\meanQ} {\mu_{\QG}}
\newcommand{\meanQO} {\mu_{\QG_0}}
\newcommand{\meanPv} {\mu_{\Pv}}
\newcommand{\meanQv} {\mu_{\Qv}}
\newcommand{\meanPu}[1] {\mu_{P_{#1}}}
\newcommand{\meanQu}[1] {\mu_{Q_{#1}}}
\newcommand{\meanempP} {\hat{\mu}_{\PG}}
\newcommand{\meanempQ} {\hat{\mu}_{\QG}}
\newcommand{\meanempPv} {\hat{\mu}_{P_v}}
\newcommand{\meanempQv} {\hat{\mu}_{Q_v}}
\newcommand{\meanempPu}[1] {\hat{\mu}_{P_{#1}}}
\newcommand{\meanempQu}[1] {\hat{\mu}_{Q_{#1}}}
\newcommand{\idH}{I_{\Hilbert}}
\newcommand{\idG}{I_{\Ghilbert}}
\newcommand{\effdim}{\mathcal{N}(\lambda)}
\newcommand{\PG}{\mathbf{P}}
\newcommand{\QG}{\mathbf{Q}}
\newcommand{\Pv}{P_v}
\newcommand{\Qv}{Q_v}
\newcommand{\Pu}[1]{P_{#1}}
\newcommand{\Qu}[1]{Q_{#1}}


\newcommand{\normHS}[1]  {\norm{#1}_{\operatorname{HS}}}
\newcommand{\norminfty}[1]  {\norm{#1}_{\infty}}
\newcommand{\normH}[1]{\left\lVert#1\right\rVert_{\Hilbert}}
\newcommand{\normG}[1]{\left\lVert#1\right\rVert_{\Ghilbert}}
\newcommand{\normoperator}[1]{\left\lVert#1\right\rVert_{\Hilbert \rightarrow \Hilbert}}
\newcommand{\normLTWOalpha}[1]{\left\lVert#1\right\rVert_{\Ltwoalpha}}
\newcommand{\normltwoalpha}[1]{\left\lVert#1\right\rVert_{\ltwoalpha}}
\newcommand{\normopHltwo}[1]{\left\lVert#1\right\rVert_{\mathcal{L}_2(\Hilbert,\ltwo)}}
\newcommand{\normltwo}[1]{\left\lVert#1\right\rVert_{L_2(p)}}
\newcommand{\normD}[1]{\left\lVert#1\right\rVert_{D}}
\newcommand{\normLTWO}[1]{\left\lVert#1\right\rVert_{\mathcal{L}_2(p)}}
\newcommand{\norm}[1]{\left\lVert#1\right\rVert}
\newcommand{\normpower}[1]{\left\lVert#1\right\rVert_{s}}
\newcommand{\normpowert}[1]{\left\lVert#1\right\rVert_{t}}
\newcommand{\normpowers}[2]{\left\lVert#1\right\rVert_{#2}}
\newcommand{\normelltwo}[1]{\left\lVert#1\right\rVert_{\elltwo}}

\newcommand{\normltwoPbar}[1]{\left\lVert#1\right\rVert_{L_2(\Pbar)}}
\newcommand{\normLTWOPbar}[1]{\left\lVert#1\right\rVert_{\mathcal{L}_2(\Pbar)}}

\newcommand{\TV}{d_{\operatorname{TV}}}


\newcommand{\dott}[2]{\langle #1,#2 \rangle}
\newcommand{\tr}{\operatorname{tr}}
\newcommand{\dotH}[2]{\langle #1,#2 \rangle_{\Hilbert}}
\newcommand{\dotHN}[2]{\langle #1,#2 \rangle_{\Hilbert^{\Gdims}}}
\newcommand{\dotG}[2]{\langle #1,#2 \rangle_{\Ghilbert}}
\newcommand{\dotltwo}[2]{\langle #1,#2 \rangle_{\ltwo}}
\newcommand{\dotltwopbar}[2]{\langle #1,#2 \rangle_{\ltwopbar}}
\newcommand{\dotpower}[2]{\langle #1,#2 \rangle_{\powerspace}}


\newcommand{\MMD}{\operatorname{MMD}} 
\newcommand{\KL}{\operatorname{KL}} 
\newcommand{\MMDemp}{\widehat{\operatorname{MMD}}} 
\newcommand{\MMDempun}{\overline{\operatorname{MMD}}} 
\newcommand{\MMDG}{\operatorname{MMD}_{\Ghilbert}} 
\newcommand{\MMDempG}{\widehat{\operatorname{MMD}}_{\Ghilbert}} 


\newcommand{\inlinetitle}[2]  {\vspace{4pt}\noindent\textbf{\emph{#1}{#2}}}
\newcommand{\inlinetitleemph}[2]  {\noindent{\emph{#1}{#2}}}
\newcommand{\spinlinetitle}[2]  {\vspace{0.5em}\noindent\textbf{\emph{#1}{#2}}}
\newcommand*{\QEDA}{\hfill\ensuremath{\blacksquare}}

\newcommand{\Sec}[1]		{Sec.\,\ref{#1}}
\newcommand{\Def}[1]		{Sec.\,\ref{#1}}
\newcommand{\Fig}[1]		{Fig.\,\ref{#1}}
\newcommand{\Figs}[1]		{Figs.\,\ref{#1}}
\newcommand{\Figg}[2]		{Fig.\,\ref{#1}\,-\,#2}
\newcommand{\Eq}[1]			{Eq.\,\ref{#1}}
\newcommand{\Expr}[1]			{Expr.\,\ref{#1}}
\newcommand{\Exprs}[1]			{Expressions\,\ref{#1}}
\newcommand{\Ineq}[1]			{Ineq.\,\ref{#1}}
\newcommand{\Tab}[1]		{Tab.\,\ref{#1}}
\newcommand{\Alg}[1]		{Alg.\,\ref{#1}}
\newcommand{\Theorem}[1]{Theorem\,\ref{#1}}
\newcommand{\Theorems}[1]{Theorems\,\ref{#1}}
\newcommand{\Property}[1]{Property\,\ref{#1}}
\newcommand{\Proposition}[1]{Proposition\,\ref{#1}}
\newcommand{\Preposition}[1]{Preposition\,\ref{#1}}
\newcommand{\Prepositions}[1]{Prepositions\,\ref{#1}}
\newcommand{\Corollary}[1]{Corollary\,\ref{#1}}
\newcommand{\Lemma}[1]{Lemma\,\ref{#1}}
\newcommand{\Lemmas}[1]{Lemmas\,\ref{#1}}
\newcommand{\Definition}[1]{Definition\,\ref{#1}}
\newcommand{\Definitions}[1]{Definitions\,\ref{#1}}
\newcommand{\Assumption}[1]{Assumption\,\ref{#1}}
\newcommand{\Assumptions}[1]{Assumptions\,\ref{#1}}
\newcommand{\Example}[1]{Example\,\ref{#1}}
\newcommand{\Remark}[1]{Remark\,\ref{#1}}
\newcommand{\Experiment}[1]{Exp.\,#1}	
\newcommand{\Problem}[1]{Problem\,\ref{#1}}	
\newcommand{\Problems}[1]{Problems\,\ref{#1}}	
\newcommand{\Appendix}[1]{Appendix\,\ref{#1}}	
\newcommand{\vs}   			{vs.\@\xspace}
\newcommand{\ie}   			{i.e.\@\xspace}
\newcommand{\as}   			{a.s.}
\newcommand{\eg}   			{e.g.\@\xspace}
\newcommand{\etc}   		{etc.\xspace}
\newcommand{\wrt}   		{w.r.t.\@\xspace}
\newcommand{\st}   			{s.t.\@\xspace}
\newcommand{\iid}   		{iid\@\xspace}
\newcommand{\Subsec}[1]		{Sec.\,\ref{#1}}
\newcommand{\pdfunc}		{pdf\xspace}
\newcommand{\pdfuncs}		{pdfs\xspace}
\newcommand{\pdf}		    {pdf\xspace}
\newcommand{\pdfs}	 	  {pdfs\xspace}
\newcommand{\pms}	 	  {pms\xspace}
\newcommand{\density}{likelihood\xspace}
\newcommand{\likelihood}{likelihood\xspace}


\newcommand{\Eapprox}  {\mathcal{E}_{\operatorname{regularization}}}
\newcommand{\Esample}  {\mathcal{E}_{\operatorname{sample}}}


\newtheorem{assumption}{Assumption}


\newcommand{\Hnull}{\operatorname{H}_{\operatorname{null}}} 
\newcommand{\Halt}{\operatorname{H}_{\operatorname{alt}}}
\newcommand{\conj}{*}


\newcommand{\f}{\mathbf{f}}
\newcommand{\g}{\mathbf{g}}


\newcommand{\Model}{\Theta}
\newcommand{\Modelkn}{\Theta(k,\Gdims)}
\newcommand{\Modeljkn}{\Theta(l,k,\Gdims)}
\newcommand{\Set}[1]{\llbracket #1 \rrbracket }
\newcommand{\SetN}{\Set{\Gdims}}
\newcommand{\SetD}{\Set{D}}

\newcommand{\Zpool}{\mathbf{Z}}
\newcommand{\Zpoolv}{\mathbf{Z}_v}
\newcommand{\Xrefv}{\mathbf{X}_v}
\newcommand{\Xtestv}{\mathbf{X}'_v}
\newcommand{\Xrefu}[1]{\mathbf{X}_{#1}}
\newcommand{\Xtestu}[1]{\mathbf{X}'_{#1}}

\newcommand{\floor}[1]{\left\lfloor #1 \right\rfloor}
\newcommand{\ceil}[1]{\left\lceil #1 \right\rceil}

%% file: References.bib
@article{Gretton2012,
   author = {Arthur Gretton and Karsten M Borgwardt and Malte J Rasch and Bernhard Schölkopf and Alexander Smola},
   issue = {25},
   journal = {Journal of Machine Learning Research},
   pages = {723-773},
   title = {A Kernel Two-Sample Test},
   volume = {13},
   year = {2012}
}

@article{Baraud2002,
   author = {Yannick Baraud},
   issue = {5},
   journal = {Bernoulli},
   pages = {577 – 606},
   publisher = {Bernoulli Society for Mathematical Statistics and Probability},
   title = {Non-asymptotic minimax rates of testing in signal detection},
   volume = {8},
   year = {2002}
}

@article{Laurent2012,
   author = {Béatrice Laurent and Jean-Michel Loubes and Clément Marteau},
   doi = {10.1214/12-EJS667},
   issue = {none},
   journal = {Electronic Journal of Statistics},
   month = {1},
   pages = {91-122},
   title = {Non asymptotic minimax rates of testing in signal detection with heterogeneous variances},
   volume = {6},
   url = {https://doi.org/10.1214/12-EJS667},
   year = {2012}
}

@article{Tolstikhin2017,
  author  = {Ilya Tolstikhin and Bharath K. Sriperumbudur and Krikamol Muandet},
  title   = {Minimax Estimation of Kernel Mean Embeddings},
  journal = {Journal of Machine Learning Research},
  year    = {2017},
  volume  = {18},
  number  = {86},
  pages   = {1-47},
  url     = {http://jmlr.org/papers/v18/17-032.html}
}

@inproceedings{Aldous1985,
   author = {David J Aldous},
   city = {Berlin, Heidelberg},
   editor = {P L Hennequin},
   isbn = {978-3-540-39316-0},
   booktitle = {École d'Été de Probabilités de Saint-Flour XIII — 1983},
   pages = {1-198},
   publisher = {Springer Berlin Heidelberg},
   title = {Exchangeability and related topics},
   year = {1985}
}

@article{Kim2021,
   author = {Ilmun Kim},
   issue = {1},
   journal = {Bernoulli (Andover.)},
   pages = {419-441},
   publisher = {Bernoulli Society for Mathematical Statistics and Probability},
   title = {Comparing a large number of multivariate distributions},
   volume = {27},
   year = {2021}
}

@inproceedings{Schneider2016,
   author = {Markus Schneider},
   city = {Cadiz, Spain},
   editor = {Arthur Gretton and Christian C Robert},
   booktitle = {Proceedings of the 19th International Conference on Artificial Intelligence and Statistics},
   pages = {66-74},
   publisher = {PMLR},
   title = {Probability Inequalities for Kernel Embeddings in Sampling without Replacement},
   volume = {51},
   url = {https://proceedings.mlr.press/v51/schneider16.html},
   year = {2016}
}

@article{Kim2022,
   author = {Ilmun Kim and Sivaraman Balakrishnan and Larry Wasserman},
   doi = {10.1214/21-AOS2103},
   issue = {1},
   journal = {The Annals of Statistics},
   pages = {225 – 251},
   publisher = {Institute of Mathematical Statistics},
   title = {Minimax optimality of permutation tests},
   volume = {50},
   url = {https://doi.org/10.1214/21-AOS2103},
   year = {2022}
}

@article{Romano2005,
   author = {Joseph P Romano and Michael Wolf},
   doi = {10.1198/016214504000000539},
   issue = {469},
   journal = {Journal of the American Statistical Association},
   pages = {94-108},
   publisher = {ASA Website},
   title = {Exact and Approximate Stepdown Methods for Multiple Hypothesis Testing},
   volume = {100},
   url = {https://doi.org/10.1198/016214504000000539},
   year = {2005}
}

@article{Schrab2025,
      title={A Unified View of Optimal Kernel Hypothesis Testing}, 
      author={Antonin Schrab},
      year={2025},
      journal={arXiv:2503.07084 [stat.ML]}
}

@article{Albert2022,
   author = {Mélisande Albert and Béatrice Laurent and Amandine Marrel and Anouar Meynaoui},
   doi = {10.1214/21-AOS2129},
   issue = {2},
   journal = {The Annals of Statistics},
   month = {4},
   pages = {858-879},
   title = {Adaptive test of independence based on HSIC measures},
   volume = {50},
   url = {https://doi.org/10.1214/21-AOS2129},
   year = {2022}
}

@article{Muandet2017,
author = {Muandet, Krikamol and Fukumizu, Kenji and Sriperumbudur, Bharath and Sch{\"o}lkopf, Bernhard},
title = {Kernel Mean Embedding of Distributions: A Review and Beyond},
year = {2017},
issue_date = {Jun 2017},
publisher = {Now Publishers Inc.},
address = {Hanover, MA, USA},
volume = {10},
number = {1–2},
issn = {1935-8237},
url = {https://doi.org/10.1561/2200000060},
doi = {10.1561/2200000060},
journal = {Found. Trends Mach. Learn.},
month = jun,
pages = {1–141},
numpages = {144}
}

@article{Sriperumbudur2011,
  author  = {Bharath K. Sriperumbudur and Kenji Fukumizu and Gert R.G. Lanckriet},
  title   = {Universality, Characteristic Kernels and RKHS Embedding of Measures},
  journal = {Journal of Machine Learning Research},
  year    = {2011},
  volume  = {12},
  number  = {70},
  pages   = {2389--2410},
  url     = {http://jmlr.org/papers/v12/sriperumbudur11a.html}
}

@article{Mun2025,
  author  = {Jongmin Mun and Seungwoo Kwak and Ilmun Kim},
  title   = {Minimax Optimal Two-Sample Testing under Local Differential Privacy},
  journal = {Journal of Machine Learning Research},
  year    = {2025},
  volume  = {26},
  number  = {252},
  pages   = {1--79},
  url     = {http://jmlr.org/papers/v26/24-2016.html}
}

@InProceedings{delaconcha2025,
  title = 	 {Collaborative non-parametric two-sample testing},
  author =       {de la Concha Duarte, Alejandro David  and Vayatis, Nicolas and Kalogeratos, Argyris},
  booktitle = 	 {Proceedings of The 28th International Conference on Artificial Intelligence and Statistics},
  pages = 	 {838--846},
  year = 	 {2025},
  editor = 	 {Li, Yingzhen and Mandt, Stephan and Agrawal, Shipra and Khan, Emtiyaz},
  volume = 	 {258},
  series = 	 {Proceedings of Machine Learning Research},
  month = 	 {03--05 May},
  publisher =    {PMLR},
}

@article{Modeste2024,
  author  = {Thibault Modeste and Cl{{\'e}}ment Dombry},
  title   = {Characterization of translation invariant MMD on Rd and connections with Wasserstein distances},
  journal = {Journal of Machine Learning Research},
  year    = {2024},
  volume  = {25},
  number  = {237},
  pages   = {1--39},
  url     = {http://jmlr.org/papers/v25/22-1338.html}
}

@article{Sriperumbudur2010,
  author  = {Bharath K. Sriperumbudur and Arthur Gretton and Kenji Fukumizu and Bernhard Sch{{\"o}}lkopf and Gert R.G. Lanckriet},
  title   = {Hilbert Space Embeddings and Metrics on Probability Measures},
  journal = {Journal of Machine Learning Research},
  year    = {2010},
  volume  = {11},
  number  = {50},
  pages   = {1517--1561},
  url     = {http://jmlr.org/papers/v11/sriperumbudur10a.html}
}

@article{Schrab2023,
   author = {Antonin Schrab and Ilmun Kim and Mélisande Albert and Béatrice Laurent and Benjamin Guedj and Arthur Gretton},
   issue = {194},
   journal = {Journal of Machine Learning Research},
   pages = {1-81},
   title = {MMD Aggregated Two-Sample Test},
   volume = {24},
   url = {http://jmlr.org/papers/v24/21-1289.html},
   year = {2023}
}

@inproceedings{Kalinke2024,
   author = {Florian Kalinke and Zoltán Szabó},
   doi = {10.52202/079017-3443},
   editor = {A Globerson and L Mackey and D Belgrave and A Fan and U Paquet and J Tomczak and C Zhang},
   booktitle = {Advances in Neural Information Processing Systems},
   pages = {108468-108489},
   publisher = {Curran Associates, Inc.},
   title = {The Minimax Rate of HSIC Estimation for Translation-Invariant Kernels},
   volume = {37},
   url = {https://proceedings.neurips.cc/paper_files/paper/2024/file/c43bade4b146231b0149da3b9e7e286e-Paper-Conference.pdf},
   year = {2024}
}

@InProceedings{Cribeiro-Ramallo2026,
  title = 	 { The Minimax Lower Bound of Kernel Stein Discrepancy Estimation },
  author =       {Cribeiro-Ramallo, Jose and Aich, Agnideep and Kalinke, Florian and Aich, Ashit Baran and Szab{\'o}, Zolt{\'a}n},
  booktitle = 	 {Proceedings of The 29th International Conference on Artificial Intelligence and Statistics},
  pages = 	 {901--909},
  year = 	 {2026},
  editor = 	 {Khan, Emtiyaz and Li, Yingzhen and Solin, Arno and Ramdas, Aaditya},
  volume = 	 {300},
  series = 	 {Proceedings of Machine Learning Research},
  month = 	 {02--05 May},
  publisher =    {PMLR},
}

@inproceedings{Singh2018,
   author = {Shashank Singh and Ananya Uppal and Boyue Li and Chun-Liang Li and Manzil Zaheer and Barnabas Poczos},
   editor = {S Bengio and H Wallach and H Larochelle and K Grauman and N Cesa-Bianchi and R Garnett},
   booktitle = {Advances in Neural Information Processing Systems},
   publisher = {Curran Associates, Inc.},
   title = {Nonparametric Density Estimation under Adversarial Losses},
   volume = {31},
   url = {https://proceedings.neurips.cc/paper_files/paper/2018/file/4996dcc43b5be197b5887a4e60817b1c-Paper.pdf},
   year = {2018}
}

@inproceedings{Tolstikhin2016,
   author = {Ilya O Tolstikhin and Bharath K Sriperumbudur and Bernhard Schölkopf},
   editor = {D Lee and M Sugiyama and U Luxburg and I Guyon and R Garnett},
   booktitle = {Advances in Neural Information Processing Systems},
   publisher = {Curran Associates, Inc.},
   title = {Minimax Estimation of Maximum Mean Discrepancy with Radial Kernels},
   volume = {29},
   url = {https://proceedings.neurips.cc/paper_files/paper/2016/file/5055cbf43fac3f7e2336b27310f0b9ef-Paper.pdf},
   year = {2016}
}

@article{Kim2026,
   author = {Ilmun Kim and Antonin Schrab},
   doi = {10.1080/01621459.2025.2610033},
   issn = {0162-1459},
   journal = {Journal of the American Statistical Association},
   month = {3},
   note = {doi: 10.1080/01621459.2025.2610033},
   pages = {1-13},
   publisher = {Taylor \& Francis},
   title = {Differentially Private Permutation Tests},
   url = {https://doi.org/10.1080/01621459.2025.2610033},
   year = {2026}
}

@book{Ingster2003,
  title = {Nonparametric Goodness-of-Fit Testing Under Gaussian Models},
  ISBN = {9780387215808},
  ISSN = {0930-0325},
  url = {http://dx.doi.org/10.1007/978-0-387-21580-8},
  DOI = {10.1007/978-0-387-21580-8},
  journal = {Lecture Notes in Statistics},
  publisher = {Springer New York},
  author = {Ingster,  Yu. I. and Suslina,  Irina A.},
  year = {2003}
}

@book{Massart2007,
    title = {{Concentration inequalities and model selection}},
    year = {2007},
    author = {Massart, Pascal},
    edition = {2007},
    month = {4},
    series = {{\'{E}}cole d'{\'{E}}t{\'{e}} de Probabilit{\'{e}}s de Saint-Flour},
    publisher = {Springer},
    address = {Berlin, Germany},
    language = {en}
}

@book{Kosorok2008,
    title = {{Introduction to Empirical Processes and Semiparametric Inference}},
    year = {2008},
    author = {Kosorok, Michael R},
    series = {Springer Series in Statistics},
    publisher = {Springer New York},
    isbn = {978-0-387-74978-5},
    doi = {10.1007/978-0-387-74978-5}
}

@article{Hoeffding1963,
   author = {Wassily Hoeffding},
   doi = {10.2307/2282952},
   issn = {01621459, 1537274X},
   issue = {301},
   journal = {Journal of the American Statistical Association},
   pages = {13-30},
   publisher = {[American Statistical Association, Taylor \& Francis, Ltd.]},
   title = {Probability Inequalities for Sums of Bounded Random Variables},
   volume = {58},
   year = {1963}
}

@article{Caldas2018,
author  = {Caldas, Sebastian and Wu, Peter and Li, Tian and Kone{\v{c}}n{\`y}, Jakub and McMahan, H Brendan and Smith, Virginia and Talwalkar, Ameet},
title   = {LEAF: A Benchmark for Federated Settings},
journal = {arXiv preprint arXiv:1812.01097},
year    = {2018},
url     = {https://arxiv.org/abs/1812.01097}
}

@book{Paulsen2016, place={Cambridge}, series={Cambridge Studies in Advanced Mathematics}, title={An Introduction to the Theory of Reproducing Kernel Hilbert Spaces}, publisher={Cambridge University Press}, author={Paulsen, Vern I. and Raghupathi, Mrinal}, year={2016}, collection={Cambridge Studies in Advanced Mathematics}}
